\documentclass[print,wide,eng]{draft}
\hypersetup{hidelinks,
 pdftitle={Small time global controllability of Navier-Stokes equations},
 pdfauthor={Jiajiang Liao, Qi L\"u, Yu Wang, and Ping Zhang},
 pdfkeywords={Navier-Stokes equations, exact controllability to trajectories, approximate controllability, normal boundary control, scalar distributed control, Dirichlet boundary conditions, return method}}
\newcommand{\R}{\mathbb R}
\newcommand{\Om}{\Omega}
\newcommand{\TT}{\mathbb T}
\newcommand{\e}{\varepsilon}
\newcommand{\ii}{\mathrm i}
\newcommand{\dd}{\,\mathrm d}
\newcommand{\dv}{\operatorname{div}}
\newcommand{\tr}{\operatorname{tr}}
\newcommand{\supp}{\operatorname{supp}}
\newcommand{\re}{\operatorname{Re}}
\newcommand{\pa}{\partial}
\newcommand{\ta}{\mathrm{tan}}
\newcommand{\nOut}{\mathbf n}
\newcommand{\nIn}{\mathbf n_{\rm in}}
\newcommand{\bt}{\mathbf b}
\newcommand{\LL}{\mathcal L}
\newcommand{\NN}{\mathcal N}
\newcommand{\SSS}{\mathcal S}
\newcommand{\BB}{\mathcal B}
\newcommand{\FF}{\mathcal F}
\newcommand{\HH}{\mathcal H}
\newcommand{\PP}{\mathbb P}
\newcommand{\AAst}{\mathcal A}
\newcommand{\dist}{\operatorname{dist}}
\newcommand{\av}[1]{\langle #1\rangle}
\newcommand{\step}[1]{\par\smallskip\noindent\textit{#1.}\enspace}

\title{Small time global controllability of Navier--Stokes equations}
\author{Jiajiang Liao\thanks{School of Mathematical Sciences, Beihang University, 102206 Beijing, China.
E-mail: \texttt{jjliao@buaa.edu.cn}.},\quad
Qi L\"u\thanks{School of Mathematics, Sichuan University, Chengdu 610064, China.
E-mail: \texttt{lu@scu.edu.cn}.},\quad
Yu Wang\thanks{School of Mathematics, Southwest Jiaotong University, Chengdu 611756, China.
E-mail: \texttt{yuwangmath@163.com}.},\quad and \quad
Ping Zhang\thanks{State Key Laboratory of Mathematical Sciences, Academy of Mathematics \& Systems Science,
The Chinese Academy of Sciences, Beijing 100190, China, and School of Mathematical Sciences,
University of Chinese Academy of Sciences, Beijing 100049, China.
E-mail: \texttt{zp@amss.ac.cn}.}}
\date{}

\begin{document}
\maketitle

\begin{abstract}
We consider the incompressible Navier--Stokes equations in a smooth
bounded domain $\Om$ of $\R^2$ or $\R^3$. We prove small-time global
exact controllability to trajectories by means of a single scalar
control. In the absence of a body force, we prescribe a purely normal
velocity on any nonempty open part of $\pa\Om$ and impose the no-slip
condition on the rest of the boundary. With homogeneous Dirichlet
boundary conditions, we use a force parallel to a prescribed unit
vector and supported in any nonempty open subset of $\Om$.
Let $\bar u$ be any Leray--Hopf solution of the uncontrolled system
on $[0,T]$. In either case, for any $0<\tau<T$ and any admissible
initial velocity of finite energy, we construct a solution which
coincides with $\bar u$ on $[\tau,T]$. This answers a question of
J.-L.~Lions. We also prove approximate controllability at time~$T$.
We use the return method and construct oscillating boundary layers
to satisfy the no-slip condition.
\end{abstract}



\section{Introduction}\label{sec:start}

Let $d=2$ or $3$ and let $T>0$. We consider two control problems
for the incompressible Navier--Stokes equations in bounded domains
of $\R^d$.

\subsection{Control by the normal velocity}

Let $\Om$ be a bounded connected open subset of $\R^d$ with a
$C^\infty$ boundary and let $\Gamma$ be a nonempty open subset of
$\pa\Om$ for the relative topology. We consider the system
\begin{align}\label{eq:boundary}
 \begin{cases}
 \pa_t u+(u\cdot\nabla)u-\Delta u+\nabla p=0
      &\text{in }(0,T)\times\Om,\\
 \dv u=0 &\text{in }(0,T)\times\Om,\\
 u=0 &\text{on }(0,T)\times(\pa\Om\setminus\Gamma),\\
 u(0,\cdot)=u_* &\text{in }\Om .
 \end{cases}
\end{align}
Here $u$ is the velocity and $p$ the pressure. The viscosity is one.
We take the trace of $u$ on $(0,T)\times\Gamma$ as the control.

Can one drive the fluid to rest in any time $T>0$, however large
the initial velocity? This is the question of J.-L.~Lions
\cite{Lions1991Exact,Lions1997Control,Lions2003Sur} in the boundary
formulation of Coron, Marbach and Sueur
\cite[Section~1.3]{Coron2020Slip}, \cite[Sections~4 and~5]{Coron2017Layers}.
We shall prescribe only the normal velocity. Denoting by $\nOut$
the outward unit normal, we require
\begin{align*}
 u=g\,\nOut\quad\text{on }(0,T)\times\pa\Om,\qquad
 g=0\quad\text{off }\Gamma,\qquad
 \int_\Gamma g(t,x)\dd S_x=0\quad\text{for a.e. }t .
\end{align*}
Thus the tangential velocity vanishes on the whole boundary.
The last equality follows from incompressibility.

For a smooth bounded domain $D$ we set
\begin{align*}
 H(D)=\{v\in L^2(D)^d:\ \dv v=0\text{ in }D,\ v\cdot\nOut=0\text{ on }\pa D\}.
\end{align*}
The normal trace is understood in $H^{-1/2}(\pa D)$. We equip
$H(D)$ with the $L^2$ norm and $V(D)=H^1_0(D)^d\cap H(D)$ with
the $H^1$ norm. For the boundary control problem we put
\begin{align*}
 V_\Gamma(\Om)&=\{v\in H^1(\Om)^d:\ \dv v=0\text{ in }\Om,\
                    v=0\text{ a.e.\ on }\pa\Om\setminus\Gamma\},\\
 V_{\Gamma,\nOut}(\Om)&=\{v\in V_\Gamma(\Om):\
                 v=(v\cdot\nOut)\nOut\text{ on }\pa\Om\}.
\end{align*}
Adapting the notation of \cite{Coron2020Slip} to the Dirichlet
boundary condition, we set
\begin{align*}
 L^2_\gamma(\Om)=\overline{V_\Gamma(\Om)}^{\,L^2(\Om)^d}
                 =\overline{V_{\Gamma,\nOut}(\Om)}^{\,L^2(\Om)^d}.
\end{align*}
We prove the second equality in \cref{sec:admissible}.
In particular $H(\Om)\subset L^2_\gamma(\Om)$. If $\Gamma$ has a
smooth relative boundary and lies locally on one side of it, a
divergence-free field in $L^2(\Om)^d$ belongs to $L^2_\gamma(\Om)$
if and only if its normal trace is supported in $\overline\Gamma$.

By a \emph{weak controlled trajectory} of \cref{eq:boundary} we mean
a velocity
\begin{align*}
 u\in C^0_w([0,T];L^2_\gamma(\Om))\cap L^2(0,T;V_\Gamma(\Om))
\end{align*}
which satisfies $u(0,\cdot)=u_*$ and, for some distribution $p$,
the first equation of \cref{eq:boundary} in the sense of distributions.
Here $C^0_w$ denotes continuity for the weak topology. For a
\emph{normal control} we require in addition that
$u\in L^2(0,T;V_{\Gamma,\nOut}(\Om))$. The scalar control
$g=u\cdot\nOut$ then belongs to $L^2(0,T;H^{1/2}(\pa\Om))$.
All the controlled trajectories constructed below take their
initial value strongly in $L^2$.

By a \emph{free trajectory} in $D$ we mean a Leray--Hopf solution
on $[0,T]$ with zero force, homogeneous Dirichlet boundary condition
and initial velocity in $H(D)$. We say that a solution is strong
on an interval $I$ if its velocity belongs to
\begin{align}\label{eq:strong}
 C(\overline I;H^1(D)^d)\cap L^2(I;H^2(D)^d)
                         \cap H^1(I;L^2(D)^d).
\end{align}

Our first result gives exact controllability to any free trajectory.
The control region $\Gamma$ may lie on just one component of $\pa\Om$.

\begin{theorem}\label{th:boundary}
Let $0<\tau<T$ and $u_*\in L^2_\gamma(\Om)$. Let $\bar u$ be a free
trajectory in $\Om$. There exists a weak controlled trajectory $u$
of \cref{eq:boundary} with $u|_{\pa\Om}=g\,\nOut$ such that
\begin{align}\label{eq:track}
 u(t,\cdot)=\bar u(t,\cdot)\qquad\text{for every }t\in[\tau,T].
\end{align}
If $u_*\in H(\Om)$, then, for every nonempty relatively open subset
$\Gamma_0$ of $\Gamma$, one can choose
$g\in C_c^\infty((0,\tau)\times\Gamma_0)$.
\end{theorem}

\begin{remark}\label{rem:direction}
Let $u_*\in H(\Om)$ and let $\Gamma_0$ be as in \cref{th:boundary}.
We can also obtain \cref{eq:track} with $u|_{\pa\Om}=e\,v$,
$v\in C_c^\infty((0,\tau)\times\Gamma_0)$, for any constant unit vector
$e$ such that
\begin{align*}
 |e\cdot\nOut(y_0)|>1/\sqrt 2\qquad\text{at some }y_0\in\Gamma_0 .
\end{align*}
The flux condition is $\int_{\Gamma_0}v(t,y)e\cdot\nOut(y)\dd S_y=0$.
For instance, one may fix $e=\nOut(y_0)$ before choosing $u_*$ and
$\bar u$.
\end{remark}

Taking $\bar u=0$ gives small-time global null controllability.
For $u_*\in V(\Om)$ both constructions give a solution strong on
$[0,b]$ for some $b\in(0,\tau)$ with $u=\bar u$ on $[b,T]$.
In particular the solution is strong on $[0,T]$ if $\bar u=0$.

\begin{remark}\label{rem:controlled}
One can also prescribe a weak controlled trajectory $\bar u$ of
\cref{eq:boundary}. If all components of the boundary control are
available, \cref{eq:track} holds provided that, for some
$0<a<b<\tau$,
\begin{align}\label{eq:reg}
 \bar u\in L^\infty((a,b)\times\Om)^d,\qquad
 \pa_t\bar u\in L^2((a,b)\times\Om)^d .
\end{align}
A normal control suffices if $\bar u$ is smooth on
$[a,b]\times\overline\Om$ and its trace is normal on
$(a,T)\times\pa\Om$. No restriction on the direction of its trace
before $a$ is needed.
\end{remark}

The velocities attainable at time $T$ by a normal control are dense
in $L^2_\gamma(\Om)$.

\begin{theorem}\label{th:density}
Let $u_*,y\in L^2_\gamma(\Om)$ and $\eta>0$. There exists a weak
controlled trajectory $u$ of \cref{eq:boundary} with a normal control,
strongly continuous in $L^2$ at $T$, such that
\begin{align*}
 \|u(T,\cdot)-y\|_{L^2(\Om)}<\eta .
\end{align*}
If $y\in V_{\Gamma,\nOut}(\Om)$, one can moreover require that
\begin{align}\label{eq:prescribed}
 u(T,\cdot)-y\in V(\Om),\qquad \|u(T,\cdot)-y\|_{H^1(\Om)}<\eta .
\end{align}
\end{theorem}

In \cref{eq:prescribed} the final trace is prescribed exactly.
With all components of the control at our disposal we obtain
\cref{eq:prescribed} for every $y\in V_\Gamma(\Om)$
(see \cref{lem:vectorapprox}).

\subsection{A single scalar distributed control}

Let $G$ be a bounded connected open subset of $\R^d$ with a
$C^\infty$ boundary and let $\omega$ be a nonempty open subset
of $G$. We consider the system
\begin{align}\label{eq:interior}
 \begin{cases}
 \pa_t u+(u\cdot\nabla)u-\Delta u+\nabla p=f
     &\text{in }(0,T)\times G,\\
 \dv u=0 &\text{in }(0,T)\times G,\\
 u=0 &\text{on }(0,T)\times\pa G,\\
 u(0,\cdot)=u_* &\text{in }G .
 \end{cases}
\end{align}
Let $e$ be any unit vector of $\R^d$, chosen independently of $\omega$.
We take $f=e\,\zeta$, where the control $\zeta$ is a real-valued
function on $(0,T)\times\omega$, extended by zero. In coordinates
in which $e=e_d$, the first $d-1$ components of $f$ vanish.
We first give the analogue of \cref{th:boundary}. In both results
below, solutions of \cref{eq:interior} are understood in the sense of
Leray--Hopf.

\begin{theorem}\label{th:interior}
Let $0<\tau<T$ and $u_*\in H(G)$. Let $\bar u$ be a free trajectory
in $G$. There exist $\zeta\in C_c^\infty((0,\tau)\times\omega)$
and a solution $u$ of \cref{eq:interior} with $f=e\,\zeta$ such that
\begin{align*}
 u(t,\cdot)=\bar u(t,\cdot)\qquad\text{for every }t\in[\tau,T].
\end{align*}
\end{theorem}

The set of velocities attainable at time $T$ is also dense in $H(G)$.

\begin{theorem}\label{th:scalar}
Let $u_*,y\in H(G)$ and $\eta>0$. There exist
$\zeta\in C_c^\infty((0,T)\times\omega)$ and a solution $u$
of \cref{eq:interior} with $f=e\,\zeta$ such that
\begin{align*}
 \|u(T,\cdot)-y\|_{L^2(G)}<\eta .
\end{align*}
If $y\in V(G)$, one can moreover require that
$\|u(T,\cdot)-y\|_{H^1(G)}<\eta$.
\end{theorem}

\begin{remark}
In \cref{th:scalar} and in \cref{th:interior} with $\bar u=0$,
one can choose $u$ strong on $[t_0,T]$ for any prescribed
$t_0\in(0,T)$, and on $[0,T]$ if $u_*\in V(G)$. In dimension
three, both exact controllability results concern the existence
of a controlled trajectory coinciding with the prescribed one.
We do not assume uniqueness of Leray--Hopf solutions.
\end{remark}

\begin{remark}
In dimension two the controlled trajectories used for approximation
are continuous in $L^2$, as are those used for exact controllability
up to the time at which they reach the prescribed trajectory.
We give a separate proof in the plane. A nonzero planar flow
extended independently of the third variable would violate the
Dirichlet condition on the two ends of a cylinder.
\end{remark}

\subsection{Comments and previous results}

\paragraph{The questions of J.-L.~Lions.}
In \cite[Remark~3.5, (3.11)--(3.12)]{Lions1997Control}, Lions asked
whether a distributed control can steer an arbitrary initial velocity
to the value $\bar u(T)$ of a given free solution at time $T$.
\Cref{th:interior} answers this question in the affirmative and
\cref{th:boundary} gives the same answer for boundary controls
(see Remark~3.1 of \cite{Lions1997Control}).
One scalar control suffices, and the two velocities coincide on the
whole interval $[\tau,T]$. In dimension three we prescribe the free
solution itself, including its continuation after the time of agreement.

Lions also conjectured that the attainable velocities at time $T$
are dense in $H(G)$ \cite[(3.9)]{Lions1997Control}. In dimension
three he asked in (3.10) whether this still holds if $a\cdot f=0$
for a prescribed vector $a$. Taking $e$ orthogonal to $a$ in
\cref{th:scalar} proves both assertions. \Cref{th:density} gives
the corresponding density result for a normal boundary control
in the whole space $L^2_\gamma(\Om)$.

As observed in \cite[Remark~3.6]{Lions1997Control}, a deduction of
density at time $T$ from exact controllability to free trajectories
at the same time would require information on the range of the free
evolution at $T$. In the distributed problem we prove approximate
controllability first. For the normal boundary control we shall
first bring the fluid to rest, wait, and then follow a free
trajectory for a short time. A final change of trace is needed if
the target has a nonzero normal component.

\paragraph{The boundary condition.}
In the Euler equations the condition of impermeability leaves the
tangential velocity free. This fact is central to the return flows
used by Coron \cite{Coron1996Euler} in two dimensions and by Glass
\cite{Glass2000Euler} in three dimensions. For the Navier--Stokes
equations, Coron and Fursikov \cite{CoronFursikov1996} obtained a
global result on a two-dimensional manifold without boundary.
With controls on the whole boundary, Fursikov and Imanuvilov
\cite{Fursikov1994Zero} in dimension two and Fursikov
\cite{Fursikov1995Zero} in dimension three constructed boundary
values driving the fluid to rest. In the latter work the initial
velocity belongs to $H^3$. If the control acts only on $\Gamma$,
the difficulty is to satisfy the boundary condition on
$\pa\Om\setminus\Gamma$ during the rapid motion used in the
return method.

For the Navier slip condition, Coron \cite[p.~37]{Coron1996Slip}
obtained approximate controllability in the plane with convergence
of the velocity and vorticity on compact subsets of the domain.
Guerrero \cite{Guerrero2006Slip} proved local exact controllability
to trajectories with nonlinear Navier boundary conditions.
Chapouly \cite{Chapouly2009} proved global null controllability
in a rectangle with a slip condition on the uncontrolled sides.
For the Navier slip-with-friction condition, the amplitude of the
viscous boundary layer is small compared with that of the Euler
flow \cite{Iftimie2011}.
Coron, Marbach and Sueur \cite{Coron2020Slip} used the method of
well-prepared dissipation, introduced for the Burgers equation by
Marbach \cite{Marbach2014Burgers}, to prove small-time global exact
controllability to trajectories in two and three dimensions.
In their result $\Gamma$ intersects every connected component of
$\pa\Om$. For the same type of boundary condition, Liao, Sueur
and Zhang \cite{Liao2022Smooth} subsequently obtained smooth controls
in dimension three.

With the no-slip condition the layer must cancel the entire
tangential velocity of the outer flow. In particular the two
velocities have the same order of magnitude at the wall.
Guerrero, Imanuvilov and Puel studied this problem in two dimensions
\cite{Guerrero2006Approx} and in a cube \cite{Guerrero2012Cube},
allowing an additional force small in a negative Sobolev norm.
In a rectangle with controls at the two ends, Coron, Marbach, Sueur
and Zhang \cite[Theorem 1 and Remarks 1.1 and 1.3]{Coron2019Channel}
obtained exact null controllability with an additional distributed
force, called a phantom force, arbitrarily small in $L^1(0,T;H^k)$
for any given integer $k\geq0$. The boundary controls depend on
the size allowed for this force. Thus letting this size tend to
zero would require uniform estimates on the corresponding trajectories.
In \cref{th:boundary,th:density} the force vanishes identically in
$\Om$.

\paragraph{Local controllability and the number of controls.}
The local theory provides a way to reach a trajectory once the
distance to it is small in a suitable norm. For Dirichlet conditions
see \cite{Fursikov1996Local} for the planar boundary problem and
the work of Imanuvilov
\cite{Imanuvilov1998Exact,Imanuvilov2001Remarks} for distributed
controls, first near stationary solutions and then along trajectories.
Fern\'andez-Cara, Guerrero, Imanuvilov and Puel
\cite{FernandezCara2004Remarks,FernandezCara2004Local} established
local exact controllability under weaker regularity assumptions on
the reference trajectory. We use their controllability result for
the linearized system and the dependence on time in their Carleman
estimate. See also \cite[Open Problem~6.11]{Coron2007} for the
global problem.

For $d-1$ scalar controls, Fern\'andez-Cara, Guerrero, Imanuvilov
and Puel \cite{FernandezCara2006Scalar} obtained local results under
a geometric condition on the control region. Carre\~no and Guerrero
\cite{Carreno2013Control} proved local null controllability for an
arbitrary control region. A further reduction in dimension three
presents a difficulty already for the linearization at rest.
Lions and Zuazua \cite{LionsZuazua1996} exhibited an obstruction
to approximate controllability for a single axial force in a
circular cylinder for the Stokes system. For the nonlinear system,
Coron and Lissy \cite[Theorem~1]{Coron2014} proved local null
controllability in dimension three with two vanishing components of
the control, using the return method and algebraic solvability.
In \cref{th:interior} the initial velocity is arbitrary in $H(G)$
and the target is any given free trajectory.

\paragraph{Approximation by distributed controls.}
Lions revisited the density conjecture in \cite{Lions2003Conjectures}.
As he noted in \cite[Remark 3.8]{Lions1997Control}, a
finite-dimensional version follows from the exact controllability
of Galerkin approximations proved by Lions and Zuazua
\cite{LionsZuazua1997}. To infer density for the full equations
one would have to control the error in the modes omitted from the
approximation while the control varies with its dimension.

A different approach exploits the transfer of energy between modes
by the quadratic term. Agrachev and Sarychev
\cite{Agrachev2005,Agrachev2006} developed this approach for low-mode
forcing. For three-dimensional flows, Shirikyan
\cite{Shirikyan2006,Shirikyan2007} established approximate
controllability and exact controllability in projections.
For the periodic problem, Nersesyan \cite{Nersesyan2021} gave a
proof by a linear test. Two results are particularly relevant to the
restrictions on $f$ here. On the three-dimensional torus, Nersesyan
\cite{Nersesyan2015} obtained approximate controllability with
two vanishing components using spatial Fourier modes. On the
two-dimensional torus, Nersesyan and Rissel
\cite{NersesyanRissel2025} localized the force in space using four
scalar functions of time. In \cref{th:interior,th:scalar} the force
is both localized in space and parallel to a prescribed vector,
and the boundary condition is Dirichlet.

\subsection{Strategy of the proofs}

We first prove approximate controllability for \cref{eq:interior}
with $d$ controls. This is the common starting point of the four
proofs. For the distributed control problem we keep $G$ and
$\omega$ fixed and eliminate $d-1$ components of the force. For
the boundary control problem we enlarge $\Om$ across a part of
$\Gamma$ and take $\omega\Subset G\setminus\overline\Om$ in the
enlarged domain $G$. The restriction to $\Om$ then solves
\cref{eq:boundary}. It remains to eliminate the tangential
component of its trace on $\Gamma$.

\paragraph{The return method.}
Let us first allow a nonzero tangential velocity on $S=\pa G$.
In \cref{sec:potential,sec:short} we construct a flow which, in a
time $\e$, brings successively into $\omega$ all the points of a
given compact subset of $G$ and whose flow map at time $\e$ is the
identity. Outside $\omega$ the velocity of this flow is a gradient.
We use the flow to transport the difference between the initial
and final velocities, regarded as a differential one-form. We can
then cancel each part of this difference while its support lies in
$\omega$. After the Leray projection, the tangential velocity on
$S$ is a surface gradient. How can we cancel it without applying
any control near $S$?

\paragraph{The boundary layer.}
An oscillating flow can induce a nonzero mean velocity through
the convective term. This phenomenon, known as steady streaming,
is described for instance in \cite{Riley2001} and, for vibrating
walls, in \cite{Ilin2012}. We use it here to satisfy the no-slip
boundary condition. For fixed $\e$, we superimpose on the preceding
flow a sum of velocities of the form
$\delta^{-1}A_j(t,x)\cos(n_jt/\delta^2)$ and the corresponding
boundary layers. Let $a_j=A_j|_S$ for $1\leq j\leq N$. We show in \cref{sec:layers}
that the mean boundary layer decays at infinity if and only if the
trace of the slow velocity is
\begin{align}\label{eq:slip}
 \SSS(a_1,\ldots,a_N)=-\sum_j\frac{\nabla^S_{a_j}a_j+2(\dv_S a_j)a_j}{4n_j},
\end{align}
where $\nabla^S$ denotes the covariant derivative on $S$. For
$d=2$, if $s$ is the arclength and $a_j$ denotes the tangential
component, a single mode gives $-3a_j\pa_s a_j/(4n_j)$. This agrees
with the standing-wave coefficient at zero
slip length in Xie and Vanneste \cite[Eq.~(23)]{Xie2014Streaming}.

The right-hand side of \cref{eq:slip} can approximate any surface
gradient. Moreover, we can leave this sum unchanged and make
$\max_j(\|a_j\|_\infty/\sqrt{n_j})$ arbitrarily
small by distributing each term among sufficiently many well
separated frequencies. Hardy's inequality then allows us to absorb the contribution of
the normal derivative of the leading boundary layer in the energy
estimate. There remains the large gradient of the oscillating
velocity away from the boundary. To take advantage of the oscillations
in time we add to the kinetic energy a quadratic form involving
only the low frequencies of the Stokes operator. We construct the
approximate solution in \cref{sec:approx} and estimate the remainder
in \cref{sec:stability}.

\paragraph{The final time and the boundary values.}
In \cref{sec:finish} we first drive the fluid close to zero and
then use local null controllability. Starting again from rest at a
suitable time, we can approximate a prescribed velocity at time $T$.
In \cref{sec:admissible,sec:tracking} we treat the boundary control
problem with all components available. To change the boundary values
in a short time we use the fact that only the Leray projection of
the time derivative of the lifting enters the energy inequality.
This argument will also apply to normal controls.

\paragraph{A single scalar distributed control.}
In the plane we want to eliminate one component of the force by
adding a pressure gradient. For the pressure to have compact support,
the integral of that component on every line in the corresponding
direction must vanish. We obtain these cancellations as averages of
quadratic terms in \cref{sec:reduced}.

In dimension three take $e=e_3$. We have to prescribe the moments
of the force against the two horizontal translations and the rotation
about a vertical axis. If $G$ is invariant under all rotations about such an axis,
the leading term of the mean stress gives zero torque about this
axis. In \cref{sec:scalar} we show that the first correction due to
the boundary layer can produce a torque of either sign.

For exact controllability we need to estimate both the error at
the final time and the size of the scalar control. In
\cref{sec:iterate,sec:scalarstep} we use the adjoint equation to
estimate the error after an interval of free evolution. The error
then decreases fast enough for the controls on successive intervals
to define a single smooth control.

\paragraph{Control by the normal velocity.}
In \cref{sec:smooth} we first construct smooth vector boundary
controls. To replace them by normal controls we use a different
boundary layer in \cref{sec:normal}. This time the leading velocity
has a nonzero normal component of order $\delta^{-1/2}$ at the wall.
Its product with the normal derivative of the oscillating layer is
of order $\delta^{-2}$. By choosing the direction of propagation
of waves along the boundary we can prescribe the mean tangential
velocity produced by this term, up to an arbitrarily small error.
In \cref{sec:normalexact} we estimate this error in terms of the
initial distance to the reference trajectory. This enables us to
apply the same iteration as for the distributed control.

\section{Potential flows and the return method}\label{sec:potential}

We first allow $f$ in \cref{eq:interior} to have $d$ nonzero
components. We call $w_0$ a regular initial velocity if it is the
value of a free trajectory at a time in the interior of an interval
on which this trajectory is smooth up to the boundary. In particular,
$w_0=0$ is admissible. The following result is the common step in
the proofs of the four theorems.

\begin{proposition}\label{prop:short}
Let $w_0$ be a regular initial velocity in $G$, $y_*\in V(G)$ and
$\eta>0$. For every $T_0>0$ there exist $\e\in(0,T_0)$,
$f\in C_c^\infty((0,\e)\times\omega)^d$ and a strong solution of
\cref{eq:interior} on $[0,\e]$ with $u_*=w_0$ such that
\begin{align*}
 \|u(\e,\cdot)-y_*\|_{H^1(G)}<\eta .
\end{align*}
\end{proposition}

We shall complete the proof in \cref{sec:stability}. The time $\e$
is chosen in the construction. We shall prescribe the final time
in \cref{sec:finish}.

\subsection{Approximation by harmonic potentials}

Let $S=\pa G$ and fix two open balls $B\Subset B'\Subset\omega$.
We shall use smooth vector fields $A$ on $\overline G$ satisfying
\begin{align}\label{eq:pot}
 \dv A=0\text{ in }G,\qquad A\cdot\nOut=0\text{ on }S,\qquad
 A=\nabla\phi\text{ on }\overline G\setminus B
\end{align}
for some $\phi\in C^\infty(\overline G)$. Given $h\in C_c^\infty(B)$
with $\int_B h=0$, let $\phi$ solve
\begin{align}\label{eq:neumann}
 \begin{cases}
 \Delta\phi=h &\text{in }G,\\
 \pa_{\nOut}\phi=0 &\text{on }S,\\
 \int_G\phi=0 .
 \end{cases}
\end{align}
To obtain $A$, subtract from $\nabla\phi$ a smooth vector field
compactly supported in $B$ with divergence $h$. We recall the
construction since we shall need it with prescribed support later.
Cover $\supp h$ by finitely many boxes compactly contained in $B$
whose union is connected. Using a partition of unity, decompose
$h$ into functions supported in these boxes. Transfer their integrals
along a spanning tree of the intersection graph, using functions
of integral one supported in the intersections. Each summand now
has integral zero. For such a summand $g$ on a box, let
$\bar g(x')=\int g(s,x')\dd s$, where $x'=(x_2,\ldots,x_d)$.
Take as first component the primitive in $x_1$, vanishing on the
left, of $g(x_1,x')-\rho(x_1)\bar g(x')$, where $\rho$ is smooth,
compactly supported in the first coordinate interval and has integral
one. Solve the same problem for $\bar g$ in the remaining variables
and multiply the resulting field by $\rho$. This construction is
linear for fixed boxes and cutoffs.

We need to prescribe the velocity at an interior point and to
approximate a potential on the whole boundary.

\begin{lemma}\label{lem:runge}
At every $x\in G\setminus\overline B$ the vectors $\nabla\phi(x)$
from \cref{eq:neumann} span $\R^d$. For every integer $k\geq0$,
the functions $\phi|_S+c$, with $\phi$ from \cref{eq:neumann}
and $c\in\R$, are dense in $C^k(S)$.
\end{lemma}

\begin{proof}
Let $Nf$ solve the normalized Neumann problem with right-hand side
$f-|G|^{-1}\int_G f$. The map $N$ is continuous on $C^\infty(\overline G)$
by Neumann regularity. For a continuous linear functional $\ell$ on
$C^k(S)$ annihilating the traces and constants, define
$D(f)=\ell((Nf)|_S)$. For every $\psi\in C^\infty(\overline G)$ with
$\pa_{\nOut}\psi=0$,
\begin{align}\label{eq:D}
 D(\Delta\psi)=\ell(\psi|_S).
\end{align}
In the interior $D$ is harmonic in distributions. Since it annihilates
the mean-zero tests on $B$, it is constant there, hence constant on
$G$. Subtracting a suitable multiple of $f\mapsto\int_G f$ leaves
\cref{eq:D} unchanged and gives a functional supported on $S$.

This last functional has finite order, say $q$, and depends only on the
normal jets of $f$ through order $q$ on $S$. Indeed, when these jets
vanish, multiplication by a cutoff in a collar of width $\rho$ gives
a function tending to zero in $C^q$ as $\rho\downarrow0$, by Taylor's
formula. It has the same value under the functional as $f$. Now take
$\psi|_S=\pa_{\nOut}\psi|_S=0$. In normal coordinates the leading normal
term of $\Delta$ is $\pa_r^2$. We can prescribe all the normal jets
of $\Delta\psi$ through order $q$ by specifying the jets of $\psi$
of orders $2,\ldots,q+2$ successively and cutting off the resulting
polynomial in $r$. Thus \cref{eq:D} makes the boundary-supported
functional zero. Arbitrary smooth traces of Neumann test functions
and density give $\ell=0$. Hahn--Banach proves the trace assertion.

For the point assertion suppose $\xi\cdot\nabla\phi(x)=0$ for every
such $\phi$. Use $D(f)=\xi\cdot\nabla Nf(x)$ instead. It is harmonic
on $G\setminus\{x\}$ and constant on $B$, so is constant on the
punctured domain by connectedness. For interior tests
$D(\Delta\psi)=\xi\cdot\nabla\psi(x)$. After subtraction of a constant
distribution, $D$ in the interior is a distribution supported at $x$.
The Laplacian of a nonzero finite sum of derivatives of a point mass
has order at least two, as seen from the highest homogeneous polynomial
of its Fourier transform. Hence $\xi=0$.
\end{proof}

\subsection{Construction of a return flow}

The first assertion of \cref{lem:runge} allows us to bring any
given point of $G$ into $B'$ and then bring it back to its initial
position. We need a single flow for all points of a compact set.

\begin{lemma}\label{lem:motion}
Let $K$ be a compact subset of $G$. There exist a finite covering
of $K$ by open sets $O_i\Subset G$, pairwise disjoint open intervals
$J_i\Subset(0,1)$ and a smooth time-dependent field $A$ satisfying
\cref{eq:pot}, compactly supported in time in $(0,1)$, such that
the flow $X_s$ of $A$ starting at time zero satisfies
\begin{align*}
 X_1=\operatorname{id},\qquad X_s(\overline O_i)\subset B'
               \quad(s\in J_i),\qquad A=0\quad\text{on }J_i .
\end{align*}
\end{lemma}

\begin{proof}
The open set $G\setminus\overline B$ is path connected. Segments of
a path through the ball can be routed along a slightly larger concentric
sphere inside $G$. We say that two points of this open set are equivalent if one
can be reached from the other by following successively the flows
of finitely many fields satisfying \cref{eq:pot}, in either time
direction and without leaving the open set. Each class is open by
the inverse function theorem applied to the successive flow times of
$d$ fields spanning at the point. There is only one class. Thus each
point outside $B'$ can be moved into $B'\setminus\overline B$. For
points already in $B'$ use the identity. Continuity gives neighborhoods
whose closures are moved into $B'$. Choose a finite subcover of $K$.
For each of these neighborhoods we follow the chosen flows, set
$A=0$ on a nonempty interval $J_i$ and follow the inverse flows
in reverse order. Each signed flow time is realized by multiplying
the field by a smooth function of time with this integral. The
flow map at the end of each such interval of motion is the identity.
We can thus perform the finitely many motions successively in $(0,1)$.
\end{proof}

\subsection{Approximation of a tangential gradient}

We now use the second assertion of \cref{lem:runge}. In the formula
for the mean velocity \cref{eq:slip} we have to approximate a given
gradient while keeping each $\|a_j\|_\infty/\sqrt{n_j}$ small.

\begin{lemma}\label{lem:synthesis}
Let $I$ be a bounded open interval, and let $g=\nabla^S q$ for
$q\in C_c^\infty(I\times S)$. For every integer $k\geq0$ and
$\rho,\kappa>0$ there exist finitely many fields $A_1,\ldots,A_N$ satisfying \cref{eq:pot},
smooth and compactly supported in time in $I$, and positive
integers $n_1,\ldots,n_N$ with $n_{j+1}\geq4n_j$ for $1\leq j<N$
such that, for $a_j=A_j|_S$,
\begin{align}\label{eq:syn}
 \|\SSS(a_1,\ldots,a_N)-g\|_{C^k(\overline I\times S)}<\rho,\qquad
 \max_j\frac{\|a_j\|_{L^\infty(I\times S)}}{\sqrt{n_j}}\leq\kappa .
\end{align}
\end{lemma}

\begin{proof}
For a surface gradient $a$, $\nabla^S_a a=\nabla^S |a|^2/2$.
With the surface metric used to identify vectors and covectors, set
$M=\sum\limits_j a_j\otimes a_j/n_j$. Then
\begin{align}\label{eq:stress}
 \SSS(a_1,\ldots,a_N)=-\tfrac14\biggl(2\dv_S M-\tfrac12\nabla^S\tr M\biggr).
\end{align}
For $M=\sigma\,\operatorname{Id}_{TS}$ this gives
$-(4-m)\nabla^S\sigma/8$, where $m=d-1$. Choose $\chi\in C_c^\infty(I)$
equal to one on the time support of $q$ and choose $C$ so large that
$h=\chi\sqrt{C-8q/(4-m)}$ is smooth. Then $\sigma=h^2$ yields $g$.

Let $X_\ell$ be the restrictions of the ambient coordinates to $S$.
For each $\ell=1,\dots,d$ take the pair of scalars
$k_0^{-1}h\sin(k_0 X_\ell)$ and $k_0^{-1}h\cos(k_0 X_\ell)$.
The sum of the tensor squares of their gradients over all pairs is
\begin{align*}
 h^2\operatorname{Id}_{TS}
        +d k_0^{-2}\nabla^S h\otimes\nabla^S h .
\end{align*}
This identity follows by differentiating the pair and using the
orthogonal projection from $\R^d$ onto $TS$. The error tends to zero
in every fixed $C^r$ norm. Choose $k_0$ first. Approximate these
scalars in $C^{k+2}$, up to spatial constants depending on time,
by traces of potentials from \cref{eq:neumann} with smooth time
coefficients supported in $I$. Indeed, a time Fourier expansion of
the zero extensions on a larger circle, truncated and multiplied by
a cutoff, first reduces the approximation to finitely many spatial
functions. Apply \cref{lem:runge} to each. By \cref{eq:stress} this
gives the required accuracy for a sum of tensor squares of actual
traces $b_\ell$ of vector fields.

Replace each $b_\ell$ by $M_0$ copies of $b_\ell/\sqrt{M_0}$ with
$M_0$ so large that every copy has supremum at most $\kappa$.
Enumerate the copies, take $n_j=4^{j-1}$ and multiply the entire
$j$th field by $\sqrt{n_j}$. This leaves the tensor in
\cref{eq:stress} unchanged and proves \cref{eq:syn}.
\end{proof}

\section{Construction of the slow trajectory}\label{sec:short}

We first construct a solution $U$ which reaches a neighborhood of
$y_*$ in a short time and satisfies $U\cdot\nOut=0$ on $S$. The
point is to arrange that its tangential trace be exactly of the
form \cref{eq:slip}. In the next two sections we shall cancel this
trace by adding rapidly oscillating velocities.

We denote by $\PP$ the Leray projection from $L^2(G)^d$ onto $H(G)$
and by $\AAst=-\PP\Delta$ the Dirichlet Stokes operator with domain
$H^2(G)^d\cap V(G)$. Throughout the paper $C$ denotes a positive constant which may
change from one inequality to the next. We specify the parameters
with respect to which the estimates are uniform.
We use the usual Stokes estimate
$\|v\|_{H^2}\leq C\|\AAst v\|_2$, the spectral resolution of $\AAst$,
and local strong solvability for $V(G)$ data with $L^2$ forcing.
See, for example, \cite[Chapters 1 and 3]{Temam2001NS}. The $L^p(G)$
norm is denoted by $\|\cdot\|_p$. We write
$\NN(u,p)=\pa_t u+(u\cdot\nabla)u-\Delta u+\nabla p$ and
$(Du)_{ij}=\pa_j u_i$. For a tensor $M$ we use the convention
$(\dv M)_i=\sum\limits_j\pa_j M_{ij}$, so that
$\dv(u\otimes v)=(v\cdot\nabla)u$ if $\dv v=0$.

\subsection{A divergence-free lifting of the tangential velocity}

On $S$ write $\nIn=-\nOut$ for the inward normal. In a fixed tubular
neighborhood, set
\begin{align*}
 x&=\Phi_r(y)=y+r\nIn(y),\qquad y\in S,\quad 0\leq r<r_0,\\
 J(r,y)&=\det(D_S\Phi_r|_{T_yS}),\qquad P(r,y)=J^{-1}D_S\Phi_r .
\end{align*}
The tangent spaces of a parallel surface and of $S$ are identified
by translation in $\R^d$. We have $J>0$, $J(0)=1$, $P(0)=\operatorname{Id}$
on tangent vectors. For a tangent field $b(r,y)$ on $S$ and a scalar
$h(r,y)$ the divergence is
\begin{align}\label{eq:piola}
 \dv\bigl(Pb+J^{-1}\nIn h\bigr)=J^{-1}(\dv_S b+\pa_r h).
\end{align}
Indeed, the volume element is $J\dd r\dd S$ and the contravariant
components in these coordinates are $J^{-1}(b,h)$.
To lift a tangent field $b_0$ on $S$, choose a smooth $\beta_0$
supported in $[0,r_0)$ with $\beta_0(0)=1$ and
$\int_0^{r_0}\beta_0=0$. Set
\begin{align*}
 b=\beta_0(r)b_0,\qquad h=\Bigl(\int_r^{r_0}\beta_0(s)\dd s\Bigr)\dv_S b_0 .
\end{align*}
Extend $E b_0=Pb+J^{-1}\nIn h$ by zero outside the collar. Then
$\dv E b_0=0$, $(E b_0)|_S=b_0$ and, for space-time norms,
$\|E b_0\|_{C^k}\leq C_k\|b_0\|_{C^{k+1}}$.

We also recall a density fact used below. Any $v\in V(G)$ can be
approximated in $H^1$ by fields in $C_c^\infty(G)^d$ with zero
divergence. Extend by zero, push the extension into $G$ by the flow
of a smooth ambient vector field pointing strictly inward at $S$ and
use the divergence-preserving transformation
$v_{\rm new}(\Psi(x))=D\Psi(x)v(x)/\det D\Psi(x)$. The pushed fields
converge in $H^1$ by smooth approximation in the ambient space and
uniform bounds for these transformations. Mollify at a radius smaller
than the distance of the new support to $S$. The identical construction
in $L^2$ works for $H(G)$ since the zero extension has zero divergence
by the normal trace condition. This proves also the inclusion used in
\cref{sec:start}.

\subsection{Transport of a differential one-form}

Let $w_0,y_*$ and $\eta$ be as in \cref{prop:short}. Choose a
divergence-free $w_c\in C_c^\infty(G)^d$ such that
$\|w_0-y_*-w_c\|_{H^1}<\eta/3$. We shall transport $w_0$ so as to
obtain $w_0-w_c$ at the final time. For this purpose we apply
\cref{lem:motion} to $\supp w_c$. We use the notation $A(s)$,
$X_s$, $O_i$ and $J_i$ of that lemma and choose the potential
$\phi(s)$ smooth and zero near $s=0$ and $s=1$.
Let $\psi_i$ be smooth, supported in $O_i$ and summing to one near
$\supp w_c$. Let $\lambda_i$ decrease smoothly from one to zero with
$\supp\lambda_i'\Subset J_i$. We define $F$ by
\begin{align}\label{eq:pullback}
 F(s,X_s(x))=DX_s(x)^{-T}
       \Bigl(w_0(x)-w_c(x)+\sum_i\lambda_i(s)\psi_i(x)w_c(x)\Bigr).
\end{align}
Differentiating along trajectories gives
\begin{align}\label{eq:lie}
 \pa_sF+(A\cdot\nabla)F+(DA)^T F=H_0,\qquad
           \supp H_0\Subset(0,1)\times B' .
\end{align}
Indeed, the term containing $\lambda_i'$ is supported in
$X_s(\supp(\psi_i w_c))\subset B'$ whenever $\lambda_i'(s)\ne0$.
There is no divergence constraint on $\psi_i w_c$. Since $X_s$
preserves $S$ and $w_0$ vanishes there, $F|_S=0$.

Write $v=\PP F=F-\nabla q$ with $q$ of zero spatial mean. The Neumann
problem for $q$ has smooth data and $\pa_{\nOut} q=0$. Consequently
\begin{align}\label{eq:vwall}
 v|_S=-\nabla^S q,\qquad v(0)=w_0,\qquad v(1)=w_0-w_c .
\end{align}
Near $s=0$ and $s=1$ the map $X_s$ is the identity and each
$\lambda_i$ is constant. Hence $F$ is then equal to $w_0$ or to
$w_0-w_c$, respectively. In particular $q$ vanishes near both
endpoints.

Take $0<\e<1$, write $s=t/\e$ and define on $0\leq t\leq\e$
\begin{align}\label{eq:large}
 U_*&=\e^{-1}A(s)+v(s),\nonumber\\
 p_*&=-\e^{-2}\bigl(\pa_s\phi+|A|^2/2\bigr)
             +\e^{-1}\bigl(\pa_s q+A\cdot\nabla q\bigr).
\end{align}
The reason for transporting a one-form in \cref{eq:pullback} is
the identity
\begin{align*}
 (A\cdot\nabla)\nabla q+(DA)^T\nabla q=\nabla(A\cdot\nabla q).
\end{align*}
Thus the gradient removed by the Leray projection contributes only
to the pressure in \cref{eq:lie}. Moreover, outside $\overline{B'}$
we have $\Delta A=0$, $(A\cdot\nabla)A=\nabla(|A|^2/2)$ and
$(DA)^Tv=(v\cdot\nabla)A$. Substituting \cref{eq:large} in the
equation, we see that the coefficients of $\e^{-2}$ and $\e^{-1}$
vanish there. They also vanish throughout $G$ near the two time
endpoints. Consequently, with $R_*=-\Delta v+(v\cdot\nabla)v$,
\begin{align}\label{eq:resref}
 \NN(U_*,p_*)=f_*+R_*,\qquad f_*\in C_c^\infty((0,\e)\times\omega)^d .
\end{align}
By construction and \cref{eq:vwall},
\begin{align}\label{eq:refbounds}
 \sup_t\|R_*\|_2\leq C,\qquad
 \sup_t\|U_*\|_{C^2(\overline G)}\leq C/\e,\qquad
 U_*|_S=\nabla^S(\e^{-1}\phi-q)|_S .
\end{align}
Here and below in this section the constants may depend on the fixed
data of \cref{eq:pullback} but are independent of $\e$.

\subsection{Prescribing the tangential trace}

We use \cref{lem:synthesis} to approximate the trace in
\cref{eq:refbounds} and then solve away the remainder in
\cref{eq:resref}. The estimate for this second operation involves
only the sum in \cref{eq:slip}.

\begin{proposition}\label{prop:slow}
Let $w_0$ be a regular initial velocity, $y_*\in V(G)$ and
$\eta,\kappa>0$. For arbitrarily small $\e>0$ there exist fields
$A_j$ and integers $n_j$ as in \cref{lem:synthesis} on $I=(0,\e)$,
with $\max_j(\|a_j\|_\infty/\sqrt{n_j})\leq\kappa$, a control
$f_*\in C_c^\infty(I\times\omega)^d$ and a smooth solution
$(U,p_U)$ on $\overline I\times\overline G$ of
\begin{align}\label{eq:slow}
 \begin{cases}
 \NN(U,p_U)=f_*,\quad\dv U=0 &\text{in }I\times G,\\
 U=\SSS(a_1,\ldots,a_N) &\text{on }I\times S,\\
 U(0,\cdot)=w_0 &\text{in }G
 \end{cases}
\end{align}
such that $\|U(\e)-y_*\|_{H^1}<\eta$.
\end{proposition}

\begin{proof}
\step{Step~1. Correction of the trace}
Apply \cref{lem:synthesis} to $U_*|_S$ with $k=3$ and $\rho=\e^2$.
Set $U_b=U_*+E(\SSS(a_1,\ldots,a_N)-U_*|_S)$. The added field vanishes near
both time endpoints and has $C^2(\overline I\times\overline G)$
norm at most $C\e^2$. In particular the change in the convective
term is $O(\e)$ by \cref{eq:refbounds}. Thus, if
$R_b=\NN(U_b,p_*)-f_*$, we have
\begin{align*}
 \sup_t\|R_b\|_2\leq C,\qquad
 \sup_t\|U_b\|_{C^2(\overline G)}\leq C/\e .
\end{align*}

\step{Step~2. Estimate of the remainder}
We look for $U=U_b+w$ and $p_U=p_*+\pi$. By construction $w$
satisfies
\begin{align}\label{eq:shortw}
 \begin{cases}
 \pa_t w-\Delta w+(U_b\cdot\nabla)w+(w\cdot\nabla)U_b
                 +(w\cdot\nabla)w+\nabla\pi=-R_b,\\
 \dv w=0,\qquad w|_S=0,\qquad w(0)=0 .
 \end{cases}
\end{align}
Testing by $w$ and using tangency gives
$\frac{\mathrm d}{\mathrm dt}\|w\|_2\leq C\e^{-1}\|w\|_2+C$
with the usual regularization at zero. Thus $\sup_t\|w\|_2\leq C\e$
on the interval of existence up to $\e$.

A direct estimate of $(U_b\cdot\nabla)w$ in $L^2$ would give
a coefficient of order $\e^{-2}$ in the $H^1$ energy inequality.
To obtain a coefficient of order $\e^{-1}$ we write
\begin{align*}
 (U_b\cdot\nabla)w+(w\cdot\nabla)U_b=[U_b,w]+2(w\cdot\nabla)U_b,
\end{align*}
where $[U_b,w]=(U_b\cdot\nabla)w-(w\cdot\nabla)U_b$.
For $w\in D(\AAst)$ the bracket belongs to $V(G)$. Its divergence is
zero, and its trace vanishes since $U_b$ is tangent and the tangential
derivatives of the zero trace of $w$ vanish. Consequently
\begin{align*}
 |([U_b,w],\AAst w)|=|(\nabla[U_b,w],\nabla w)|
       \leq C\e^{-1}\|\nabla w\|_2^2 .
\end{align*}
Here the integral of $(U_b\cdot\nabla)\nabla w:\nabla w$ vanishes.
For the second term we use the $L^2$ estimate just proved, since
\begin{align*}
 2|((w\cdot\nabla)U_b,\AAst w)|
 \leq\tfrac14\|\AAst w\|_2^2+C\e^{-2}\|w\|_2^2
 \leq\tfrac14\|\AAst w\|_2^2+C .
\end{align*}
In either dimension,
\begin{align}\label{eq:self}
 |((w\cdot\nabla)w,\AAst w)|
    \leq C\|\nabla w\|_2^{3/2}\|\AAst w\|_2^{3/2}
    \leq \tfrac14\|\AAst w\|_2^2+C\|\nabla w\|_2^6 ,
\end{align}
using $H^1\hookrightarrow L^6$ and interpolation for $\|\nabla w\|_3$.
Testing \cref{eq:shortw} by $\AAst w$, we conclude that
$Y=\|\nabla w\|_2^2$ satisfies
\begin{align*}
 Y'+c\|\AAst w\|_2^2\leq C\e^{-1}Y+C Y^3+C .
\end{align*}
While $Y\leq1$, Gronwall gives $Y\leq C\e$ up to time $\e$.
For $\e$ sufficiently small this precludes a first time at which $Y=1$. The estimates
hold for Stokes Galerkin approximations and yield a strong solution
on the whole interval, with
$\|U(\e)-(w_0-w_c)\|_{H^1}\leq C\sqrt\e$.

\step{Step~3. Regularity up to the boundary}
Near $t=0$, $U$ agrees with the smooth free trajectory through
$w_0$ by uniqueness of strong solutions. Indeed both the force
and the boundary velocity vanish there. Let $\ell$ be a smooth
solenoidal lifting of the trace. For $0<h<\e$ write
$U^h(t)=U(t+h)$ and $\delta_h U=(U^h-U)/h$ on $[0,\e-h]$.
Then $z=\delta_h(U-\ell)$ has zero trace and satisfies
\begin{align*}
 &\pa_t z-\Delta z+(U^h\cdot\nabla)z+(z\cdot\nabla)U+\nabla\pi_h=F_h,\\
 &F_h=\delta_h(f_*-\ell_t+\Delta\ell)
       -(U^h\cdot\nabla)\delta_h\ell-(\delta_h\ell\cdot\nabla)U .
\end{align*}
Since $U\in C(\overline I;H^1)$, $F_h$ is bounded in $L^2_t L^2_x$
uniformly in $h$. Testing by $z$ eliminates the transport by $U^h$.
The stretching term is bounded by
\begin{align*}
 C\|\nabla U\|_2\|z\|_4^2
 \leq \tfrac14\|\nabla z\|_2^2+
       C(1+\|\nabla U\|_2^4)\|z\|_2^2
\end{align*}
uniformly in the time increment. Starting in the initial interval
of smoothness gives $U_t\in L^\infty_t L^2_x\cap L^2_t H^1_x$.
The Stokes estimate and the inequality
$\|(U\cdot\nabla)U\|_2\leq C\|U\|_{H^1}^{3/2}\|U\|_{H^2}^{1/2}$
give $U\in L^\infty H^2$. For each fixed $h$ the difference
quotient $z$ is strong, so we can test its equation by $\AAst z$.
Both mixed terms have $L^2$ norm at most $C\|\nabla z\|_2$,
uniformly in $h$, by $H^2\hookrightarrow L^\infty$ and
$\|\nabla U\|_3\leq C\|U\|_{H^2}$. This gives uniform bounds for
$z$ in $L^\infty_t H^1_x\cap L^2_t H^2_x$ and, by projection, for
$z_t$ in $L^2_t L^2_x$. Passing to the limit gives the strong
regularity of $U_t$. For the induction we use
\begin{align}\label{eq:xprod}
 \|(v\cdot\nabla)u\|_{L^2_t L^2_x}
     \leq C\|v\|_{L^2_t H^2_x}\|u\|_{L^\infty_t H^1_x}.
\end{align}
Apply the same argument to $\delta_h\pa_t^m(U-\ell)$ once the time
derivatives through order $m$ are strong. Each additional product
in the source involves only these derivatives or their time
averages, since $\delta_h\pa_t^j U$ is an average of $\pa_t^{j+1}U$
for $j<m$. Thus \cref{eq:xprod} bounds the source uniformly.
Elliptic regularity for the Stokes system gives all spatial
derivatives. Finally,
$\|U(\e)-y_*\|_{H^1}\leq C\sqrt\e+\eta/3<\eta$ for $\e$ small
enough.
\end{proof}

\section{Oscillating boundary layers}\label{sec:layers}

We now explain the choice of the boundary value in \cref{eq:slow}.
Fix $\e$, the solution $U$, the control $f_*$ and the finite family
$(A_j,n_j)$ given by \cref{prop:slow}. From now on, unless otherwise
specified, the constants may depend on these data and are independent
of $\delta$. We introduce the fast time variable $\theta=t/\delta^2$
and, near $S$, the fast normal variable $z=r/\delta$. We denote by
$\av{\cdot}$ the average with respect to $\theta$ on
$\TT=\R/(2\pi\mathbb Z)$. Set
\begin{align*}
 a(t,\theta,x)=\sum_j A_j(t,x)\cos(n_j\theta),\qquad
 \alpha=a|_S=\sum_j a_j(t,y)\cos(n_j\theta).
\end{align*}
We regard $t$ and $\theta$ as independent until we evaluate at
$\theta=t/\delta^2$. The time derivative and the principal part
of the heat operator in the fast variables are given respectively by
\begin{align*}
 D_\delta=\pa_t+\delta^{-2}\pa_\theta,\qquad
 \HH=\pa_\theta-\pa_z^2 .
\end{align*}
We call a function of $(t,\theta,y,z)$ a decaying profile
if it is smooth, has finitely many angular Fourier modes, vanishes
near the time endpoints and, with each derivative used below, is
$O(e^{-c z})$ for some $c>0$. Polynomial factors in $z$ are absorbed
by reducing $c$.

\subsection{Solenoidal layers and their normal traces}

For a tangential decaying profile $F$, put
\begin{align}\label{eq:lift}
 Q_F(t,\theta,y,z)&=\int_z^\infty\dv_S F(t,\theta,y,s)\dd s,\nonumber\\
 \LL_\delta F&=P(r)F^\delta(t,\theta,y,z)
           +\delta J^{-1}\nIn Q_{F^\delta}(t,\theta,y,z),
              \qquad z=r/\delta .
\end{align}
Here we truncate the profile in the collar without changing its
integral. More precisely, take a fixed smooth cutoff $\chi$ equal to
one near $0$ and supported in $[0,r_0)$, and a smooth bump $\beta$
of integral one in $(1,2)$. For small $\delta$ define
\begin{align}\label{eq:trunc}
 F^\delta(z)=\chi(\delta z)F(z)
   +\beta(z)\int_0^\infty(1-\chi(\delta s))F(s)\dd s .
\end{align}
We extend the lifting by zero outside the collar. It is divergence-free
by \cref{eq:piola}. Since \cref{eq:trunc} preserves both the value
at zero and the integral in $z$, the trace at $r=0$ is
\begin{align}\label{eq:lifttrace}
             F(0)+\delta\nIn Q_F(0),
\end{align}
where a zero in a profile denotes $z=0$. Also
$\int_S Q_F(0)\dd S=0$ by surface integration by parts.
Write $B_F=\nabla b_F$ for the harmonic gradient on $G$ given by
\begin{align}\label{eq:harm}
 \begin{cases}
 \Delta b_F=0 &\text{in }G,\\
 \pa_{\nIn} b_F=-Q_F(0)&\text{on }S,\\
 \int_G b_F=0 .
 \end{cases}
\end{align}
We use the \emph{inward} derivative in this formula. It follows that
$\LL_\delta F+\delta B_F$ is tangent at the wall. In collar
computations $F^\delta$ may be replaced by $F$, and $Q_{F^\delta}$
by $Q_F$, with errors bounded by $C_N\delta^N e^{-c'z}$ for any $N$
and a smaller $c'>0$, also after any fixed number of differentiations.
This follows from exponential decay where $\chi(\delta z)\ne1$ and
from the support of the restoring bump. We multiply scalar pressure
profiles by $\chi(r)$, with the same convention on errors.

We will use the following elementary half-line calculation. For a
decaying tangential source $C$ and smooth trigonometric polynomial
boundary value $h$ with compact time support, a decaying profile
$F$ solving
\begin{align}\label{eq:cell}
 \HH F=-C,\qquad F(0)=h
\end{align}
exists precisely when
\begin{align}\label{eq:cellcond}
 \av{h}=\int_0^\infty z\av{C}(z)\dd z .
\end{align}
Indeed $\av{F}(z)=\int_z^\infty(s-z)\av{C}(s)\dd s$. For a nonzero
Fourier mode $k$, take $\mu_k^2=\ii k$ with $\re\mu_k>0$ and use
\begin{align*}
 F_k(z)=h_k e^{-\mu_k z}
  -\int_0^\infty
      \frac{e^{-\mu_k|z-s|}-e^{-\mu_k(z+s)}}{2\mu_k}\,C_k(s)\dd s .
\end{align*}
The formulas give decay with derivatives as well as uniqueness.

\subsection{The leading boundary layer}

For an outer field $Y$, a layer $L$ and a layer pressure $\Pi$, denote
the additional terms in the momentum equation by
\begin{align}\label{eq:extra}
 \mathcal D_\delta(Y,L,\Pi)
  &=(D_\delta-\Delta)L
       +(Y\cdot\nabla)L+(L\cdot\nabla)Y+(L\cdot\nabla)L+\nabla\Pi .
\end{align}
In particular, all pure outer terms have been subtracted. Put
\begin{align}\label{eq:theta}
 \Theta(t,\theta,y,z)&=-\sum_j a_j(t,y)
             \re e^{\ii n_j\theta-\mu_{n_j} z},&
 b&=B_\Theta .
\end{align}
Then $\HH\Theta=0$, $\Theta(0)=-\alpha$, and $\av b=0$.
We compute the coefficient of $\delta^{-2}$ in
$\mathcal D_\delta$ with
\begin{align*}
 Y=\delta^{-1}a+b+U+O(\delta),\qquad
 L=\delta^{-1}\LL_\delta\Theta,\qquad \Pi=0 ,
\end{align*}
where the outer remainder is smooth and $O(\delta)$ with its spatial
derivatives. The term of order $\delta^{-3}$ is zero. Write the
coefficient of $\delta^{-2}$ as $C_0+\nIn D_0$, with $C_0$ tangent.
Define
\begin{align*}
 K_0&=2\pa_rP(0)+\pa_r(\log J)(0)\operatorname{Id}_{TS},\\
 N_0(z)&=-\int_0^z\dv_S(\alpha+\Theta)(s)\dd s ,\qquad
 \mathrm{II}(v,w)=\nIn\cdot D_v w\quad (v,w\text{ tangent on }S).
\end{align*}
With this choice of sign for the second fundamental form,
\begin{align}\label{eq:cell0}
 C_0&=-K_0\pa_z\Theta
       +\nabla^S_{\alpha+\Theta}(\alpha+\Theta)
       -\nabla^S_\alpha\alpha+N_0\pa_z\Theta,\nonumber\\
 D_0&=\mathrm{II}(\alpha+\Theta,\alpha+\Theta)
                         -\mathrm{II}(\alpha,\alpha) .
\end{align}
Both coefficients decay exponentially.

To verify the formula, in Cartesian components the Laplacian is
\begin{align}\label{eq:lap}
 \Delta=\pa_r^2+\pa_r(\log J)\pa_r+\Delta_{S_r},\qquad S_r=\Phi_r(S).
\end{align}
The heat terms with two fast derivatives vanish for $\Theta$ and
$Q_\Theta$, since $\HH Q_\Theta=0$. In the tangential part of
$-\Delta(\delta^{-1}P\Theta)$ the one-fast-derivative term gives
$-K_0\pa_z\Theta$ at order $\delta^{-2}$. The normal derivative of
the outer normal velocity satisfies $\pa_r(a\cdot\nIn)|_S=-\dv_S\alpha$
by incompressibility. Hence the normal velocity of $Y+L$ to order
one at $r=\delta z$ is
\begin{align*}
 -z\dv_S\alpha+b|_S\cdot\nIn+Q_\Theta(z)
      =-z\dv_S\alpha-Q_\Theta(0)+Q_\Theta(z)=N_0(z).
\end{align*}
Multiplication by the leading normal derivative of $L$ gives the
last term of $C_0$. The tangential transport to order $\delta^{-2}$
is the ambient derivative along $\alpha+\Theta$ of $\alpha+\Theta$
minus the corresponding pure outer term along $\alpha$. Splitting
this derivative into tangent and normal parts gives the remaining
terms of \cref{eq:cell0}. In particular the leading curvature
contribution in the normal direction can be removed by the pressure
$\delta^{-1}\Pi_0$, where
\begin{align}\label{eq:pi0}
 \Pi_0(z)=\int_z^\infty D_0(s)\dd s .
\end{align}

\subsection{Computation of the mean tangential velocity}

For a vector field $v$ on $S$, set $[v]_\ta=v-(v\cdot\nOut)\nOut$.
In order to cancel $C_0$ and the tangential velocity of order
one on $S$, we have to find a decaying solution of
\begin{align}\label{eq:V}
 \begin{cases}
 \HH V_0=-C_0 &\text{for }z>0,\\
 V_0(0)=-U|_S-[b]_\ta|_S .
 \end{cases}
\end{align}
Let us check \cref{eq:cellcond}. The curvature term
$-K_0\pa_z\Theta$ has zero mean by \cref{eq:theta}. By orthogonality
we can compute the contributions of the different frequencies
separately. Fix $n_j=\ell$, set $\mu=\mu_\ell$ and write
\begin{align*}
 F(z)=1-e^{-\mu z},\qquad H(z)=z-F(z)/\mu .
\end{align*}
The contribution to $\alpha+\Theta$ is
$a_j\re(e^{\ii\ell\theta}F)$ and the contribution to $N_0$ is
$-(\dv_S a_j)\re(e^{\ii\ell\theta}H)$. Since $\av{\re(u e^{\ii\ell\theta})\re(v e^{\ii\ell\theta})}
=\tfrac12\re(u\bar v)$, the coefficients of
$\nabla^S_{a_j}a_j$ and $(\dv_S a_j)a_j$ in
$\int_0^\infty z\av{C_0}\dd z$ are respectively
\begin{align}\label{eq:moments}
 \tfrac12\int_0^\infty z(|F|^2-1)\dd z
   &=\tfrac12\bigl(-2\re(\mu^{-2})+(\mu+\bar\mu)^{-2}\bigr)
       =\frac{1}{4\ell},\nonumber\\
 -\tfrac12\re\int_0^\infty zH\overline{F'}\dd z
   &=-\tfrac12\re\biggl[\frac{2}{\bar\mu^2}
       -\frac{\bar\mu}{\mu}
        \biggl(\frac{1}{\bar\mu^2}-\frac{1}{(\mu+\bar\mu)^2}\biggr)\biggr]
       =\frac{1}{2\ell}.
\end{align}
Here $\mu=(1+\ii)\sqrt{\ell/2}$. Summing \cref{eq:moments} and
using \cref{eq:slip,eq:slow}, we obtain
\begin{align*}
 \int_0^\infty z\av{C_0}(z)\dd z=-\SSS(a_1,\ldots,a_N)=-U|_S
     =\av{-U|_S-[b]_\ta|_S}.
\end{align*}
Hence \cref{eq:cell,eq:cellcond} give a unique decaying profile
$V_0$. We cancel the normal component of $\LL_\delta V_0$ on $S$
by adding $\delta b_1$, with $b_1=B_{V_0}$. The mean of $b_1$ need
not vanish.

\section{An approximate solution satisfying the no-slip condition}\label{sec:approx}

The preceding construction cancels the terms of order $\delta^{-3}$
and $\delta^{-2}$ in the boundary layer. We shall also cancel the
term of order $\delta^{-1}$ there and all terms down to order one
in the interior. This will give an error of order $\delta$ in
$H^{-1}(G)$, which we use in dimension three. Let
\begin{align*}
 \BB(v,w)=(v\cdot\nabla)w+(w\cdot\nabla)v .
\end{align*}
For a periodic function of zero mean, $\pa_\theta^{-1}$ denotes
its periodic primitive of zero mean. The interaction of
$\delta^{-1}a$ with $U$ in the interior leads us to introduce
\begin{align}\label{eq:c}
 c=-\pa_\theta^{-1}\PP\BB(a,U).
\end{align}
The projection acts in space for each $(t,\theta)$. In particular,
$c$ is divergence-free, tangent to $S$ and a sum of sine modes.
We start with the outer velocity $Y_0$ and the boundary layer $L_0$
given by
\begin{align*}
 Y_0=\delta^{-1}a+b+U+\delta(b_1+c),\qquad
 L_0=\delta^{-1}\LL_\delta\Theta+\LL_\delta V_0 .
\end{align*}

\subsection{The term of order \texorpdfstring{$\delta^{-1}$}{1/delta} in the boundary layer}

To retain the variation of the geometry of the parallel surfaces,
we first compute the coefficient by differentiation. In
\cref{eq:extra} take $Y=Y_0$, $L=L_0$ and $\Pi=\delta^{-1}\Pi_0$.
Use the untruncated profiles, differentiate in physical coordinates
first, then put $r=\delta z$. Denote the resulting expression
multiplied by $\delta^3$ by $R(\delta;t,\theta,y,z)$. Define
\begin{align}\label{eq:coefficient}
 C_1+\nIn D_1=\tfrac12\pa_\delta^2 R(0;t,\theta,y,z),\qquad C_1\cdot\nIn=0.
\end{align}
This prescription uses only quantities already determined. We record
the precise expansion it gives, now with cutoffs restored,
\begin{align}\label{eq:DL0}
 \mathcal D_\delta(Y_0,L_0,\delta^{-1}\Pi_0)
      =\delta^{-1}(C_1+\nIn D_1)+O(e^{-c_*z})
\end{align}
in the collar, with $c_*>0$. Here and below an exponentially decaying
bound is uniform in $t,\theta,y$.

Indeed, each term of $\mathcal D_\delta$ contains a profile or one
of its derivatives. The most negative power
is $\delta^{-3}$, since each fast normal derivative contributes a
factor $\delta^{-1}$ and the fast time derivative a factor $\delta^{-2}$.
After multiplication by $\delta^3$ all terms are products of nonnegative powers of $\delta$,
smooth coefficients at $(t,\theta,\Phi_{\delta z}(y))$ or
$(\delta z,y)$, and profiles. Tangential derivatives use the smooth
inverse of $D_S\Phi_r$ on tangent vectors. Differentiating three times
in $\delta$ at fixed $z$ costs at most a constant times $(1+z)^3$
on the coefficients for $0\leq\delta z\leq r_0$ (take the collar
slightly smaller than the tubular radius). The profile factor gives
exponential decay. Thus $C_1,D_1$ are decaying profiles and Taylor's
formula applies uniformly with an exponentially decaying remainder.
The value at zero vanishes by $\HH\Theta=0$. The derivative at zero
is $C_0+\nIn D_0+\HH V_0+\nIn\pa_z\Pi_0=0$ by
\cref{eq:cell0,eq:pi0,eq:V}. This proves \cref{eq:DL0}, since the
cutoffs have errors of arbitrary order.

\step{Normal transport and curvature}
Let us make explicit the terms in \cref{eq:coefficient} that
depend on the normal velocity. The subscript $[0]$ denotes
evaluation at $r=0$ with $z$ kept fixed.
Write $\nabla_x^s$ for the physical spatial derivative with $z$ fixed
and $\BB^s$ for the corresponding mixed transport. Set
\begin{align*}
 T&=P(r)\Theta,\qquad
 D=P(r)V_0+J^{-1}\nIn Q_\Theta,\qquad W=J^{-1}\nIn Q_{V_0},\\
 H&=b+U,\qquad K=b_1+c,\qquad h=\pa_r\log J .
\end{align*}
Here $L_0=\delta^{-1}T+D+\delta W$ before truncation. Define
\begin{align*}
 \mathcal J&=-(2\pa_r+h)\pa_z,\qquad
 \mathcal K=\pa_t-\pa_r^2-h\pa_r-\Delta_{S_r},\\
 G_2^s&=((a+T)\cdot\nabla_x^s)(a+T)-(a\cdot\nabla)a,\\
 G_1^s&=\BB^s(a+T,H+D)-\BB(a,H).
\end{align*}
By \cref{eq:lap}, $D_\delta-\Delta$ on profiles is
$\delta^{-2}\HH+\delta^{-1}\mathcal J+\mathcal K$.
The part of the transport with $z$ fixed is
$\delta^{-2}G_2^s+\delta^{-1}G_1^s+O(e^{-c_*z})$.
The remaining part is
$((Y_0+L_0)\cdot\nIn)\delta^{-1}\pa_z L_0$.
The normal velocity at $r=\delta z$ is
$N_0+\delta N_1+O(\delta^2(1+z)^3)$, with
\begin{align*}
 N_1=\nIn\cdot\biggl[\tfrac12 z^2\pa_r^2a+z\pa_r(H+D)+K+W\biggr]_{[0]} .
\end{align*}
Collecting the coefficients gives
\begin{align*}
 C_1+\nIn D_1
  ={}&\bigl[z\pa_r(\HH D+\mathcal J T+G_2^s)
        +\HH W+\mathcal J D+\mathcal K T+G_1^s\bigr]_{[0]}\\
    &+N_1\pa_z\Theta
      +N_0\bigl[z\pa_r\pa_z T+\pa_z D\bigr]_{[0]}
      +\nabla^S\Pi_0 .
\end{align*}
The last term comes from the tangential part of
$\nabla(\delta^{-1}\Pi_0)$. In particular the normal value of $b_1$
enters through $N_1$, while the normal value of $c$ vanishes.

\step{Solvability of the boundary layer equation}
The normal component fixes the pressure
$\Pi_1(z)=\int_z^\infty D_1(s)\dd s$. To meet the compatibility
condition for the tangential component we add to the outer velocity
a field $\delta c_0$ independent of $\theta$. We take
\begin{align}\label{eq:freemean}
 c_0=E\Bigl(-\av{[b_1]_\ta|_S}
                  -\int_0^\infty z\av{C_1}(z)\dd z\Bigr).
\end{align}
Since $\av{c}=0$, \cref{eq:cellcond} gives a decaying solution of
\begin{align}\label{eq:V1}
 \begin{cases}
 \HH V_1=-C_1 &\text{for }z>0,\\
 V_1(0)=-[b_1+c+c_0]_\ta|_S .
 \end{cases}
\end{align}
Set $b_2=B_{V_1}$. The choice of $c_0$ in \cref{eq:freemean}
leaves \cref{eq:coefficient} unchanged. In the transport terms the
only spatial derivative of order $\delta^{-2}$ is the normal
derivative of the leading layer. Its coefficient changes by
$\delta c_0\cdot\nIn=O(\delta r)$ by tangency, so its contribution
to the change in \cref{eq:DL0} is $O(z e^{-c_*z})$.

\subsection{The approximate solution and the remainder}

The order-one mixed term in the outer equation is
\begin{align*}
 G_0=\BB(b,U)+\BB(a,c+c_0).
\end{align*}
It has mean zero. Indeed $b$ has zero mean, $c_0$ is independent
of $\theta$, and products of cosines in $a$ and sines in $c$ have zero
mean even after spatial differentiation. Put
\begin{align*}
 c_2=-\pa_\theta^{-1}\PP G_0,\qquad
 V_2(z)=-\gamma(z)[b_2+c_2]_\ta|_S ,
\end{align*}
where $\gamma$ is smooth, compactly supported in $[0,\infty)$,
$\gamma(0)=1$ and $\int_0^\infty\gamma=0$. The final fields are
\begin{align}\label{eq:app}
 Z&=\delta^{-1}a+b+\delta b_1+\delta^2 b_2,\nonumber\\
 Y&=Z+U+\delta(c+c_0)+\delta^2 c_2,\nonumber\\
 L&=L_0+\delta\LL_\delta V_1+\delta^2\LL_\delta V_2,\qquad
 u^a=Y+L .
\end{align}
All the fields in \cref{eq:app} are solenoidal. For the normal trace,
the pairs $(\Theta,b)$, $(V_0,b_1)$ and $(V_1,b_2)$ cancel by
\cref{eq:lifttrace,eq:harm}, and $Q_{V_2}(0)=0$. For the tangential
trace the coefficients at orders $\delta^{-1},1,\delta,\delta^2$ are
respectively
\begin{align*}
 &\alpha+\Theta(0),\qquad [b+U]_\ta|_S+V_0(0),\\
 &[b_1+c+c_0]_\ta|_S+V_1(0),\qquad [b_2+c_2]_\ta|_S+V_2(0).
\end{align*}
They all vanish. Thus $u^a|_S=0$ exactly. Moreover $u^a=U$ on fixed
neighborhoods of $t=0$ and $t=\e$ since all corrections vanish there.

We verify the estimates for both the layers and the outer equation.
First,
\begin{align}\label{eq:layerR}
 \mathcal D_\delta(Y,L,\delta^{-1}\Pi_0+\Pi_1)=O(e^{-c_*z})
\end{align}
in the collar, and is zero outside. To see this, the heat operator
on $\delta\LL_\delta V_1$ contributes
$\delta^{-1}\HH V_1+O(e^{-c_*z})$, and $\nabla\Pi_1$ contributes
$\delta^{-1}\nIn\pa_z\Pi_1+O(e^{-c_*z})$. These cancel
\cref{eq:DL0}. The heat operator on $\delta^2\LL_\delta V_2$ is
bounded with exponential decay. For the transport terms, the change
in the total field is $O(\delta)$ and its normal component is
$O(\delta^2(1+z))$ at $r=\delta z$ by tangency of $c_0$ and
\cref{eq:lift}. The tangential and normal derivatives of $L_0$
are of orders $\delta^{-1}e^{-c_*z}$ and $\delta^{-2}e^{-c_*z}$,
respectively. For $L-L_0$ the corresponding bounds are
$O(\delta e^{-c_*z})$ and $O(e^{-c_*z})$.
Moreover, $Y_0+L_0$ has size $O(\delta^{-1})$ and
normal component $O(1+z)$. Finally, $\nabla Y_0=O(\delta^{-1})$ and
$\nabla(Y-Y_0)=O(\delta)$. These bounds on the products in
\cref{eq:extra} give \cref{eq:layerR} after decreasing $c_*$.

For $\varphi_Z$ take the sum of the potentials from
\cref{eq:pot,eq:harm} with the same factors as in $Z$.
We choose the potentials of the $A_j$ to vanish near the time
endpoints, as in \cref{lem:synthesis}. Thus $\varphi_Z$ vanishes
there throughout $G$ and $Z=\nabla\varphi_Z$ off $B$. Set
\begin{align}\label{eq:forceZ}
 p_Z&=-D_\delta\varphi_Z-|Z|^2/2,\nonumber\\
 f_Z&=(D_\delta-\Delta)Z+(Z\cdot\nabla)Z+\nabla p_Z .
\end{align}
Since $\Delta Z=0$ and $DZ$ is symmetric off $B$, $f_Z$ is supported
in $\overline B$. This is an exact cancellation, including the
slow derivatives of the potentials. Define the zero-mean scalar
$q_m$ by
\begin{align*}
 \nabla q_m=(1-\PP)\bigl(\delta^{-1}\BB(a,U)+G_0\bigr).
\end{align*}
Using \cref{eq:slow,eq:c} and the definition of $c_2$ yields
\begin{align}\label{eq:outerR}
 &(D_\delta-\Delta)Y+(Y\cdot\nabla)Y+
       \nabla(p_U+p_Z-q_m)-f_*-f_Z \nonumber\\
 &\quad=\delta^{-1}\bigl(\pa_\theta c+\PP\BB(a,U)\bigr)
          +\pa_\theta c_2+\PP G_0+O(\delta)=O(\delta).
\end{align}
For example, the interaction of $\delta^{-1}a$ with $\delta(c+c_0)$
is included in $G_0$ and all interactions within $Z$ are in
\cref{eq:forceZ}. The remaining products and slow derivatives are
uniformly $O(\delta)$ on $\overline G$.

Evaluating at $\theta=t/\delta^2$ and cutting off the pressure
profiles in the collar as above, we take
\begin{align*}
 p^a=p_U+p_Z-q_m+\delta^{-1}\Pi_0+\Pi_1,\qquad f_\delta=f_*+f_Z .
\end{align*}
For each $\delta>0$ sufficiently small the control $f_\delta$ is
smooth and supported in a fixed compact subset of $I\times\omega$.
Its norm may tend to infinity as $\delta$ tends to zero. For the
remainder $R_\delta=\NN(u^a,p^a)-f_\delta$, however,
\cref{eq:layerR,eq:outerR} give
\begin{align}\label{eq:err}
 \sup_t\|R_\delta\|_2\leq C\sqrt\delta,\qquad
 \sup_t\|R_\delta\|_{H^{-1}(G)}\leq C\delta .
\end{align}
For the second bound let $r(x)=\dist(x,S)$ throughout $G$ and use
Hardy's inequality $\|w/r\|_2\leq C_H\|\nabla w\|_2$ for $w\in H^1_0(G)$.
The $L^2$ norm of $r e^{-c_* r/\delta}$ in the collar is
$O(\delta^{3/2})$. The outer $O(\delta)$ term is bounded in the
dual norm by Poincar\'e's inequality. The residual vanishes near
both time endpoints.

\section{Estimate of the remainder}\label{sec:stability}

We keep $f_\delta$ fixed and look for an exact solution of the form
$u_\delta=u^a+w$. In the energy estimate for $w$ we have to deal
with two large terms. The normal derivative of the boundary layer
is of order $\delta^{-2}$, but is concentrated near $S$. The
gradient of the outer velocity is of order $\delta^{-1}$ throughout
$G$, but its leading term has zero mean in the fast time variable.
We use Hardy's inequality for the first term and integrate by parts
in time for the second one.

\subsection{Normal derivatives at separated frequencies}

Write $u^a=\delta^{-1}a+U_{\rm reg}+L$, with $L$ as in \cref{eq:app}.
The outer part $U_{\rm reg}$ is bounded in spatial $C^1$ uniformly in
$\delta$. There is a geometric constant $C_*$ independent of the
chosen family and a constant $C$ that may depend on the entire
family such that
\begin{align}\label{eq:HardyL}
 \|r^2\nabla L\|_\infty
        &\leq C_* \max_j\frac{\|a_j\|_\infty}{\sqrt{n_j}}+C\delta,\\
 \|u^a\|_\infty+\|r\nabla u^a\|_\infty&\leq C/\delta .
       \label{eq:big}
\end{align}
The supremum includes time. In the normal derivative of $L$,
only $\delta^{-2}P(r)\pa_z\Theta$ is of order $\delta^{-2}$.
After multiplication by $r^2$ its absolute value is bounded by
\begin{align*}
 C\sum_j\frac{\|a_j\|_\infty}{\sqrt{n_j}}
     (\sqrt{n_j}z)^2\exp(-\sqrt{n_j}z/\sqrt2).
\end{align*}
For each $z>0$, successive arguments $\sqrt{n_j}z$ grow by factors
at least two. The sum of their squares below one is bounded by a
geometric series, and above one there is at most one argument per
half-open dyadic interval. This proves a uniform bound for the sum
of the weights. All other layer derivatives are bounded by
$C\delta^{-1}e^{-c_*z}$, up to the negligible cutoff errors. This
proves \cref{eq:HardyL}, and the same pointwise estimates with one
power of $r$ give \cref{eq:big}.

Choose $\kappa>0$ in \cref{prop:slow} so that
$C_H^2 C_* \kappa<1/16$. Then take $\delta$ small enough for the fixed
family. Hardy's inequality gives, for $w\in V(G)$,
\begin{align}\label{eq:absL}
 |((w\cdot\nabla)L,w)|\leq \tfrac18\|\nabla w\|_2^2,\qquad
 \|(w\cdot\nabla)u^a\|_2\leq C\delta^{-1}\|\nabla w\|_2 .
\end{align}
Smallness is used in the first inequality only.

\subsection{A modified energy}

The equation for $w$ is
\begin{align}\label{eq:error}
 \begin{cases}
 \pa_t w-\Delta w+(u^a\cdot\nabla)w+(w\cdot\nabla)u^a
                +(w\cdot\nabla)w+\nabla\pi=-R_\delta,\\
 \dv w=0,\qquad w|_S=0,\qquad w(0)=0 .
 \end{cases}
\end{align}
We use a Galerkin approximation in the first $M$ Dirichlet Stokes modes.
In this subsection $w$ denotes such an approximation and all constants
are independent of $M$. Let $S_\delta$ be the spectral projection onto
eigenvalues of $\AAst$ at most $\delta^{-2}$, extended by zero on
$H(G)^\perp$. Take $M$ large enough to contain this subspace.
For $w\in V(G)$ and $v\in L^2(G)^d$,
\begin{align}\label{eq:cut}
 \|w-S_\delta w\|_2\leq\delta\|\nabla w\|_2,\qquad
 \|\nabla S_\delta v\|_2\leq\delta^{-1}\|v\|_2 .
\end{align}
Define the symmetric matrix fields
\begin{align*}
 M_j=\tfrac12(DA_j+(DA_j)^T),\qquad
 M_c=\sum_j M_j\cos(n_j\theta),\qquad
 M_s=\sum_j M_j\frac{\sin(n_j\theta)}{n_j}.
\end{align*}
Thus $\pa_\theta M_s=M_c$. With $v=S_\delta w$ put
\begin{align}\label{eq:corrected}
 \mathcal E(t)=\tfrac12\|w\|_2^2+\delta(M_s v,v),
               \qquad \theta=t/\delta^2 .
\end{align}
For $\delta$ small enough,
$\|w\|_2^2/4\leq\mathcal E(t)\leq3\|w\|_2^2/4$.
When we test \cref{eq:error} by $w$, the transport by $u^a$ gives
zero, but the term $\delta^{-1}(M_c w,w)$ remains on the left-hand
side. Differentiating the second term in \cref{eq:corrected} gives
\begin{align*}
 \frac{\mathrm d}{\mathrm dt}\bigl(\delta(M_s v,v)\bigr)
 =\delta^{-1}(M_c v,v)+\delta((\pa_t M_s)v,v)
    +2\delta(\pa_t w,S_\delta(M_s v)).
\end{align*}
Here $\pa_t M_s$ is taken at fixed $\theta$. The first term on
the right cancels the contribution of the low modes. Indeed, by
\cref{eq:cut},
\begin{align}\label{eq:strain}
 \delta^{-1}|(M_c w,w)-(M_c v,v)|
               \leq C\|\nabla w\|_2\|w\|_2.
\end{align}
The slow time derivative of $M_s$ contributes at most
$C\delta\|w\|_2^2$.

It remains to estimate $(\pa_t w,h)$ with
$h=2\delta S_\delta(M_s v)$. This is an admissible Galerkin test,
vanishes on the wall, and satisfies
\begin{align}\label{eq:h}
 \|h\|_2\leq C\delta\|w\|_2,\qquad
 \|\nabla h\|_2\leq C\|w\|_2 .
\end{align}
The diffusion term and both terms involving $u^a$ when tested by
$h$ are bounded by $C\|\nabla w\|_2\|w\|_2$ by
\cref{eq:big,eq:absL,eq:h}. The contribution of $R_\delta$ is
bounded by $C\|R_\delta\|_{H^{-1}}\|w\|_2$. For the nonlinear term use
integration by parts and, for any $\xi>0$,
\begin{align*}
 |((w\cdot\nabla)w,h)|
     &\leq \|w\|_4^2\|\nabla h\|_2
      \leq C\|w\|_2^{3/2}\|\nabla w\|_2^{3/2}\\
     &\leq \xi\|\nabla w\|_2^2+C_\xi\|w\|_2^6 .
\end{align*}
The $L^4$ interpolation used here holds also in dimension two by
$H^1_0\hookrightarrow L^6$. Combining these estimates with the
bounded strain of $U_{\rm reg}$, \cref{eq:absL,eq:strain} and the residual
paired with $w$ gives
\begin{align*}
 \mathcal E'+\tfrac12\|\nabla w\|_2^2
     \leq C\bigl(\mathcal E+\mathcal E^3+\|R_\delta\|_{H^{-1}}^2\bigr).
\end{align*}
While $\mathcal E\leq1$ we can use Gronwall with $\mathcal E(0)=0$
and \cref{eq:err}. The resulting bound is $C\delta^2$, which closes
the assumption. Thus
\begin{align}\label{eq:Efinal}
 \sup_{[0,\e]}\|w\|_2^2+\int_0^\e\|\nabla w\|_2^2\dd t\leq C\delta^2.
\end{align}
In particular no exponential in $\delta^{-1}$ enters the estimate.

\subsection{Uniform bound in \texorpdfstring{$H^1$}{H1} and estimate at the final time}

The additional profile in \cref{eq:V1} was needed to obtain the
power $\delta^2$ in \cref{eq:Efinal}. We shall use this estimate
on intervals of length $\delta^2$. Test the Galerkin
equation by $\AAst w$. By \cref{eq:self,eq:err,eq:big,eq:absL},
$Y(t)=\|\nabla w(t)\|_2^2$ satisfies
\begin{align}\label{eq:localH}
 Y'+c\|\AAst w\|_2^2
        \leq C_1\delta^{-2} Y+C_1 Y^3+C_1\delta .
\end{align}
We show that $\sup Y$ is bounded independently of $\delta$.
Let $C_2$ be the constant in \cref{eq:Efinal}. For each
$t\geq\delta^2$ there is $s\in[t-\delta^2,t]$ with $Y(s)\leq C_2$.
For $t<\delta^2$ take $s=0$. Up to the first time $Y$ reaches a fixed
level $K$, integration of \cref{eq:localH} over $[s,t]$ gives
\begin{align*}
 Y(t)\leq (C_2+C_1\delta^3)
                      \exp(C_1+C_1K^2\delta^2).
\end{align*}
Choose $K>2(C_2+1)\exp(C_1+1)$ first and then $\delta$ small. This
excludes a first hitting time. It also follows from
\cref{eq:Efinal,eq:localH} that $\int_0^\e\|\AAst w\|_2^2\dd t\leq C$.

For fixed $\delta$, uniformly in the Galerkin dimension, the
projected equation bounds $\pa_t w$ in
$L^2(I;H(G))$. For instance the nonlinear term in $L^2(G)$ is at
most $C\|\nabla w\|_2^{3/2}\|\AAst w\|_2^{1/2}$. Compactness gives
strong convergence along a subsequence in $L^2(I;V(G))$ and weak
convergence in $L^2(I;D(\AAst))$. The products pass to the limit
in distributions. The limit belongs to $C(\overline I;V(G))$ by the
Hilbert space trace theorem for $D(\AAst)\subset V(G)\subset H(G)$,
and the pressure is recovered by Helmholtz decomposition.
The bounds in \cref{eq:Efinal} and the uniform $H^1$ bound pass to
the limit by weak lower semicontinuity. We have thus obtained a
strong solution of \cref{eq:error} in both dimensions.

There is a fixed $h_0>0$, independent of $\delta$, on which
$u^a=U$ and $R_\delta=0$ for $\e-h_0\leq t\leq\e$. On this interval
the mixed coefficients are bounded independently of $\delta$.
Choose $s$ in its first half with $Y(s)\leq 2C_2\delta^2/h_0$ by
\cref{eq:Efinal}. The estimate there is $Y'\leq C(Y+Y^3)$.
The uniform bound just proved gives $Y(\e)\leq C\delta^2$.
Since $u^a=U$ on this final interval, the strong solution
$u_\delta=u^a+w$ of \cref{eq:interior} with $u_*=w_0$, pressure
$p^a+\pi$ and control $f_\delta$ satisfies
\begin{align}\label{eq:exact}
 \|u_\delta(\e)-U(\e)\|_{H^1(G)}\leq C\delta .
\end{align}

\begin{proof}[End of the proof of \cref{prop:short}]
First choose $\kappa$ so that $C_H^2C_*\kappa<1/16$. This choice
depends only on the domain. Apply \cref{prop:slow} with tolerance
$\eta/2$ and $\e<T_0$. This fixes the amplitudes and frequencies,
and hence the constant in \cref{eq:exact}. Finally choose $\delta$
small enough for the preceding estimates to hold and for
$C\delta<\eta/2$. The triangle inequality gives the result with
the control $f_\delta$.
\end{proof}

\section{Controllability at a prescribed time with \texorpdfstring{$d$}{d} controls}\label{sec:finish}

There are two differences between \cref{prop:short} and the
approximation result we need. The initial velocity is now arbitrary
in $H(G)$ and the final time is prescribed. We use the regularizing
effect of the free evolution for the first point and local null
controllability for the second.

\subsection{Local null controllability}

We recall a consequence of the work of Fern\'andez-Cara, Guerrero,
Imanuvilov and Puel \cite{FernandezCara2004Remarks,FernandezCara2004Local}.
We shall apply it first with $B_0=0$ and then, in \cref{sec:tracking},
with an extension of a reference trajectory. This extension may have
a jump across $\pa\Om$. It is important here to write the linear
operator in divergence form,
\begin{align}\label{eq:linop}
 \mathcal L z=\pa_t z-\Delta z+\dv(B_0\otimes z+z\otimes B_0).
\end{align}

\begin{lemma}\label{lem:localdrift}
Let $J=(a,b)$ and let $\omega_1\Subset G$ be a nonempty open ball.
Assume that $B_0\in L^\infty(J\times G)^d$ and
$\pa_t B_0\in L^2(J\times G)^d$.
There exists $\rho_0>0$ such that, for every
$z_i\in H(G)\cap L^{2d-2}(G)^d$ with
$\|z_i\|_{L^{2d-2}}<\rho_0$, there are a control
$v\in L^2(J\times\omega_1)^d$ and a solution
$z\in C(\bar J;H(G))\cap L^2(J;V(G))$ of
\begin{align}\label{eq:drift}
 \begin{cases}
 \mathcal L z+\dv(z\otimes z)+\nabla p=\mathbf1_{\omega_1}v
       &\text{in }J\times G,\\
 \dv z=0 &\text{in }J\times G,\\
 z=0 &\text{on }J\times S,\\
 z(a,\cdot)=z_i &\text{in }G
 \end{cases}
\end{align}
such that $z(b,\cdot)=0$. If, in addition,
$B_0\in L^\infty(J;W^{1,\infty}(G)^d)$ and $z_i\in V(G)$, one
can choose $z$ strong on $[a,b]$.
\end{lemma}

\begin{proof}
\step{Step~1. The linearized equation}
We use \cite[Proposition~3.1]{FernandezCara2004Remarks}, proved
in \cite[Proposition~2]{FernandezCara2004Local}. The linear
system in \cite[(3)]{FernandezCara2004Remarks} contains precisely
the divergence in \cref{eq:linop}. Its coefficient need neither
be solenoidal nor vanish on the boundary. In condition~(5) of
that paper we take the spatial exponent $\sigma=2$ for $\pa_t B_0$,
which is admissible in both dimensions.

In the notation of \cite[Section~3]{FernandezCara2004Remarks},
translated to $J$, let $\rho=e^{s\beta^*/2}(\gamma^*)^{-1/4}$.
This weight is bounded below by a positive constant and tends to
infinity at $b$. Put $p_0=2d-2$, $H_{p_0}=H(G)\cap L^{p_0}(G)^d$
and
\begin{align*}
 X=\{z:\ \rho z\in L^\infty(J;H(G))\cap L^2(J;V(G)),\
        \rho z\in L^4(J;L^{12}(G)^3)\ \text{if }d=3\}.
\end{align*}
For $r=2$ if $d=2$ and $r=6$ if $d=3$, let
$F=\{f:\rho^2 f\in L^2(J;W^{-1,r}(G)^d)\}$, where $W^{-1,r}$
is the dual of $W^{1,r'}_0$. We equip the intersections with the
sum of the indicated norms, using the weighted norms in $X$ and $F$.
For $(f,z_i)\in F\times H_{p_0}$
the cited proposition gives a solution of
\begin{align*}
 \begin{cases}
 \mathcal L z+\nabla p=f+\mathbf1_{\omega_1}v,\\
 \dv z=0,\qquad z|_S=0,\qquad z(a)=z_i
 \end{cases}
\end{align*}
with $z\in X$ and $v\in L^2(J\times\omega_1)^d$. We can require
\begin{align*}
 \|z\|_X+\|v\|_{L^2(J\times\omega_1)}
       \leq C(\|f\|_F+\|z_i\|_{H_{p_0}}).
\end{align*}
Indeed the quadruples $(z,v,f,z_i)$ satisfying the linear equation
against solenoidal tests with the initial term form a closed subspace
of the product of the four Banach spaces. Projection onto $(f,z_i)$
is surjective, so the open mapping theorem gives this bound.
The equation gives $\pa_t z\in L^2(J;V(G)')$, hence $z\in C(\bar J;H(G))$
and $z(b)=0$ by the weight.

\step{Step~2. The nonlinear equation}
For $Q(z)=\dv(z\otimes z)$ the bound
\begin{align*}
 \|Q(z)-Q(w)\|_F\leq C(\|z\|_X+\|w\|_X)\|z-w\|_X
\end{align*}
follows by using $L^4_tL^4_x$ for $\rho z$ in dimension two and
$L^4_tL^{12}_x$ in dimension three. Start with the linear solution
$Z_1$ for data $(0,z_i)$ and set $Z_0=0$. Obtain $Z_{j+1}$ by adding
to $Z_j$ a linear solution for data $(Q(Z_{j-1})-Q(Z_j),0)$.
If $\|z_i\|_{H_{p_0}}$ is sufficiently small, the increments in $X$ and
the corresponding control increments in $L^2$ are bounded by
$C\|z_i\|_{H_{p_0}}2^{1-j}$ at step $j\geq1$. Indeed, under this bound
the partial sums in $X$ have norm at most $2C\|z_i\|_{H_{p_0}}$, so the
last two estimates give a factor at most $1/2$ for the next increment.
Summing gives a perturbation $z$ solving
$\mathcal L z+Q(z)+\nabla p=\mathbf1_{\omega_1}v$
with $z(a)=z_i$ and $z(b)=0$.

\step{Step~3. Strong solutions}
Assume now that $B_0\in L^\infty(J;W^{1,\infty}(G)^d)$ and
$z_i\in V(G)$. Let $b_0=z+B_0$. We have
$b_0\in L^4(J;L^{2d}(G)^d)$ by the definition of $X$ in dimension
three and by interpolation in dimension two. Regard $z$ as a
solution of the linear equation
\begin{align*}
 \pa_t Z-\Delta Z+(b_0\cdot\nabla)Z+\nabla\pi
 =\mathbf1_{\omega_1}v-(z\cdot\nabla)B_0-z\,\dv B_0
\end{align*}
with the same initial datum, divergence and boundary conditions.
The right-hand side belongs to $L^2(J\times G)^d$. Testing the
Galerkin equation by $\AAst Z$ and using interpolation gives
\begin{align*}
 |((b_0\cdot\nabla)Z,\AAst Z)|
 &\leq C\|b_0\|_{2d}\|\nabla Z\|_2^{1/2}\|\AAst Z\|_2^{3/2}\\
 &\leq\tfrac14\|\AAst Z\|_2^2+C\|b_0\|_{2d}^4\|\nabla Z\|_2^2 .
\end{align*}
Thus there is a strong solution $Z$. The difference $w=z-Z$
belongs to $L^4(J;L^{2d/(d-1)}(G)^d)$ by energy interpolation,
so that $w\otimes b_0\in L^2(J\times G)^{d\times d}$. We can
therefore test the difference equation by $w$. Since
$\dv b_0=\dv B_0$ is bounded, Gronwall's inequality gives $w=0$.
\end{proof}

\subsection{Global null controllability and approximate controllability}

We can now prescribe the final time. To reduce the number of controls
we shall need both the control and the corresponding velocity to be
smooth during the interval on which we introduce oscillations.

\begin{lemma}\label{lem:insert}
Let $T>0$ and $u_*\in H(G)$.
\begin{enumerate}[label=\textup{(\roman*)}]
 \item There exist $f\in L^2((0,T)\times\omega)^d$ and a solution
 of \cref{eq:interior} with $u(T)=0$.
 \item For every $y_*\in V(G)$ and $\eta>0$, there exist
 $f\in C_c^\infty((0,T)\times\omega)^d$ and a solution of
 \cref{eq:interior} with $\|u(T)-y_*\|_{H^1(G)}<\eta$.
\end{enumerate}
In both cases $f$ is extended by zero and the solution is a
Leray--Hopf solution. For any given $\tau\in(0,T)$ it can be
chosen strong on $[\tau,T]$, and on $[0,T]$ if $u_*\in V(G)$.
In \textup{(ii)}, for any open box $Q\Subset\omega$, we can choose
$t_0\in(0,\tau)$ such that $u$ is free up to $t_0$,
$u(t_0)$ is a regular initial velocity,
$f\in C_c^\infty((t_0,T)\times Q)^d$ and
$u\in C^\infty([t_0,T]\times\overline G)^d$.
\end{lemma}

\begin{proof}
\step{Step~1. Regularization}
Let $0<\tau<T$. Let the fluid evolve freely up to a time
$t_0<\min(\tau,T/3)$ at which $w_0=u(t_0)$ is a regular initial
velocity in the sense of \cref{sec:potential}. For $V(G)$
data use the local strong solution. For $H(G)$ data take an unforced
Leray--Hopf solution and restart at a positive, arbitrarily early
time at which the velocity belongs to $V(G)$, using the local strong
solution from that value. The unforced energy inequality up to the
joining time and energy equality thereafter give the energy inequality
across the join. In dimension two the initial segment is strongly
continuous in $L^2$.

We recall why one may choose $t_0$ strictly inside a smooth interval.
On a compact subinterval of strong existence the time derivative
belongs to $L^2_t L^2_x$. Time difference quotients are thus bounded
in this space on a slightly smaller interval. The difference energy
estimate in the proof of \cref{prop:slow}, started at a point of
bounded $L^2$ norm in an earlier subinterval by averaging, gives
$L^\infty_t L^2_x\cap L^2_t H^1_x$ bounds for the derivative away
from the start. The Stokes estimate and differentiation argument
there, with the same averaging for higher derivatives on successively
smaller intervals, give smoothness at positive interior times.

\step{Step~2. Null controllability}
Fix a ball $\omega_1\Subset\omega$ and apply \cref{lem:localdrift}
with $B_0=0$ on an interval of length $T/3$. Let $\rho_0$ be the
corresponding radius. By \cref{prop:short} and the embedding of
$V(G)$ into $L^{2d-2}(G)^d$, we can drive $w_0$ in a time
$\e<T/3$ to a velocity in $V(G)$ of $L^{2d-2}$ norm less than
$\rho_0$. The local control then drives the fluid to rest in time
$T/3$. We keep it at rest until $T$. The strong solutions on
successive intervals have matching values in $V(G)$, so their
energy equalities give the energy inequality together with that
of the initial free trajectory.

\step{Step~3. Approximation at time $T$}
Carry out Steps~1 and~2 with $T/2$ in place of $T$ and with a
ball compactly contained in $Q$ as control region, choosing $t_0<\tau$.
By \cref{prop:short} with the same control region, starting
from zero we can reach the ball of center $y_*$ and radius $\eta/2$
in $V(G)$ in some time $\e<T/2$. We keep the fluid at rest until
$T-\e$ and apply this last control on $[T-\e,T]$.

It remains to make the control smooth. Since $u$ is strong on
$[t_0,T]$, we can use continuous dependence on the force. Choose
$f_n\in C_c^\infty((t_0,T)\times Q)^d$ converging to $f$ in $L^2$.
For the difference $w$ between the solution for $f_n$ and $u$,
with $w(t_0)=0$, the Stokes estimate and \cref{eq:self} give
\begin{align*}
 \frac{\mathrm d}{\mathrm dt}\|\nabla w\|_2^2+c\|\AAst w\|_2^2
 \leq C(1+\|u\|_{H^2}^2)\|\nabla w\|_2^2
     +C\|\nabla w\|_2^6+C\|f_n-f\|_2^2 .
\end{align*}
Indeed the mixed terms in $L^2$ are bounded by
$C(\|u\|_\infty+\|\nabla u\|_3)\|\nabla w\|_2$.
Gronwall up to $\|\nabla w\|_2=1$ and then continuation give
existence on $[t_0,T]$ and $\sup_t\|\nabla w\|_2\to0$. This proves
(ii). Since $f_n$ vanishes near $t_0$, the solution agrees there
with the smooth free solution through $u(t_0)$. The argument in
\cref{prop:slow} gives smoothness up to the boundary on $[t_0,T]$.
\end{proof}

\section{Initial and final boundary values}\label{sec:admissible}

We return to \cref{eq:boundary}. The initial velocity need not have
zero normal trace, so its extension by zero need not be divergence-free.
We show how to reach $V(\Om)$ using only a normal control, and
how to prescribe a nonzero normal trace at the final time.

\subsection{The space of initial data}

Let us prove that $V_{\Gamma,\nOut}(\Om)$ is dense in
$L^2_\gamma(\Om)$. Let $v\in V_\Gamma(\Om)$ and denote the tangential
part of its trace by $g_{\ta}$. We construct a divergence-free lifting
$w\in H^1(\Om)^d$ of $g_{\ta}$. By the trace theorem, there is a
skew-symmetric matrix field $M\in H^2(\Om)^{d\times d}$ such that
\begin{align*}
 M|_{\pa\Om}=0,\qquad \pa_{\nOut}M=g_{\ta}\otimes\nOut-\nOut\otimes g_{\ta}
                     \quad\text{on }\pa\Om .
\end{align*}
Indeed, one can lift the entries above the diagonal and use skew
symmetry for the others. Then $w=\dv M$ has zero divergence. Since
all tangential derivatives of $M$ vanish on the boundary,
$w|_{\pa\Om}=(\pa_{\nOut}M)\nOut=g_{\ta}$. Thus $v-w$ belongs to
$V_{\Gamma,\nOut}(\Om)$, while $w\in H(\Om)$ can be approximated
in $L^2$ by elements of $V(\Om)$, as shown after \cref{eq:piola}.
This proves the density assertion for every relatively open $\Gamma$.

We next justify the characterization in \cref{sec:start}. The
normal trace of every element of $L^2_\gamma(\Om)$ is supported in
$\overline\Gamma$ by continuity into $H^{-1/2}(\pa\Om)$. Conversely,
suppose the patch has smooth relative boundary with the one-sided
property stated there. Let $v$ be solenoidal with normal trace $h$
supported in $\overline\Gamma$. Its total flux is zero. Approximate
$h$ in $H^{-1/2}$ by $h_j\in C_c^\infty(\Gamma)$ of zero integral.
Indeed, push $h$ slightly into $\Gamma$ along a smooth surface field
pointing inward along the interface. The push-forwards of densities
converge strongly in $H^{-1/2}$ by uniform boundedness of the smooth
coordinate changes and density. Mollify in charts inside $\Gamma$
and correct any integral error with a fixed bump. If $\Gamma$ consists
of whole components, only mollification and the integral correction
are needed.

Let $q_j$ be harmonic with $\pa_{\nOut} q_j=h_j$ and zero mean, and let
$q$ solve the problem for $h$. By the variational Neumann estimate,
$\nabla q_j\to\nabla q$ in $L^2$. Apply the lifting of \cref{eq:piola}
on $\Om$. The field $\nabla q_j-E\nabla^{\pa\Om}q_j$ belongs to
$V_\Gamma(\Om)$ since its trace is $h_j\nOut$. The subtracted field
is in $H(\Om)\subset L^2_\gamma(\Om)$. Thus $\nabla q\in L^2_\gamma(\Om)$,
as is $v-\nabla q\in H(\Om)$. This proves the characterization.
For the rest of the proof $\Gamma$ is again an arbitrary relatively
open patch.

\subsection{Reduction to an initial velocity with zero trace}

We are free to choose the time at which we set the trace equal to
zero. This allows us to use an energy estimate and select a time
at which the velocity belongs to $V(\Om)$.

\begin{lemma}\label{lem:prep}
Let $u_*\in L^2_\gamma(\Om)$ and $s_*>0$. There exist
$t_2\in(0,s_*)$ and a weak controlled trajectory $u$ of
\cref{eq:boundary} on $[0,t_2]$ with a normal control such that
$u(t_2)\in V(\Om)$.
In dimension two $u$ is continuous in $L^2$.
\end{lemma}

\begin{proof}
\step{Step~1. A solution with free normal velocity on $\Gamma$}
Write $\mathfrak b(v,w,z)=\int_\Om (v\cdot\nabla)w\cdot z$.
On $(0,s_*/3)$ we seek $u$ in $L^2(0,s_*/3;V_{\Gamma,\nOut}(\Om))$
with initial value $u_*$ satisfying
\begin{align}\label{eq:mixed}
 \av{u_t,z}+(\nabla u,\nabla z)
       +\tfrac12\bigl(\mathfrak b(u,u,z)-\mathfrak b(u,z,u)\bigr)=0,
                       \qquad z\in V_{\Gamma,\nOut}(\Om).
\end{align}
Here the brackets denote duality. For compactly supported
divergence-free test functions the skew-symmetric term equals
$\mathfrak b(u,u,z)$ by integration by parts. Thus the equation
in $\Om$ is the unforced Navier--Stokes equation.

We use the eigenbasis of the $H^1$ form on $V_{\Gamma,\nOut}(\Om)$
relative to $L^2_\gamma(\Om)$. The embedding is compact, and the
orthogonal projections contract both norms. The finite-dimensional
solutions from the projected initial values satisfy
\begin{align*}
 \tfrac12\|u(t)\|_2^2+\int_0^t\|\nabla u\|_2^2\dd s
            =\tfrac12\|u(0)\|_2^2 .
\end{align*}
Here norms are on $\Om$. Both convective terms are bounded by
$C\|u\|_3\|u\|_{H^1}\|z\|_{H^1}$, and $\|u\|_3$ is bounded in
$L^4_t$ by interpolation. Thus $u_t$ is bounded in
$L^{4/3}_t V_{\Gamma,\nOut}(\Om)'$. Compactness gives strong convergence
in $L^2_t L^3_x$ and weak convergence in $L^2_t H^1_x$, sufficient
for \cref{eq:mixed}. The limit is weakly continuous in $L^2_\gamma$,
has the given initial weak trace and satisfies the energy inequality
from zero. This gives the strong initial trace. After extraction,
the approximations converge strongly in $L^2$
at almost every time and weakly at every time. For the latter
assertion, test against the basis vectors and use the uniform bound
on $u_t$ and density. Passing to the limit in the energy identity
therefore gives the inequality from almost every starting time to
every later time.

In dimension two one has equality at all times. Indeed, test
the limit equation with its finite spectral projections and integrate
in time. These projections converge in $L^2_t H^1_x$ and are bounded
in $L^\infty_t L^2_x$, hence converge in $L^4_t L^4_x$ by the
two-dimensional interpolation inequality applied to the difference.
Both terms of the skew expression then pass to the limit by
H\"older's inequality. The resulting norm continuity and weak
continuity imply strong continuity.

\step{Step~2. Bringing the trace to zero}
Choose a time $t_1\in(0,s_*/3)$ of strong $L^2$ continuity with
$u_1=u(t_1)\in V_{\Gamma,\nOut}(\Om)$. To see that such times have
full measure, take a Lebesgue point $t_1$ of $\|u\|_2^2$. Among
the starting times for the energy inequality choose $s_j\uparrow t_1$
such that $\|u(s_j)\|_2\to\|u(t_1)\|_2$. For $t\geq s_j$ we have $\|u(t)\|_2\leq\|u(s_j)\|_2$.
Taking the upper limit as $t\to t_1$ and then letting $j\to\infty$
gives strong continuity by weak continuity.

On $(t_1,s_*)$
let $\ell=\chi(t)u_1$ with $\chi=1$ near $t_1$ and $\chi=0$ for
$t\geq 2s_*/3$. Solve for $u=\ell+z$ with $z(t_1)=0$ and
$z\in L^2_t V(\Om)$. The equation for $z$ has the two mixed terms
with $\ell$, the quadratic term in $z$ and right-hand side
\begin{align*}
 F=-\ell_t+\Delta\ell-(\ell\cdot\nabla)\ell\in L^2_t H^{-1}_x .
\end{align*}
This is a change of unknown in the unforced equation. The transport
by $\ell$ contributes zero when paired with $z$ since $z$ has zero
trace. The remaining mixed term satisfies
\begin{align*}
 |\mathfrak b(z,\ell,z)|\leq\|\nabla\ell\|_2\|z\|_4^2
     \leq \tfrac14\|\nabla z\|_2^2+C(1+\|\nabla\ell\|_2^4)\|z\|_2^2.
\end{align*}
Galerkin approximation in $V(\Om)$ gives a weakly continuous $z$.
We detail the energy inequality since we shall also use it in
\cref{sec:switch}. The energy bounds on the approximations $z_n$
and the bound on $\pa_t z_n$
in $L^{4/3}_t V(\Om)'$ give, along a subsequence, strong convergence
in $L^2_t L^4_x$ by compactness. Thus $z_n\otimes z_n\to z\otimes z$
in $L^1_t L^2_x$, which permits passage to the limit against
$\nabla\ell\in L^\infty_t L^2_x$. The term with $F$ passes by weak
convergence in $L^2_t V(\Om)$. Using the time traces as in Step~1,
we obtain
\begin{align*}
 \tfrac12\|z(t)\|_2^2+\int_s^t\|\nabla z\|_2^2\dd r
 \leq \tfrac12\|z(s)\|_2^2+
 \int_s^t\bigl(\av{F,z}-\mathfrak b(z,\ell,z)\bigr)\dd r
\end{align*}
for $s=t_1$ and almost every $s>t_1$, and for every later $t$.
In particular $z$ takes its initial value strongly. The same proof
works for any $z(t_1)\in H(\Om)$ by projecting it in $L^2$.
In dimension two the projection argument again gives strong continuity.
The trace of $u$ equals that of $\ell$ and is therefore normal.
On $(2s_*/3,s_*)$ we have $\ell=0$, so the same choice of a
Lebesgue point gives a time $t_2$ of strong continuity with
$z(t_2)\in V(\Om)$.
The time traces agree at $t_1$, so the two variational identities
against interior solenoidal tests give one identity on $(0,t_2)$.
We recover the pressure by de Rham's theorem.
\end{proof}

\subsection{Prescription of the final trace}\label{sec:switch}

Write $V=V(\Om)$, $H=H(\Om)$ and let $\PP_\Om$ denote the Leray
projection onto $H$. We shall only need to approximate $\PP_\Om y$
before changing the boundary values. In particular we need no
condition on the flux of $y$ through each component of $\Gamma$.

\begin{lemma}\label{lem:switch}
Let $y\in V_\Gamma(\Om)$, $\eta>0$ and $l>0$. There exists $\rho>0$
such that, for every $v\in V_\Gamma(\Om)$ with
$\|\PP_\Om(v-y)\|_2<\rho$, there exist $t_f\in(0,l)$ and a weak
controlled trajectory $u$ of \cref{eq:boundary} on $[0,t_f]$ with
$u(0)=v$ and
\begin{align*}
 u(t_f)-y\in V,\qquad \|u(t_f)-y\|_{H^1(\Om)}<\eta .
\end{align*}
The trajectory is strongly continuous in $L^2$ at $0$ and $t_f$.
If $v,y\in V_{\Gamma,\nOut}(\Om)$, the control is normal.
\end{lemma}

\begin{proof}
Let $b$ be a smooth function of time with values in
$V_\Gamma(\Om)$. We seek $u=b+z$ with zero trace for $z$. Testing
against elements of $V$ eliminates the pressure and gives in $V'$
\begin{align*}
 z_t-\Delta z+(b\cdot\nabla)z+(z\cdot\nabla)b
                +(z\cdot\nabla)z=-b_t+\Delta b-(b\cdot\nabla)b .
\end{align*}
On an interval $J=[s,s+h]$, write the right-hand side as
$F_0+F_1$ in $V'$, where $F_0\in L^2(J;V')$ and $F_1\in L^2(J;H)$.
Let $K=\sup_J\|b\|_{H^1}$. The transport by $b$ makes no
contribution to the energy identity, since $z$ vanishes on
$\pa\Om$. Estimating $\mathfrak b(z,b,z)$ as in \cref{lem:prep}
gives
\begin{align}\label{eq:changebound}
 \sup_J\|z\|_2^2+\int_J\|\nabla z\|_2^2\dd t
   \leq C e^{C(1+K^4)h}
 \bigl(\|z(s)\|_2^2+\|F_0\|_{L^2(J;V')}^2+
                         \|F_1\|_{L^1(J;H)}^2\bigr).
\end{align}
Indeed the $F_1$ term is bounded after integration by
$\sup_J\|z\|_2\int_J\|F_1\|_2$. One can first apply the integrating
factor for $C(1+K^4)$, then absorb half the weighted supremum by
Young's inequality. Step~2 of \cref{lem:prep} with $\ell=b$ and
$F=F_0+F_1$ gives the solution and the energy inequality, including
for almost every starting time. The time functions used below
are in $L^2$ for each fixed choice of duration, although the
$L^1$ norm gives the useful bound in \cref{eq:changebound}.

\step{Step~1. Changing the boundary values}
On $0\leq t\leq h$ use
$b(t)=(1-\lambda(t/h))v+\lambda(t/h)y$ and $z(0)=0$, where
$\lambda$ increases smoothly from zero to one. The only term
with a large time derivative may be taken to be
\begin{align*}
 F_1=-\PP_\Om b_t,\qquad
       \|F_1\|_{L^1(0,h;H)}=\|\PP_\Om(v-y)\|_2 .
\end{align*}
The gradient part of $b_t$ has zero pairing with the tests.
The remaining terms have $V'$ norm at most $C(K+K^2)$, where
$K\leq\|v\|_{H^1}+\|y\|_{H^1}$. In particular
\begin{align}\label{eq:ramp}
 \|z(h)\|_2^2
    \leq C e^{C(1+K^4)h}\bigl(\rho^2+h(K+K^2)^2\bigr).
\end{align}
The duration may depend on the full size of $v$, while the required
projection accuracy $\rho$ will be chosen independently of $v$.

\step{Step~2. Holding the target trace}
Keep $b=y$ for a further time $s_0<l/2$, restarting the correction
with the weak value $z(h)\in H$. The time-independent right side
$F=\Delta y-(y\cdot\nabla)y$ belongs to $V'$. For any $\xi>0$
write $F=F_0+F_1$ with $\|F_0\|_{V'}<\xi$ and $F_1\in H$,
using the density of $H$ in $V'$. From \cref{eq:changebound},
for $s_0\leq1$,
\begin{align}\label{eq:hold}
 \frac1{s_0}\int_h^{h+s_0}\|\nabla z(t)\|_2^2\dd t
   \leq C_y\bigl(s_0^{-1}\|z(h)\|_2^2+\xi^2+s_0\|F_1\|_2^2\bigr).
\end{align}
First choose $\xi$ small, then $s_0$ small for the resulting
$F_1$, then $\rho$ small compared with $\sqrt{s_0}$. For the given
$v$ choose $h<l/2$ so small that the exponential in \cref{eq:ramp}
is at most two and $h(K+K^2)^2\leq\rho^2$. In this order the
right-hand side of \cref{eq:hold} can be made smaller than
$\eta^2/(4C_P^2)$, where $\|z\|_{H^1}\leq C_P\|\nabla z\|_2$ on $V$.
Choose $t_f\in(h+s_0/2,h+s_0)$ with $z(t_f)\in V$,
$\|z(t_f)\|_{H^1}<\eta$, and strong $L^2$ continuity there.
Indeed the energy inequality now bounds the increase in
$\|z\|_2^2$ by the integral of
$2|\av{F,z}|+2|\mathfrak b(z,y,z)|$. Both terms are integrable
by the energy bounds. The Lebesgue point argument of
\cref{lem:prep} therefore still applies. At the
intermediate time $h$, equality of the weak time traces suffices
to concatenate the two solutions. If the traces of $v$ and $y$ are
normal, so is the trace of the lifting $b$ on both intervals.
\end{proof}

\subsection{Approximation with a vector boundary control}

For the moment we allow all components of the boundary control.
The last part of the following argument will also be used for
\cref{th:density}.

\begin{lemma}\label{lem:vectorapprox}
For every $u_*\in L^2_\gamma(\Om)$, $y\in V_\Gamma(\Om)$ and
$\eta>0$, there exists a weak controlled trajectory $u$ of
\cref{eq:boundary}, strongly continuous in $L^2$ at $T$, satisfying
\cref{eq:prescribed}.
\end{lemma}

\begin{proof}
Let $G$ be obtained by displacing $\pa\Om$ outwards along the
normal by a small nonnegative smooth function, not identically
zero and supported in a compact subset of $\Gamma$. Then $G$ is
smooth and connected, $\Om\subset G$ and
$\pa\Om\setminus\Gamma\subset\pa G$. Fix a nonempty open set
$\omega\Subset G\setminus\overline\Om$. The restriction to $\Om$
of a solution of \cref{eq:interior} with control supported in
$\omega$ satisfies \cref{eq:boundary}.

First reach zero by time $T/2$. For $u_*\in H(\Om)$ one can use
the zero extension in $H(G)$ in \cref{lem:insert}. For general data
first use \cref{lem:prep} with $s_*<T/4$, then extend the resulting
$V(\Om)$ value by zero into $V(G)$ and apply \cref{lem:insert} for
the remaining time up to $T/2$.

Now let $y\in V_\Gamma(\Om)$. Take $\rho$ from \cref{lem:switch}
with $l=T/4$. Approximate $\PP_\Om y$ in $L^2(\Om)$ within
$\rho/3$ by a compactly supported smooth solenoidal field, using the
density argument following \cref{eq:piola}. Its zero extension
belongs to $V(G)$. Starting from zero, reach a state on $G$ within
$\rho/3$ of that field in $H^1(G)$ in time $T/4$ by
\cref{lem:insert}. Its restriction $v$ belongs to $V_\Gamma(\Om)$
and satisfies $\|\PP_\Om(v-y)\|_2<\rho$. Apply \cref{lem:switch}
to this $v$ and denote by $t_f<T/4$ the time it gives. We can now
choose the starting time of the approximation on $G$. We keep
the fluid at rest until $T-T/4-t_f$, apply the control on $G$
until $T-t_f$ and then change the trace on $\Om$ during the last
$t_f$ units of time. By time translation this gives
\cref{eq:prescribed} at $T$.

At each junction the velocities on $\Om$ agree. Thus the endpoint
terms cancel when we add the weak formulations against solenoidal
tests compactly supported in $\Om$.
The pressure on the whole time interval follows by de Rham's theorem.
\end{proof}

\section{The reference trajectory}\label{sec:tracking}

We first recall a regularity property of a given free trajectory.
It will allow us to apply a local controllability result on a
subinterval of $(0,\tau)$, even in dimension three. We then prove
the assertion of \cref{rem:controlled} for vector boundary controls.

\subsection{A regular interval of the reference trajectory}

Let $\bar u$ be a free trajectory in $D$, where $D=\Om$ or $G$.
Every nonempty open subinterval of $(0,T)$ contains a closed
interval of positive length on which $\bar u$ is smooth. Indeed,
choose a time $s$ in the open interval such that $\bar u(s)\in V(D)$
and the energy inequality for $\bar u$ holds from $s$. Such times
have full measure. Let $U$ be the local strong solution starting
from $\bar u(s)$. For $w=\bar u-U$ the relative energy inequality
gives
\begin{align*}
 \tfrac12\|w(t)\|_2^2+\int_s^t\|\nabla w\|_2^2\dd r
       \leq\int_s^t |((w\cdot\nabla)U,w)|\dd r .
\end{align*}
This follows by adding the two energy relations and testing the
weak equation with the strong solution, using time approximation.
Integration by parts bounds the integrand by
$\|\nabla w\|_2^2/2+C\|U\|_\infty^2\|w\|_2^2$.
Since $U\in L^2_t H^2_x$, Gronwall gives equality of the solutions.
A closed subinterval of positive length strictly inside this
strong interval is smooth as in \cref{lem:insert}.

The same argument applies to a reference trajectory with a smooth
solenoidal lifting of its boundary data if, after subtracting the
lifting, the solution satisfies the Leray--Hopf energy inequality. More generally,
suppose the reference is the restriction of a no-slip trajectory on
an enlarged smooth domain with smooth forcing and a smooth prescribed
divergence, both zero on $\Om$. Assume the divergence has spatial
integral zero at each time and the trajectory is Leray--Hopf after
a smooth lifting of that divergence. This includes the no-slip analogue
of the extended reference formulation in
\cite[Definition 1 and Theorem 2]{Coron2020Slip}. For example, a
smooth divergence supported in a fixed compact subset of the enlarged
domain has a smooth zero-trace lifting by the box construction in
\cref{sec:potential}, applied inside that connected domain.
In both cases write the velocity as $L+v$, where $L$ is the
lifting and $v$ is solenoidal with zero trace. In the equation
for $v$ the smooth forcing and the mixed terms
$(L\cdot\nabla)v+(v\cdot\nabla)L$ contribute at most
$\tfrac14\|\AAst v\|_2^2+C(1+\|\nabla v\|_2^2)$ when testing
by $\AAst v$ for local existence. For the difference $w$ of the
two solutions, the zero trace gives
\begin{align*}
 ((L\cdot\nabla)w,w)=-\tfrac12\int_D(\dv L)|w|^2,\qquad
 |((w\cdot\nabla)L,w)|\leq\|\nabla L\|_\infty\|w\|_2^2 ,
\end{align*}
where $D$ is the domain of the lifted problem. Thus the relative
energy inequality acquires at most $C\int_s^t\|w\|_2^2\dd r$ on
the right, even when $\dv L\ne0$.
The local strong solution again agrees with the given one and is
smooth away from the starting time. Restriction gives \cref{eq:reg}.

\subsection{Control of the difference on the extended domain}

\begin{proof}[Proof of \cref{rem:controlled} for a vector boundary control]
Choose $[a,b]\subset(0,\tau)$ as in \cref{eq:reg}. Shrinking the
interval if necessary, we can assume that $\bar u(a)\in V_\Gamma(\Om)$.
On $[a,b]$ the trajectory $\bar u$ is continuous in $L^2$ by the
assumption on $\pa_t\bar u$. Let $G$ be the extension of $\Om$ used
in the proof of \cref{lem:vectorapprox} and take a ball
$\omega_1\Subset G\setminus\overline\Om$.

We make two extensions by zero to $G$. First we extend $\bar u$
on $(a,b)$ to obtain the coefficient $B_0$ of \cref{eq:linop}.
Extension by zero commutes with $\pa_t$, so \cref{eq:reg} gives
both bounds in \cref{lem:localdrift}. No estimate of the spatial
derivatives of the extension is required. Next we apply
\cref{lem:vectorapprox} at time $a$ with target $\bar u(a)$. By
\cref{eq:prescribed} the difference $u(a)-\bar u(a)$ belongs to
$V(\Om)$ and can be made arbitrarily small in $H^1(\Om)$. Its
extension by zero, denoted by $z_i$, therefore belongs to $V(G)$
and is small in $L^{2d-2}(G)^d$.

Apply \cref{lem:localdrift} and set on $[a,b]$
\begin{align*}
                      u=\bar u+z|_\Om .
\end{align*}
On $\Om$ the control in \cref{eq:drift} vanishes and $B_0=\bar u$.
Since
\begin{align*}
 u\otimes u-\bar u\otimes\bar u
   =\bar u\otimes z+z\otimes\bar u+z\otimes z
       \qquad\text{in }(a,b)\times\Om ,
\end{align*}
adding the two equations gives \cref{eq:boundary}. The boundary
value is zero off $\Gamma$. The velocity agrees at $a$ with the
one obtained by approximate controllability and at $b$ with
$\bar u(b)$. We set $u(t)=\bar u(t)$ for $b\leq t\leq T$.
The time traces agree at both junctions. In particular, this
construction uses the prescribed continuation of $\bar u$ beyond
$b$, even in dimension three. This proves \cref{eq:track} with a
vector boundary control. The proof with a normal control under the
additional smoothness and trace assumptions is given in
\cref{sec:normalexact}.
\end{proof}

\section{Approximate controllability in dimension two}\label{sec:reduced}

We now turn to \cref{eq:interior} with $f=e\,\zeta$. In the plane
we take $e=e_1$ after a rotation. We shall eliminate the second
component of the control while changing the final velocity by an
arbitrarily small amount.
We give the argument for the elimination of the last component in
dimension $d$, since we shall use the same estimates for the boundary
layer in dimension three.

Write $x=(x',x_d)$ and denote by $v'$ the first $d-1$ components
of a vector $v$. We use $\dv'$ for the divergence in $x'$ and say
that $v$ is horizontal if $v_d=0$. Fix an open box
$Q=D\times J_d\Subset\omega$, where $D$ is a box in $\R^{d-1}$ and
$J_d$ is an interval. Let $I=(t_0,T)$ and let $U$ be the smooth solution on
$\overline I$ given by part~\textup{(ii)} of \cref{lem:insert} for a
control $f\in C_c^\infty(I\times Q)^d$.

We can make $f+\nabla p_c$ horizontal with $p_c$ compactly supported
in $I\times Q$ if and only if
\begin{align*}
 \int_{J_d} f_d(t,x',s)\dd s=0\qquad ((t,x')\in I\times D).
\end{align*}
We shall modify these integrals by superimposing oscillations on
$U$. We first arrange that the integral of $f_d$ over $G$ vanishes
and then correct the integral on each vertical line.

\subsection{The contribution of the boundary}

Let $H\in C_c^\infty(Q)^d$ be horizontal. Let $A=\nabla\phi+H$,
where
\begin{align*}
 \begin{cases}
 \Delta\phi=-\dv H &\text{in }G,\\
 \pa_{\nOut}\phi=0 &\text{on }S,\\
 \int_G\phi=0 .
 \end{cases}
\end{align*}
Thus $A$ is divergence-free, tangent to $S$ and a gradient outside
$Q$. The mean convective term for the velocity $A\cos\theta$, up
to a pressure gradient, is
\begin{align}\label{eq:Dstress}
 \FF_0(A)=\tfrac12(A\cdot\nabla)A-\tfrac14\nabla|A|^2.
\end{align}
This choice of the gradient gives $\FF_0(A)=0$ outside $\supp H$.
Let $m(A)=\int_G \FF_0(A)_d\dd x$. Since $\dv A=0$ and $A\cdot\nOut=0$
on $S$, integration by parts gives
\begin{align}\label{eq:momentwall}
             m(A)=-\tfrac14\int_S|\nabla^S\phi|^2(\nOut)_d\dd S .
\end{align}

In particular, a field $A$ supported in $Q$ gives $m(A)=0$.
Allowing $A$ to reach the boundary gives both signs of the moment.

\begin{lemma}\label{lem:signfields}
There exist two fields $A_+,A_-$ of the above form such that
$m(A_\pm)=\pm1$.
\end{lemma}
\begin{proof}
The functions $\phi|_S+c$, with $\phi$ as above and $c\in\R$,
are dense in the hyperplane
\begin{align*}
        \{\psi\in C^1(S):\ \int_S\psi\,(\nOut)_d\dd S=0\}.
\end{align*}
The constraint follows by testing the Neumann equation against
$x_d$ and using $H_d=0$. To prove density, repeat \cref{lem:runge}
with a functional $\ell$ annihilating these traces and constants.
The distribution $\mathcal T(g)=\ell((Ng)|_S)$ is harmonic in $G$.
Testing with $-\dv H$ gives $\nabla'\mathcal T=0$ in $Q$, so
$\mathcal T$ agrees there with an affine function $a+b x_d$ and
hence agrees with it in all of $G$. Subtract integration against
$a+b x_d$. For smooth Neumann tests the remaining functional
applied to $\Delta\psi$ is
$\ell(\psi|_S)+b\int_S\psi\,(\nOut)_d\dd S$ by Green's formula.
It vanishes when both boundary data of $\psi$ vanish. The normal
jet argument of \cref{lem:runge} eliminates this boundary-supported
functional. Thus $\ell$ is a multiple of the displayed constraint,
as required.

On a bounded smooth domain there are open patches of both signs of
$(\nOut)_d$, for instance near extrema of $x_d$. On either patch choose
a nonconstant smooth function supported there with zero integral
against $(\nOut)_d$, using a linear combination of two disjoint bumps.
Its integral in \cref{eq:momentwall} has a strict sign. Approximation
in $C^1$ preserves the sign, and scaling gives the normalizations.
\end{proof}

\subsection{Cancellation of the line integrals}

We use the two fields of \cref{lem:signfields} to cancel the total
integral of $f_d$. We can then cancel the remaining line integrals
using only velocity fields supported in $Q$.

\begin{lemma}\label{lem:momentfields}
Let $f\in C_c^\infty(I\times Q)^d$. There exist finitely many
smooth divergence-free fields $A_j$ tangent to $S$, smooth scalar
functions $\phi_j$, all compactly supported in time in $I$, and
$p_c\in C_c^\infty(I\times Q)$ such that the fields
\begin{align}\label{eq:reducedA}
 H_j=A_j-\nabla\phi_j
\end{align}
and the field
\begin{align}\label{eq:horizontal}
 F=f+\sum_j \FF_0(A_j)+\nabla p_c
\end{align}
are horizontal and belong to $C_c^\infty(I\times Q)^d$.
\end{lemma}

\begin{proof}
Put $m_f(t)=\int_G f_d(t,x)\dd x$. Choose $\chi\in C_c^\infty(I)$
equal to one on the time support of $f$. First use
$(\chi-m_f/4)A_+$ and $(\chi+m_f/4)A_-$ from \cref{lem:signfields}.
By homogeneity, the sum of their scalar moments is
$(\chi-m_f/4)^2-(\chi+m_f/4)^2=-m_f$.
Let $F_*$ be $f$ plus their two contributions \cref{eq:Dstress}.
Then
\begin{align*}
 M(t,x')=\int_{J_d}(F_*)_d(t,x',s)\dd s,\qquad
                       \int_D M(t,x')\dd x'=0 .
\end{align*}
Use the recursive box construction in \cref{sec:potential} in
$d-1$ dimensions to find a smooth compactly supported $q(t,x')$
with $\dv' q=-2M$. This construction is linear and preserves smooth
time dependence. In one dimension it is just the primitive from
the left endpoint.

It remains to generate $q$ as a sum of integrals of $P'P_d$ for
compact solenoidal fields $P$. Choose $Z,Y\in C_c^\infty(J_d)$ of
integral zero with $\int ZY'=1$. One can use a nonzero derivative
of a bump for $Z$ and $Y=-Z'/\int |Z'|^2$.
For $b,c\in C_c^\infty(I\times D)^{d-1}$ set
\begin{align*}
 P'&=Z'(x_d)b+Y'(x_d)c,\qquad
 P_d=-Z(x_d)\dv' b-Y(x_d)\dv' c .
\end{align*}
Then $\dv P=0$, $\int_{J_d}P_d=0$, and integration by parts gives
\begin{align}\label{eq:pairing}
 \int_{J_d} P' P_d\dd x_d=b\,\dv' c-c\,\dv' b .
\end{align}
For the $i$th component of $q$, let $l=q_i/2$ and let $k$ be a
smooth compactly supported function of $(t,x')$ equal to one on
$\supp l$. Use the two pairs
\begin{align*}
     (b,c)=(l e_i,x_i k e_i),\qquad (b,c)=(k e_i,x_i l e_i).
\end{align*}
Adding the two expressions in \cref{eq:pairing} cancels the
derivatives of $l$ and $k$ and gives $2lk e_i=q_i e_i$. Further,
$\phi_P(x',x_d)=\int_{-\infty}^{x_d} P_d(x',s)\dd s$ has compact
support in $Q$, with zero extensions understood, and
$P-\nabla\phi_P$ is horizontal. Thus every $P$ is allowed in
\cref{eq:reducedA}. As $P$ is compactly supported,
\begin{align*}
  \int_{J_d}\FF_0(P)_d\dd x_d
                  =\tfrac12\dv'\int_{J_d}P'P_d\dd x_d .
\end{align*}
Adding all such fields cancels $M$ pointwise. Let
$F_{**}=f+\sum\limits_j \FF_0(A_j)$ for the full collection. Take
$p_c=-\int_{-\infty}^{x_d} (F_{**})_d(x',s)\dd s$.
The vanishing line integrals give compact support of this pressure
and prove \cref{eq:horizontal}.
\end{proof}

\subsection{Construction of the oscillating control}

Let $A_j,\phi_j,H_j$ and $p_c$ be given by \cref{lem:momentfields}.
We use again the variables $\theta=t/\delta^2$, $z=r/\delta$
and the operator $D_\delta$ of \cref{sec:layers}. For distinct
positive integers $n_j$, set
\begin{align*}
 a=\sum_j A_j\cos(n_j\theta),\quad
 \phi=\sum_j\phi_j\cos(n_j\theta),\quad
 H=a-\nabla\phi .
\end{align*}
This time the amplitude of the oscillating velocity is of order
one. Since $H$ is horizontal and supported in $I\times Q$, the
same holds for $(D_\delta-\Delta)H$. Put
\begin{align*}
 R_{\rm osc}=\BB(a,U)+(a\cdot\nabla)a
                       -\nabla(|a|^2/2)-\sum_j \FF_0(A_j).
\end{align*}
It has zero angular mean by orthogonality and
\cref{eq:Dstress}. Take
\begin{align}\label{eq:oscproject}
 c=-\pa_\theta^{-1}\PP R_{\rm osc},\qquad
 \nabla q_{\rm osc}=(1-\PP) R_{\rm osc} .
\end{align}
Use $\Theta$ from \cref{eq:theta} with these $A_j$ and put
$b=B_\Theta=\nabla b_\Theta$. Take the decaying solution $V$ of
\begin{align}\label{eq:smallcell}
 \begin{cases}
 \HH V=K_0\pa_z\Theta &\text{for }z>0,\\
 V(0)=-[b]_\ta|_S .
 \end{cases}
\end{align}
Both sides of the mean condition \cref{eq:cellcond} vanish.
Set $b_1=B_V=\nabla b_V$ and
$W=-\gamma(z)[b_1+c]_\ta|_S$ with $\gamma(0)=1$ and zero integral
as in \cref{sec:approx}. Define
\begin{align}\label{eq:smallapp}
 Y&=U+a+\delta b+\delta^2(b_1+c),\qquad
 L=\LL_\delta\Theta+\delta\LL_\delta V+\delta^2\LL_\delta W,\nonumber\\
 u^a&=Y+L,\qquad
 f_\delta=F+(D_\delta-\Delta)H,\nonumber\\
 p^a&=p_U-(D_\delta-\Delta)\phi
       -D_\delta(\delta b_\Theta+\delta^2 b_V)
       -|a|^2/2+p_c-q_{\rm osc}.
\end{align}
Here $p_U$ is the pressure associated with $U$. By
\cref{eq:lifttrace,eq:harm}, $u^a$ is divergence-free and vanishes
on $S$. It agrees with $U$ near both time endpoints. For each
$\delta$, $f_\delta$ is a smooth horizontal control with compact
support in $I\times Q$.

We verify the error estimates after evaluation at $\theta=t/\delta^2$.
First the linear terms for $a$ reduce exactly to
$(D_\delta-\Delta)H$ after the pressure correction. The time
derivatives of the two harmonic gradients cancel against the
pressure and their Laplacians vanish. Using
\cref{eq:horizontal,eq:oscproject}, the remaining outer residual is
\begin{align*}
 \NN(Y,p^a)-f_\delta
        =R_{\rm osc}+\pa_\theta c-\nabla q_{\rm osc}+O(\delta)
        =O(\delta).
\end{align*}
This identity includes all rapid derivatives of the compact
potentials $\phi_P$.

In the collar $\mathcal D_\delta(Y,L,0)=O(e^{-c_*z})$.
Indeed the coefficient of $\delta^{-2}$ is $\HH\Theta=0$.
At order $\delta^{-1}$ the heat operator contributes
$-K_0\pa_z\Theta+\HH V+\nIn\HH Q_\Theta=0$ by
\cref{eq:lap,eq:smallcell}. The change of the geometric coefficients
from $r=0$ to $r=\delta z$ is $O(\delta z)$ in this coefficient.
All transport terms with a layer factor are bounded with exponential
decay. In particular $(Y+L)\cdot\nIn=O(\delta(1+z))$ there by
tangency of $U+a$ and \cref{eq:lift}. It multiplies the only large
derivative, $\pa_r L=O(\delta^{-1}e^{-c_*z})$. The estimates for
the remaining terms follow by the same product rule and cutoff
bounds as in \cref{eq:DL0}. Consequently
\begin{align}\label{eq:smallerror}
 \sup_I\|\NN(u^a,p^a)-f_\delta\|_2&\leq C\sqrt\delta,\nonumber\\
 \|u^a\|_\infty+\|r\nabla u^a\|_\infty&\leq C .
\end{align}
For fixed $U$, $f$ and $A_j$, the constants are independent of
the period of the oscillations.

For \cref{eq:error} with this residual, Hardy's inequality and
\cref{eq:smallerror} bound the $L^2$ norms of both mixed terms by
$C\|\nabla w\|_2$. The Stokes test and \cref{eq:self} therefore give
\begin{align*}
 \frac{\mathrm d}{\mathrm dt}\|\nabla w\|_2^2+c_*\|\AAst w\|_2^2
     \leq C\bigl(\|\nabla w\|_2^2+\|\nabla w\|_2^6+\delta\bigr).
\end{align*}
From the zero initial difference, Gronwall and continuation give
a strong solution with $\sup_I\|w\|_{H^1}\leq C\sqrt\delta$.
Thus $u^a+w$ solves the equations with the horizontal force
$f_\delta$, and its value at $T$ tends to $U(T)$ in $H^1$.
The same proof applies if $H$ and $F$ take values in any fixed
linear subspace of $\R^d$. Indeed, the only operation on $H$
in the control formula is the componentwise operator
$D_\delta-\Delta$. We shall use this observation for vertical
controls in dimension three.

\begin{proof}[Proof of \cref{th:scalar} in dimension two]
Suppose first that $y\in V(G)$. By \cref{lem:insert} we may choose
$U$ so that $\|U(T)-y\|_{H^1}<\eta/2$. We keep the free evolution
up to $t_0$ and take $u=u^a+w$ on $[t_0,T]$. Since $u^a(T)=U(T)$,
we have $\|u(T)-y\|_{H^1}<\eta$ for $\delta$ small enough.
The control is $f_\delta=e_1\zeta$ with
$\zeta\in C_c^\infty((t_0,T)\times Q)$.
Since the correction vanishes initially, the energy equality on
$[t_0,T]$ and the energy inequality up to $t_0$ give a Leray--Hopf
solution. The assertion for $y\in H(G)$ follows by density of
$V(G)$ in $H(G)$.
\end{proof}

\section{Exact controllability to trajectories in dimension two}\label{sec:iterate}

We have proved approximate controllability with a horizontal
control. To obtain exact
controllability we need a quantitative version of this construction.
If the initial distance to a given smooth trajectory is at most
$r$, we shall make the final distance of order $r^{1+p}$ for
some $p>0$, with a control tending to zero with $r$. We can then
iterate on a sequence of intervals of decreasing lengths.

There is a difficulty with this argument. To produce a quadratic
term of order $r$ we use velocities of order $\sqrt r$. The linear
terms in these velocities are therefore too large. We estimate
their effect at a later time, using the regularity of the adjoint
solution away from its final time. We give the linear estimates and
the iteration in both dimensions.

\subsection{The cost of a control for the linearized system}

Let $B_0$ be smooth on the product of a fixed compact time interval
and $\overline G$. We consider $\mathcal L$ defined by \cref{eq:linop}
on any subinterval of length $0<h\leq1$. By translation we take this
subinterval to be $[0,h]$. We denote by $D_h$ a bound of the form
$\exp(C h^{-4})$. The constant may increase between estimates and
may depend on finitely many norms of the fixed coefficient, the
domain, the control box and the fixed derivative orders. Products
of a fixed number of such bounds and powers of $h^{-1}$ can be
included by increasing $C$. We use the norm
\begin{align*}
 \|z\|_{\mathcal X_h}=\|z\|_{C([0,h];H^1(G))}
       +\|z\|_{L^2(0,h;H^2(G))}+\|\pa_t z\|_{L^2(0,h;L^2(G))}.
\end{align*}
When necessary we specify the domain or the time interval in this
notation. We first construct a linear null control, then regularize
it in space and time. The control stops sufficiently early for the
regularization error to be small at time $h$.

\begin{lemma}\label{lem:linearstep}
Fix boxes $Q_0\Subset Q\Subset\omega$. Let $z_i\in V(G)$ with
$\|z_i\|_{H^1}\leq r$. There exists a control
$f\in L^2((0,h)\times G)^d$ supported in
$[h/3,h/2]\times\overline{Q_0}$, with $\|f\|_{L^2}\leq D_h r$,
such that the solution of
\begin{align*}
 \begin{cases}
 \mathcal L y+\nabla p=f &\text{in }(0,h)\times G,\\
 \dv y=0,\qquad y|_S=0,\qquad y(0)=z_i
 \end{cases}
\end{align*}
satisfies $y(t)=0$ for $h/2\leq t\leq h$. Let $f_\sigma$ be the
convolution of $f$, extended by zero, with a smooth mollifier of
radius $\sigma$ in space and time. For $0<\sigma<c_Q h$, with
$c_Q>0$ sufficiently small, the solution $y_\sigma$ corresponding
to $f_\sigma$ satisfies
\begin{align}\label{eq:linearstep}
 \|y_\sigma\|_{\mathcal X_h}&\leq D_h r,\qquad
 \sup_{3h/4\leq t\leq h}\|y_\sigma(t)\|_2\leq D_h r\sigma,\nonumber\\
 \|f_\sigma\|_{C^k}&\leq D_h r\,\sigma^{-N_k}\qquad(k\geq0).
\end{align}
The support of $f_\sigma$ lies in $[h/4,3h/5]$ times a fixed
compact subset of $Q$.
\end{lemma}

\begin{proof}
\step{Step~1. Observability in small time}
Let the system evolve without control up to $h/3$. On the interval
$[h/3,h/2]$, of length $l=h/6$, we use the adjoint system
\begin{align}\label{eq:adjoint}
 \begin{cases}
 -\pa_t\Psi-\Delta\Psi-(D\Psi+(D\Psi)^T)B_0+\nabla\pi=0,\\
 \dv\Psi=0,\qquad\Psi|_S=0 .
 \end{cases}
\end{align}
We translate the origin of time to $h/3$. Apply the Carleman
inequality of \cite[Theorem~1.1, (7)]{FernandezCara2004Remarks},
\cite[Theorem~1, (6)]{FernandezCara2004Local} with zero source
and a ball contained in $Q_0$. Since $B_0$ is the restriction of
a fixed smooth coefficient, both $\|B_0\|_\infty$ and
$\|\pa_t B_0\|_{L^2((0,l)\times G)}$ are bounded independently of
$l$. So is $\exp(C l\|B_0\|_\infty^2)$ in the lower bound for
the Carleman parameter $\lambda$. We may therefore fix $\lambda$
large enough once and for all and take $s=C_0(l^4+l^8)$.

In the notation of \cite[(6)]{FernandezCara2004Remarks}, put
$M=\|\eta^0\|_\infty$, $\widehat\alpha=\min_x\alpha$,
$\alpha^*=\max_x\alpha$ and $q=s/[t(l-t)]^4$. The exponent in the
observation weight is $-s(8\widehat\alpha-6\alpha^*)$, where
\begin{align*}
 s(8\widehat\alpha-6\alpha^*)
 =q\bigl(2e^{5\lambda mM/4}-8e^{\lambda(m+1)M}+6e^{\lambda mM}\bigr)
 \geq c q
\end{align*}
since $m>4$ and $\lambda$ is large. Thus the
observation weight is bounded by $Cq^{16}e^{-cq}$, uniformly
in $l$. On the middle third of $(0,l)$ we have
$c l^{-4}\leq q\leq C l^{-4}$. Hence the weight of $|\Psi|^2$
on the left-hand side is bounded below by $\exp(-C l^{-4})$.
Integrating the backward energy inequality over this middle third
and absorbing a factor $l^{-1}$ in the exponential, we obtain
\begin{align*}
 \|\Psi(0)\|_2^2\leq \exp(C l^{-4})
                  \int_0^l\!\int_{Q_0}|\Psi|^2\dd x\dd t
\end{align*}
for every final datum in $H(G)$. By the Hahn--Banach and Riesz
representation theorems, the functional
$\Psi|_{(0,l)\times Q_0}\mapsto-(y(h/3),\Psi(0))$ gives a
control of norm at most $D_h r$ which makes $y(h/2)=0$ in the
original time variable.
For the linear forward problem the Stokes test and the equation
give
$\|y\|_{\mathcal X_h}\leq C(\|z_i\|_{H^1}+\|f\|_{L^2})$,
since the coefficient is smooth. This also applies to $y_\sigma$.
The support and derivative bounds of $f_\sigma$ follow from
convolution. The bound in $\mathcal X_h$ is uniform in $\sigma$
since convolution does not increase the $L^2$ norm.

\step{Step~2. Regularization of the control}
We return to the time interval $[0,h]$. For $3h/4\leq t_*\leq h$
let $\Psi$ solve \cref{eq:adjoint} on $(0,t_*)$ with
$\Psi(t_*)=\psi\in H(G)$. For each integer $k\geq0$ and each
fixed $c>0$ with $ch<t_*$, we have
\begin{align}\label{eq:adjreg}
 \|\Psi\|_{L^\infty_t L^2_x}+\|\nabla\Psi\|_{L^2_{t,x}}
     &\leq C\|\psi\|_2,\nonumber\\
 \|\Psi\|_{C^k([0,t_*-ch]\times\overline G)}
     &\leq C_k h^{-N_k}\|\psi\|_2 .
\end{align}
Indeed, in reversed time the equation is a Stokes equation with
smooth lower-order coefficients. The energy test gives the first
line. Averaging the gradient squared over an initial interval of
length comparable to $h$ gives an $H^1$ starting bound with a
factor $C h^{-1/2}$. The Stokes test then bounds the strong norm,
in particular the $L^2_t L^2_x$ norm of the time derivative.
For each further time derivative use its $L^2$ bound to start
an energy estimate by averaging on the next short interval, then
repeat the gradient averaging and Stokes test. The new sources
are first-order operators with smooth coefficients applied to
previous time derivatives. All these estimates may first be
made on the projected equations. For any fixed number of steps
one divides the available time $ch$ into that many pairs of
subintervals. The losses are powers of $h^{-1}$. The equations
and elliptic Stokes estimates now give uniform spatial Sobolev
bounds of arbitrary fixed order. In the induction from $H^j$ to
$H^{j+1}$ one uses the bound of the next time derivative in
$H^{j-1}$ and the lower-order terms in $H^{j-1}$. Taking enough
time derivatives first and applying Sobolev embedding proves
\cref{eq:adjreg}.

In particular,
\begin{align}\label{eq:molltest}
 \Bigl|\int_0^{t_*}(f_\sigma-f,\Psi)\dd t\Bigr|
   \leq C\sigma\|f\|_{L^1}\|\Psi\|_{C^1([0,\, 2h/3]\times\overline G)}
   \leq D_h r\sigma\|\psi\|_2 .
\end{align}
Translate the mollifier onto the test function to obtain the
first bound. Duality with $y(t_*)=0$ gives the remaining estimate
in \cref{eq:linearstep}.
\end{proof}

\subsection{Estimate of the final velocity with a horizontal control}

Let $\bar u$ be a smooth free trajectory on the fixed interval
and take $B_0=\bar u$. The difference $z=u-\bar u$ satisfies
\begin{align}\label{eq:stepPDE}
 \begin{cases}
 \mathcal L z+\dv(z\otimes z)+\nabla p=v &\text{in }(0,h)\times G,\\
 \dv z=0,\qquad z|_S=0,\qquad z(0)=z_i .
 \end{cases}
\end{align}
For the iteration we need a control which tends to zero with the
initial error and reduces that error by a factor of order $r^{p_m}$
for some $p_m>0$.

\begin{proposition}\label{prop:step}
For every integer $m\geq0$ there exist $p_m\in(0,1]$ and
$C_m\geq1$, independent of the subinterval, with the following
property. Let $0<r<1$ and $z_i\in V(G)$ satisfy
$\|z_i\|_{H^1}\leq r$ and $\exp(C_m h^{-4})r^{1/8}\leq1$.
There exist a horizontal control $v\in C_c^\infty((0,h)\times Q)^d$
and a strong solution $z$ of \cref{eq:stepPDE} such that
\begin{align}\label{eq:gain}
 \|v\|_{C^m}+\|z\|_{\mathcal X_h}
        &\leq \exp(C_m h^{-4})r^{1/8},\nonumber\\
 \|z(h)\|_{H^1}&\leq \exp(C_m h^{-4})r^{1+p_m}.
\end{align}
The spatial support of $v$ is contained in a fixed compact subset
of $Q$, independent of $m,h,r$ and $z_i$.
\end{proposition}

\begin{proof}
\step{Step~1. Bounds for the profiles}
Take $f,f_\sigma$ from \cref{lem:linearstep}. In
\cref{lem:momentfields} use the force $f_\sigma/r$, then multiply
each resulting field $A_j$ and potential $\phi_j$ by $\sqrt r$ and
the pressure $p_c$ by $r$. Thus
\begin{align*}
 F=f_\sigma+\sum_j \FF_0(A_j)+\nabla p_c
\end{align*}
is horizontal. Since $f_\sigma$ vanishes outside $[h/4,3h/5]$, we may choose
successive time cutoffs with nested supports in $(h/6,2h/3)$,
each equal to one on the preceding support. We obtain them by
rescaling fixed functions of $t/h$. The box
primitives enlarge the coordinate intervals only to include the
fixed bumps. We may thus fix nested boxes inside $Q$ for all
the corrections. We also fix distinct frequencies in \cref{eq:smallapp}.

For any fixed number of derivatives, $A_j,\phi_j,H_j$ are bounded
in the corresponding norms by
\begin{align}\label{eq:sizeB}
                   B=\exp(C h^{-4})\,r^{1/2}\sigma^{-N}.
\end{align}
The corresponding bound for $F,f_\sigma,p_c$ is $B^2$.
Indeed, for the normalized force we only use integration,
differentiation, products and rescaled cutoffs. In particular we
never differentiate the square root of a time-dependent moment.
For $B\leq1$, the half-line formulas and the Neumann estimates
give a bound $CB$ for each correction in \cref{eq:smallapp} with
$U=\bar u$, before multiplication by powers of $\delta$ and
evaluation of the phase. For the profiles this bound includes
the factor $e^{-c_*z_{\rm n}}$, where $z_{\rm n}$ is the fast
normal coordinate. We choose $C,N$ in \cref{eq:sizeB} after
fixing all the derivative orders used below.

Define
\begin{align}\label{eq:vstep}
                  v=F+(D_\delta-\Delta)H
\end{align}
at $\theta=t/\delta^2$, with $H$ as in \cref{sec:reduced}.
Then $\|v\|_{C^m}\leq C B\delta^{-2(m+1)}$.
For now assume $B\delta^{-2}$ sufficiently small. The Stokes test
in \cref{eq:stepPDE} about the fixed smooth $\bar u$, followed by the
equation for $\pa_t z$, gives
\begin{align}\label{eq:strongstep}
                  \|z\|_{\mathcal X_h}\leq C(r+B\delta^{-2}).
\end{align}
Indeed, for $Y=\|\nabla z\|_2^2$ we have
$Y'+c\|\AAst z\|_2^2\leq C(Y+Y^3+\|v\|_2^2)$, with constants
uniform on the fixed reference interval.

\step{Step~2. Estimate of the oscillating part of the velocity}
Use \cref{eq:smallapp} with $U=\bar u$ and its pressure. The force
used in \cref{eq:horizontal} is $f_\sigma$, whereas $\bar u$ is
a free trajectory. Thus the remainder contains $-f_\sigma$. More
precisely,
\begin{align}\label{eq:stepapp}
 \sup_t\|\NN(u^a,p^a)-v+f_\sigma\|_2
    +\sup_t\|u^a-\bar u-a\|_2 &\leq C B\sqrt\delta,\nonumber\\
 \|u^a\|_\infty+\|\dist(x,S)\nabla u^a\|_\infty &\leq C .
\end{align}
Here $a=\sum\limits_j A_j\cos(n_j t/\delta^2)$.
Each outer error term in the calculation of \cref{eq:smallerror} contains at least one
correction or its derivative and a factor $\delta$. The
uncancelled layer terms contain at least one decaying profile
and no negative power of $\delta$ after Taylor expansion.
They are bounded by $CB e^{-c_*z_{\rm n}}$. The leading layer
itself has $L^2$ norm at most $CB\sqrt\delta$, and the remaining
outer additions are $O(B\delta)$. This proves \cref{eq:stepapp}.

Apply the Stokes test to $\bar u+z-u^a$, whose initial value is $z_i$.
By \cref{eq:stepapp}, Hardy's inequality bounds the mixed terms
as in the proof following \cref{eq:smallerror}. The forcing is
bounded in $L^2$ by $C(B^2+B\sqrt\delta)$. Since $r\leq B^2$,
the estimate following \cref{eq:smallerror} gives
$\sup_t\|\bar u+z-u^a\|_{H^1}\leq C(B^2+B\sqrt\delta)$.
Together with \cref{eq:stepapp} this yields
\begin{align}\label{eq:stronggap}
 \sup_{[0,h]}\|z-a\|_2+
            \sup_{[2h/3,h]}\|z\|_{H^1}
           \leq C(B^2+B\sqrt\delta).
\end{align}
In the second term we used the vanishing of all corrections on
the final third. The constants in this test do not involve large
time derivatives of $v$.

\step{Step~3. Estimate by duality}
Take $t_*=7h/8$ in \cref{eq:adjreg} and $\|\psi\|_2=1$.
Subtract the equation for $y$ in \cref{lem:linearstep} from
\cref{eq:stepPDE} and test by $\Psi$. Since $y(0)=z_i$ and
$y(t_*)=0$, \cref{eq:Dstress,eq:vstep} give
\begin{align}\label{eq:endtest}
 (z(t_*),\psi)
 =\int_0^{t_*}\bigl(f_\sigma-f+(D_\delta-\Delta)H,\Psi\bigr)\dd t
  +\int_0^{t_*}\bigl(z\otimes z-\av{a\otimes a},D\Psi\bigr)\dd t .
\end{align}
Indeed $\av{a\otimes a}=\tfrac12\sum\limits_j A_j\otimes A_j$,
where the average is taken before setting $\theta=t/\delta^2$.
By integration by parts,
$(\sum\limits_j \FF_0(A_j),\Psi)=-(\av{a\otimes a},D\Psi)$, since
$\Psi$ is divergence-free and vanishes on $S$.

By \cref{eq:molltest} the contribution of $f_\sigma-f$ is bounded
by $D_h r\sigma$. For $(D_\delta-\Delta)H$, first integrate the
total time derivative by parts onto $\Psi$. Each resulting
integral contains a smooth compactly supported amplitude times
$\cos(n_j t/\delta^2)$. Integrating by parts $k$ more times and
using \cref{eq:adjreg} bounds the sum by $D_h B\delta^{2k}$
for any fixed positive integer $k$. Here $B$ includes derivatives
through the required orders. There are no time boundary terms.

On $[0,3h/4]$ we can replace $z\otimes z$ in \cref{eq:endtest}
by $a\otimes a$ with an error bounded by $D_h B^2(B+\sqrt\delta)$,
using \cref{eq:stronggap} and the bound on $\nabla\Psi$ in
$L^\infty$. The difference $a\otimes a-\av{a\otimes a}$ consists
only of nonzero modes, so one integration by parts in time bounds
its contribution by $D_h B^2\delta^2$. On $[3h/4,t_*]$ the mean
tensor is zero. There we use
$\|z\otimes z\|_2\leq C\|z\|_{H^1}^2$ and the energy bound on
$\nabla\Psi$ to obtain $C(B^2+B\sqrt\delta)^2$.
Taking the supremum over $\psi$ yields
\begin{align}\label{eq:dualbound}
 \|z(t_*)\|_2
       \leq D_h\bigl(r\sigma+B\delta^{2k}+B^2(B+\sqrt\delta)\bigr).
\end{align}
There is no force on $[t_*,h]$. The energy test there gives an
integral bound $C\|z(t_*)\|_2^2$ for the squared gradient. Averaging
in the first half and integrating $Y'\leq C(Y+Y^3)$ from that
time, using \cref{eq:stronggap}, gives
$\|z(h)\|_{H^1}\leq C h^{-1/2}\|z(t_*)\|_2$.

\step{Step~4. Choice of the parameters}
Set $\alpha=1/(8(m+1))$ and choose an integer $k$ with
$2k\alpha\geq1$. This fixes the number of derivatives needed in
Step~3, hence the exponent $N$ in \cref{eq:sizeB}. We now take
\begin{align}\label{eq:powers}
 p_m=\frac{\alpha}{16(N+1)},\qquad
 \delta=r^\alpha,\qquad \sigma=\tfrac12 c_Q h r^{p_m}.
\end{align}
By \cref{eq:powers}, $B\leq D_h r^{1/2-Np_m}$ and
$Np_m<\alpha/16$. In particular
$B\delta^{-2(m+1)}\leq D_h r^{1/4-Np_m}$, with $1/4-Np_m>1/8$.
The exponents of $r$ for $B\delta^{2k}$, $B^3$ and $B^2\sqrt\delta$
are bounded below, respectively, by
\begin{align*}
 3/2-Np_m,\qquad 3/2-3Np_m,\qquad 1-2Np_m+\alpha/2 .
\end{align*}
Each exceeds $1+p_m$. The term $r\sigma$ has the required power
as well. Thus \cref{eq:strongstep,eq:dualbound} imply
\cref{eq:gain} after increasing $C_m$. Increasing it once more
makes the hypothesis of the proposition imply every smallness
condition used above, including those on $\delta$ for the collar
cutoff and on $B\delta^{-2}$. This proves the proposition.
\end{proof}

\subsection{Iteration on a sequence of time intervals}

We explain how to choose the lengths of the successive intervals.
To obtain a smooth control we also have to let the number of
derivatives estimated in \cref{eq:gain} tend to infinity. The
argument will apply to both distributed and boundary controls.

\begin{lemma}\label{lem:sum}
Let $I$ be a bounded interval of positive length. Consider the
Navier--Stokes difference equation about a fixed smooth trajectory
on $\overline I$, either with a distributed control as in
\cref{eq:stepPDE} or with zero body force and Dirichlet trace
$v$ times a fixed smooth boundary field. Write $V$ for the space of
solenoidal $H^1_0$ fields on the corresponding domain.
For each integer $m\geq0$, suppose there are $p_m>0$ and $C_m\geq1$
such that on every subinterval of length $0<h\leq1$, for every
$0<r<1$ with $\exp(C_m h^{-4})r^{1/8}\leq1$ and every $z_i\in V$
with $\|z_i\|_{H^1}\leq r$, there exist a smooth control $v$ and
a strong solution from $z_i$ satisfying \cref{eq:gain}. Assume
that $v$ vanishes near both time endpoints, that the final
difference belongs to $V$ and that all the controls have spatial
support in a common compact set.
Then every sufficiently small initial difference in $V$ can be driven to zero
before the end of $I$ by a smooth control vanishing near the initial
time and with the same restriction on its spatial support.
The difference is strong on $\overline I$.
Both the difference and the control can be taken zero on a final
interval of positive length.
\end{lemma}

\begin{proof}
Decrease $p_m$ into $(0,1]$ and if needed increase $C_m$. Let
$h_j=c/(j+1)^2$, $j\geq0$, with $c>0$ small enough that
$h_0\leq1$ and the sum is less than the available length.
Choose nonnegative integers $m_j\to\infty$ so slowly that, eventually,
\begin{align*}
             p_{m_j}\geq(j+1)^{-1/2},\qquad C_{m_j}\leq j+1 .
\end{align*}
For example choose the largest $m\leq j$ satisfying both conditions
and use $0$ when the set is empty. Every fixed $m$ qualifies for
all sufficiently large $j$. Put
\begin{align*}
 S_j=S_0\prod_{i<j}(1+p_{m_i}/2),\qquad r_j=e^{-S_j}.
\end{align*}
The product grows at least as fast as $c_1\exp(c_2\sqrt j)$ for
positive constants $c_1,c_2$. We can therefore choose $S_0$ so large
that for all $j$
\begin{align*}
     C_{m_j}h_j^{-4}\leq\min\{p_{m_j}S_j/2,S_j/16\}.
\end{align*}
Starting with a difference of norm at most $r_0$, we apply
\cref{eq:gain} successively with $m=m_j$, $h=h_j$ and $r=r_j$.
Indeed,
\begin{align*}
 e^{C_{m_j}h_j^{-4}}r_j^{1+p_{m_j}}
 \leq e^{-(1+p_{m_j}/2)S_j}=r_{j+1}.
\end{align*}
On the $j$th interval the control in
$C^{m_j}$ and the difference in the strong norm are at most
$e^{-S_j/16}$. These bounds are summable. In particular the
piecewise solution has limit zero in $H^1$, and its time derivative
is in $L^2$ across the joins by equality of the time traces.
Let $t_\infty$ be the accumulation time. For any fixed $k$, all
but finitely many intervals have $m_j\geq k$. On these intervals
the derivatives of the controls through order $k$ are bounded by
$e^{-S_j/16}$. Each of the finitely many earlier controls is smooth
and vanishes near the endpoints of its interval. Extending each
control separately by zero, we thus obtain a series converging in
$C^k$ for every $k$. Its sum is smooth and vanishes for
$t\geq t_\infty$. We take the difference equal to zero there.

To verify the equation across $t_\infty$, integrate against a
smooth solenoidal test compactly supported in space and time
and sum over the first $j$ intervals. The intermediate time traces
cancel. The last endpoint term tends to zero since the final
difference has $H^1$ norm at most $r_j$. The strong bounds and
\cref{eq:xprod} give convergence of the viscous and convective
terms in $L^2$ on the union of the intervals. The trace theorem
gives the prescribed boundary values, and de Rham's theorem
recovers a pressure on the whole interval.
\end{proof}

\begin{proof}[Proof of \cref{th:interior} in dimension two]
Choose $[a,b]\subset(0,\tau)$ in the interior of an interval on
which the prescribed trajectory $\bar u$ is smooth, as in
\cref{sec:tracking}. By \cref{prop:step,lem:sum}, there is a
neighborhood of zero in $V(G)$ from which the difference
$u-\bar u$ can be driven to zero before $b$, starting at $a$.
Apply the planar case of \cref{th:scalar} with final time $a$ and
target $\bar u(a)$ to reach this neighborhood. Both controls are
horizontal, smooth and zero near $a$. Their concatenation is
therefore of the form $e_1\zeta$ with
$\zeta\in C_c^\infty((0,\tau)\times\omega)$.

On the last part of $[a,b]$ the two trajectories already coincide.
Choose there a time from which the energy inequality holds for
$\bar u$ and continue with this prescribed solution. The energy
equalities on the strong intervals and the energy inequalities on
the initial and final intervals give the Leray--Hopf inequality
on $[0,T]$. When $\bar u=0$, the solution is strong from the time
$t_0$ in \cref{lem:insert} onwards. We may choose this time
arbitrarily small and take the solution strong from time zero
if $u_*\in V(G)$.
\end{proof}

\section{Approximate controllability in dimension three}\label{sec:scalar}

We now take $d=3$ and choose coordinates such that $e=e_3$. The
control has the form $(0,0,\zeta)$. We shall call such a control
vertical. We again fix an open box $Q\Subset\omega$ and write
$x'=(x_1,x_2)$. The operators $\nabla'$ and $\Delta'$ act on $x'$.

\subsection{The moments of the force}

The two horizontal components have to be eliminated simultaneously.
To see the obstruction, observe that a vertical force, a gradient
of compact support and the divergence of a symmetric tensor of
compact support are all orthogonal to the horizontal rigid motions
\begin{align*}
 \mathcal K=\{K(x)=(b_1-\lambda x_2,b_2+\lambda x_1,0):
                      b_1,b_2,\lambda\in\R\}.
\end{align*}
For a force $g$ we denote by $\mathfrak m(g)$ the linear form on
$\mathcal K$ given by $\mathfrak m(g)(K)=\int_G g\cdot K\dd x$.
The boundary will again allow us to modify these moments. We
distinguish the subspace
$\mathcal K_0=\{K\in\mathcal K: K\cdot\nOut|_S=0\}$.
It has dimension at most one. Indeed, the flow of a tangent rigid
motion preserves $G$, and no nonzero translation preserves a bounded
domain. Hence $K\mapsto\lambda$ is injective on $\mathcal K_0$. Thus
$\mathcal K_0$, if nonzero, is generated by rotation about a
vertical line. We fix the generator $K_*$ with $\lambda=1$ in that
case.

Given a scalar function $H\in C_c^\infty(Q)$, define
$A=\nabla\phi+e_3 H$ by solving
\begin{align}\label{eq:vertpot}
 \begin{cases}
 \Delta\phi=-\pa_3 H &\text{in }G,\\
 \pa_{\nOut}\phi=0 &\text{on }S,\\
 \int_G\phi=0 .
 \end{cases}
\end{align}
Then $A$ is divergence-free and tangent to $S$. We allow complex
amplitudes. For a positive integer $n$ set
\begin{align*}
 a=\re(A e^{\ii n\theta}),\qquad
 \Theta=-\re(\nabla^S\phi\,e^{\ii n\theta-\mu_n z}),\qquad
 b=B_\Theta=\re(B e^{\ii n\theta}).
\end{align*}
Since $Q_\Theta(0)=-\re(e^{\ii n\theta}\Delta_S\phi/\mu_n)$,
the Neumann condition in \cref{eq:harm} gives, in terms of the
outward normal,
\begin{align}\label{eq:Bwall}
                        B\cdot\nOut=-\Delta_S\phi/\mu_n .
\end{align}
We use the same notation for $\phi$ and its trace. Extending
\cref{eq:Dstress} to complex amplitudes, we introduce the first
two terms of the mean force, modulo pressure gradients,
\begin{align}\label{eq:DE}
 \FF_0(A)&=\tfrac12\re\bigl((A\cdot\nabla)\overline A\bigr)
                              -\tfrac14\nabla|A|^2,\nonumber\\
 \FF_1(A)&=\tfrac12\re\bigl((A\cdot\nabla)\overline B
        +(B\cdot\nabla)\overline A-\nabla(A\cdot\overline B)\bigr).
\end{align}
The frequency $n$ is implicit in $\FF_1(A)$. Both fields in
\cref{eq:DE} vanish outside $\supp H$, since there $A$ and $B$
are gradients. When tested against divergence-free fields vanishing
on $S$, they agree with the divergences of $\av{a\otimes a}$ and
$\av{a\otimes b+b\otimes a}$, respectively. For the first term,
integration by parts gives
\begin{align}\label{eq:wallmoment}
 \mathfrak m(\FF_0(A))(K)
       =-\tfrac14\int_S|\nabla^S\phi|^2\,K\cdot\nOut\dd S
                           \qquad(K\in\mathcal K).
\end{align}
Indeed $\av{a\otimes a}$ is symmetric, $DK$ is skew-symmetric
and $a\cdot\nOut=0$ on $S$. Only the pressure gradient in $\FF_0(A)$
contributes to \cref{eq:wallmoment}. In particular, if $G$ has a
vertical axis of symmetry, the torque about this axis vanishes.

\subsection{Choice of the moments}

We first prove that this is the only restriction on the moments of
the leading term. We may even take real amplitudes.
\begin{lemma}\label{lem:scalarcone}
For real fields \cref{eq:vertpot}, the positive cone of
$\mathfrak m(\FF_0(A))$ is the annihilator of $\mathcal K_0$ in
$\mathcal K^*$. A fixed finite family suffices. It may be chosen
using any smaller box as control region.
\end{lemma}

\begin{proof}
\step{Step~1. Choice of two boundary patches}
For $K\notin\mathcal K_0$, the function $\nOut\cdot K$ has both signs,
since its integral is zero. Each strict sign set has an open part
where $(\nOut)_3\ne0$. Otherwise $e_3$ is tangent throughout that sign
set. The symmetry of the Weingarten map gives
$D_{e_3}\nOut\cdot w=D_w\nOut\cdot e_3=0$ for every tangent vector $w$
there. Thus on a vertical generator the normal is constant.
The field $K$ is independent of height, so $\nOut\cdot K$ is also
constant along the generator. By continuity and local continuation
of the tangent flow it can have no finite endpoint. This contradicts
boundedness of $S$.

\step{Step~2. Approximation on the boundary}
Fix one of these patches, written as a graph over $x'$ with
$(\nOut)_3\ne0$. We claim that the closure in $C^1(S)$ of the functions
$\phi|_S+c$, with real $\phi$ from \cref{eq:vertpot} and $c\in\R$, contains
a nonzero smooth function supported in the patch. Let $\ell$
annihilate the traces and constants, and put
$\mathcal T(f)=\ell((Nf)|_S)$ as in \cref{lem:runge}.
The interior harmonic distribution $\mathcal T$ satisfies
$\pa_3\mathcal T=0$ on the control box, hence throughout $G$ by
unique continuation. Locally below or above a smaller graph patch
it is therefore a planar harmonic function $d(x')$ smooth across
the graph. Indeed a fixed horizontal slice inside $G$ gives the
same function on every local vertical segment by independence of
$x_3$. This slice and the smaller patch can be fixed geometrically.

On this smaller patch the functional $\ell$ acts by integration
against $-\pa_{\nOut} d$. To check this, subtract integration against
$d$ from $\mathcal T$ locally. On tests $\Delta\psi$ for smooth
Neumann functions supported in the coordinate neighborhood the
difference is
$\ell(\psi|_S)+\int_S\psi\,\pa_{\nOut} d\dd S$ by Green's formula.
The difference is supported on the boundary and is zero on these
tests when $\psi|_S=0$. The normal jet argument in \cref{lem:runge}
with tangential cutoffs makes the difference zero locally, giving
the asserted action on arbitrary smooth traces supported there.

In graph coordinates put $w_d(x')=\nOut'(x')\cdot\nabla' d(x')$.
There is a smaller patch and a smooth nonzero differential operator
$L$ of order at most four on it such that $Lw_d=0$ for \emph{all}
planar harmonic functions $d$. In fact the 15 derivatives of $w_d$
of orders zero through four are linear combinations, with smooth
coefficients, of at most 11 independent entries in the jet of $d$
through order five. The relation
$\pa_2^2 d=-\pa_1^2d$ leaves at most two entries at each positive
order. On a neighborhood where this matrix has its maximal rank
one can choose a nonzero smooth left null vector by elimination
on a nonvanishing minor, or choose a constant vector if the rank
is zero. The coefficients of that vector give $L$.
Take a smooth compactly supported test $\zeta$ there for which
$L^*\zeta\ne0$, with formal adjoint for $\dd S$. Such a test exists
since $L$ is a nonzero operator. Then every $\ell$ above vanishes
on $L^*\zeta$, proving the closure assertion by Hahn--Banach.

\step{Step~3. Choice of finitely many fields}
The constructed trace is nonconstant and its support lies in a
strict sign set. Approximation in $C^1$ and \cref{eq:wallmoment}
produce both signs of the moment on $K$. Compactness of the unit
sphere of a complement of $\mathcal K_0$ gives a finite family
whose moments take both signs on every nonzero element of that
complement. By finite-dimensional separation, zero is interior to
their convex hull relative to the annihilator. This proves the lemma.
\end{proof}

It remains to prescribe the torque when $\mathcal K_0\ne\{0\}$.
For this purpose we shall use $\FF_1$. Its moment on $K_*$ depends
on the phase difference between the velocity and the harmonic
correction to the boundary layer.

\begin{lemma}\label{lem:torquewave}
Suppose $\mathcal K_0\ne\{0\}$. For real $A$ as in
\cref{eq:vertpot} one has $\mathfrak m(\FF_1(A))(K_*)=0$.
For any two distinct positive integer frequencies one can choose complex
fields of the same form at these frequencies with
\begin{align}\label{eq:twosigns}
                 \mathfrak m(\FF_1(A_\pm))(K_*)=\pm1 .
\end{align}
\end{lemma}
\begin{proof}
Write $K_*\phi=K_*\cdot\nabla^S\phi$ on $S$. Rotations about
the symmetry axis preserve surface measure and the induced metric.
Hence $K_*$ is skew-symmetric in $L^2(S)$ and commutes with
$\Delta_S$. Integrating the expression for $\FF_1(A)$ by parts, we
use $K_*\cdot\nOut=A\cdot\nOut=0$ and \cref{eq:Bwall} to obtain
\begin{align}\label{eq:spin}
 \mathfrak m(\FF_1(A))(K_*)
 &=\int_S\av{(\nOut\cdot b)(K_*\cdot a)}\dd S
   =-\tfrac12\re\Bigl(\mu_n^{-1}
             \int_S\Delta_S\phi\,\overline{K_*\phi}\dd S\Bigr).
\end{align}
The last integral is purely imaginary. Indeed, moving $K_*$ by
skew-symmetry and commuting it with $\Delta_S$ gives the negative
of the complex conjugate of the integral. It is thus zero for real
$\phi$. Choose a real potential
$\phi_0$ with $K_*\phi_0$ nonzero on $S$. For this one may use
the local approximation proved in \cref{lem:scalarcone}, taking
a graph patch off the rotation axis small enough to contain no
whole circular orbit. A nonzero smooth function supported there
cannot be invariant under rotation. The derivative $K_*\phi_0$
is itself an admissible potential, with input $K_*H_0$ when
$H_0$ is the input for $\phi_0$. This follows by differentiating
under the rotation group, which commutes with $\pa_3$, the
Laplacian and the Neumann condition. Differentiation preserves
the compact support of the input in the box.

For $\phi=\phi_0+\ii K_*\phi_0$ we have
\begin{align*}
 \int_S\Delta_S\phi\,\overline{K_*\phi}\dd S
                  =-2\ii\|\nabla^S K_*\phi_0\|_{L^2(S)}^2 .
\end{align*}
The norm is positive since a constant derivative on a periodic
orbit must vanish. As $\mu_n^{-1}=(1-\ii)/\sqrt{2n}$, the torque
in \cref{eq:spin} is $\|\nabla^S K_*\phi_0\|_{L^2(S)}^2/\sqrt{2n}$
for this choice of $\phi$ and its negative for $\overline\phi$.
Taking the two signs at the prescribed frequencies and rescaling
gives \cref{eq:twosigns}.
\end{proof}

\begin{example}
In the unit ball one can compute the torque explicitly. Let
$K_*=(-x_2,x_1,0)$. Suppose $0\in Q$ and take $B_\rho(0)\Subset Q$.
Put $s=|x|$ and $P=(x_1-\ii x_2)x_3$.
Take a smooth radial function $F$ constant near zero
and equal to $3/5+(2/5)s^{-5}$ for $s\geq\rho$, and put
\begin{align*}
 \phi=P F(s),\qquad
 H=(x_1-\ii x_2)\bigl(3-sF'(s)-5F(s)\bigr).
\end{align*}
Then $\supp H\subset\overline{B_\rho(0)}\subset Q$ and
$\Delta\phi=P(F''+6F'/s)=-\pa_3 H$.
The boundary derivative vanishes since $2F(1)+F'(1)=0$.
On the sphere $\phi=P$, $\Delta_S P=-6P$ and $K_*P=-\ii P$.
For frequency $2$ we have $\mu_2=1+\ii$ and
$\int_S |P|^2\dd S=8\pi/15$. Formula \cref{eq:spin} gives
$4\pi/5$, whereas the conjugate mode gives $-4\pi/5$.
Both leading moments in \cref{eq:wallmoment} are zero.
\end{example}

\subsection{Quadratic terms with compact support}

Once the three moments vanish we can work entirely inside the
control region. We first write the horizontal part as a divergence
and then approximate the resulting symmetric tensor by a sum of
tensor squares.

\begin{lemma}\label{lem:compactstress}
Let $g\in C_c^\infty(I\times Q)^3$ be real and satisfy
$\mathfrak m(g(t))=0$ for every $t\in I$. For every $N\geq1$
there exist finitely many real fields $P_j$ of the form
\cref{eq:vertpot}, scalar functions $p_c,F$ and a remainder $E_N$
such that
\begin{align}\label{eq:stressvert}
       g+\sum_j \FF_0(P_j)+\nabla p_c=e_3 F+E_N .
\end{align}
All these functions and the potentials of the $P_j$ are smooth
and supported in a fixed compact subset of $I\times Q$. The
function $F$ is independent of $N$ and, for every integer $k\geq0$,
$\|E_N\|_{C^k}\leq C_k N^{-2}$ with $C_k$ independent of $N$.
\end{lemma}

\begin{proof}
\step{Step~1. A symmetric tensor}
Complete $f'= -2g'$ by a smooth compactly supported third component
so that $f$ is orthogonal to every rigid motion in three dimensions.
Besides the three conditions for horizontal rigid motions we need
\begin{align*}
 \int f_3=0,\qquad
 \int x_i f_3=\int x_3 f_i\quad(i=1,2)
\end{align*}
at each time. Take the corresponding linear combination of
$-\pa_i\zeta$, where $\zeta$ is a fixed spatial bump of integral one.
There is a smooth compactly supported symmetric tensor $M$ with
$\dv M=f$, using row divergence. To see this, solve
$\pa_k R_{ik}=f_i$ by the box primitives of \cref{sec:potential}.
Repeated indices in this construction are summed. By the rotation
conditions $\int(R_{ji}-R_{ij})=0$. Use the primitives again to find
$H_{ijk}=-H_{jik}$ with $\pa_k H_{ijk}=R_{ji}-R_{ij}$. Put
\begin{align*}
 T_{ijk}=\tfrac12(H_{ijk}+H_{kij}-H_{jki}),\qquad
 M_{ij}=R_{ij}+\pa_k T_{ijk}.
\end{align*}
Then $T_{ijk}=-T_{ikj}$ and $T_{ijk}-T_{jik}=H_{ijk}$.
This proves both assertions about $M$. All operations so far
are fixed continuous linear maps on smooth data of fixed compact
support.

\step{Step~2. Squares and vertical inputs}
Choose nine unit vectors $u_l$ by applying a common rotation to
the three coordinate vectors and the six vectors
$(e_i\pm e_j)/\sqrt2$ for $i<j$. Choose the rotation outside the
finite union of sets for which a third component is zero, and
reverse individual signs so that $(u_l)_3<0$. Their tensor squares
span the symmetric matrices and sum to $3\operatorname{Id}$.
Write $M=\sum\limits_l m_l u_l\otimes u_l$ by a fixed linear right inverse.
With a smooth cutoff $\chi$ supported in $I\times Q$ and equal to
one on the support of $M$, set
$\alpha_l=\chi\sqrt{C+m_l}$ for $C\geq 1+2\max_l\|m_l\|_\infty$.
Then
\begin{align*}
  \sum_l\alpha_l^2 u_l\otimes u_l=M+3C\chi^2\operatorname{Id}.
\end{align*}
For each $u=u_l$ choose $\xi\in\R^3$ so that
$(\xi_3\xi',-|\xi'|^2)=u$. Take $|\xi'|=\sqrt{-u_3}$ and
$\xi_3=|u'|/\sqrt{-u_3}$. Choose $\xi'$ in the direction of $u'$
if $u'\ne0$ and in any direction otherwise. Set
\begin{align}\label{eq:compactpotential}
 \psi=N^{-2}\alpha_l e^{\ii N\xi\cdot x},\qquad
 P=(-\nabla'\pa_3\psi,\Delta'\psi)
              =\nabla(-\pa_3\psi)+e_3\Delta\psi .
\end{align}
Take the real and imaginary parts as two distinct fields.
After factoring out the exponential, $P$ has leading term
$\alpha_l u$, a purely imaginary term of order $N^{-1}$ and
a real term of order $N^{-2}$, all with smooth coefficients
independent of $N$. The two tensor squares add to
$\re(P\otimes\overline P)$, so the exponential cancels identically
and the term of order $N^{-1}$ vanishes. Summing over the fields,
\begin{align*}
 \sum_j P_j\otimes P_j=M+3C\chi^2\operatorname{Id}+\mathcal R_N,
 \qquad \|\mathcal R_N\|_{C^k}\leq C_k N^{-2}.
\end{align*}
In \cref{eq:stressvert} take
$p_c=\tfrac14\sum\limits_j|P_j|^2-\tfrac32 C\chi^2$,
$F=g_3+f_3/2$ and $E_N=\dv\mathcal R_N/2$.
This proves the assertion with all support properties.
\end{proof}

\subsection{Reduction to a vertical control when the torque vanishes}

Consider a smooth solution $U$ of \cref{eq:interior} on $\overline I$
with regular initial velocity and $f\in C_c^\infty(I\times Q)^3$.
Suppose for the moment that $\mathfrak m(f(t))$ vanishes on
$\mathcal K_0$ at each time. This condition is empty when
$\mathcal K_0=\{0\}$.

Choose the finite real fields in \cref{lem:scalarcone}. Their moment
vectors $v_j$ span the annihilator and have a positive linear
dependence $\sum\limits_j c_j v_j=0$ with every $c_j>0$. Indeed a small
negative multiple of $\sum\limits_j v_j$ is in the convex hull. A fixed
right inverse gives smooth time coefficients $l_j$ with
$\sum\limits_j l_j v_j=-\mathfrak m(f)$. Multiply the fields by
$\chi(t)\sqrt{C c_j+l_j(t)}$ for $C$ sufficiently large and a
cutoff $\chi$ equal to one on the time support of $f$. Denote the
new fields by $A_j$. Then $g=f+\sum\limits_j\FF_0(A_j)$ has zero moment on
all of $\mathcal K$. Use \cref{lem:compactstress} on $g$.

For large $N$ solve first with full force $f-E_N$ and the same
initial data. The difference estimate of \cref{lem:insert} gives
a smooth strong solution $U_N$ on the whole interval with
$\|U_N-U\|_{C(\overline I;H^1)}\to0$. The order of the choices
here is useful, because the spatial derivatives of the $P_j$
can grow with $N$. For this \emph{fixed} $N$, the identity
\begin{align*}
 f-E_N+\sum_j\FF_0(A_j)+\sum_j\FF_0(P_j)+\nabla p_c=e_3 F
\end{align*}
is exact. Use \cref{eq:smallapp} with $U_N$, giving every field
a distinct positive temporal frequency, including the two real
fields of each spatial pair in \cref{eq:compactpotential}.
By \cref{eq:vertpot}, each field differs from the gradient of its
potential by a vertical field supported in $Q$. Since the corrected
mean force $e_3 F$ is also vertical, the proof of \cref{eq:smallerror}
applies without change.
The resulting exact solutions have smooth vertical controls
of compact support and approximate $U_N$ at the endpoint
arbitrarily closely in $H^1$. The triangle inequality gives the
same conclusion for $U$.

\subsection{Cancellation of the torque in an axisymmetric domain}\label{sec:spin}

Suppose that $\mathcal K_0$ is generated by $K_*$ and write
$m(g)=\mathfrak m(g)(K_*)$. Given a control $f$ with arbitrary
torque, we first approximate the corresponding final velocity by
one obtained with a control $f_\e$ satisfying $m(f_\e(t))=0$
for every $t$. The preceding reduction will then apply to $f_\e$.

\step{Step~1. Construction of a control with zero torque}
In the mean force the term $\FF_1(A)$ is multiplied by $\delta$.
To obtain a torque of order one we take $\delta=\e^2$ and an
oscillating velocity of order $\e^{-1}$. Use the two
modes of \cref{lem:torquewave} multiplied by
$\chi(t)-m(f)/4$ and $\chi(t)+m(f)/4$, respectively. Here
$\chi\in C_c^\infty(I)$ equals one on the time support of $f$.
Use the sums of their real waves $a,\Theta,b$ as defined before
\cref{eq:Bwall}. By distinct frequencies and \cref{eq:spin},
\begin{align}\label{eq:spinmean}
 m_0(t,\theta)=\int_S(\nOut\cdot b)(K_*\cdot a)\dd S,\qquad
                           \av{m_0}=-m(f).
\end{align}
Put $\theta=t/\e^4$.
Let $V$ solve \cref{eq:smallcell} and take $b_1=B_V$.
These are the linear wall profiles. Form
\begin{align}\label{eq:spinZ}
                Z=\e^{-1}a+\e b+\e^3 b_1
\end{align}
and define $p_Z,f_Z$ by \cref{eq:forceZ}, with
$D_\delta=\pa_t+\e^{-4}\pa_\theta$. More precisely, take
$\varphi_Z$ to be the sum of the potentials in \cref{eq:spinZ}
with the indicated factors. Then $Z-\nabla\varphi_Z$ is vertical
and supported in $Q$, and $\varphi_Z$ is harmonic outside that
support. Hence $f_Z$ is supported in $Q$. Since $K_*$ is tangent
to $S$ and divergence-free, every gradient has zero torque. In
particular $m(Z)=m(\Delta Z)=0$. The transport
contribution to $m(f_Z)$ is
$\int_S(\nOut\cdot Z)(K_*\cdot Z)\dd S$. The self-interaction of
$\e b+\e^3 b_1$ is a gradient, since this field is itself a
gradient. Using also $a\cdot\nOut=0$ we obtain
\begin{align*}
 m(f_Z)=m_0+\e^2 m_1,\qquad
                  m_1=\int_S(\nOut\cdot b_1)(K_*\cdot a)\dd S .
\end{align*}
Choose a divergence-free field $P_*\in C_c^\infty(Q)^3$ with
$m(P_*)=1$. For instance, take $P_*=(\pa_2\zeta,-\pa_1\zeta,0)$
with $\zeta\in C_c^\infty(Q)$ and $\int_Q\zeta=1/2$. Setting
$g_0=m(f)+m_0$, we take
\begin{align}\label{eq:spinforce}
 f_\e=f+f_Z-(g_0+\e^2 m_1)P_* .
\end{align}
Then $m(f_\e)=0$ at each time and $f_\e$ has compact support in
$I\times Q$.

\step{Step~2. The approximate solution}
By \cref{eq:spinmean}, $\av{g_0}=0$. To cancel the term $g_0P_*$
due to \cref{eq:spinforce} and the interaction of $a$ with $U$, put
\begin{align*}
 c_P=-(\pa_\theta^{-1}g_0)P_*,\qquad
 c=-\pa_\theta^{-1}\PP\BB(a,U).
\end{align*}
We now set
\begin{align}\label{eq:spinapprox}
 Y&=U+Z+\e^3 c+\e^4 c_P,\qquad
 W=-\gamma(z)[b_1+c]_\ta|_S,\nonumber\\
 L&=\e^{-1}\LL_\delta\Theta+\e\LL_\delta V
                       +\e^3\LL_\delta W,\qquad u^a=Y+L,\nonumber\\
 p^a&=p_U+p_Z-\e^{-1}q,\qquad
                  \nabla q=(1-\PP)\BB(a,U) .
\end{align}
The trace and divergence cancellations in \cref{eq:spinapprox}
are exact by \cref{eq:lifttrace,eq:harm}. All additions vanish near both
time endpoints. In the outer equation, the order $\e^{-1}$
terms cancel by $\pa_\theta c$ and the pressure. The order-one term
$g_0 P_*$ cancels with $\pa_\theta c_P$. All remaining outer terms,
including $\e^2m_1 P_*$, are $O(\e)$.

In the collar the heat terms at orders $\e^{-5}$ and $\e^{-3}$
vanish by $\HH\Theta=\HH Q_\Theta=0$ and \cref{eq:smallcell}.
Explicitly the latter tangential coefficient is
$-K_0\pa_z\Theta+\HH V$, with $K_0$ the geometric coefficient
of \cref{eq:cell0}. Its variation from $r=0$ is $O(\e^2 z)$.
The remaining heat terms are bounded by
$C\e^{-1}e^{-c_*z}$. The total normal velocity in the collar
is $O(\e(1+z))$ whereas the normal derivative of $L$ is
$O(\e^{-3}e^{-c_*z})$. Tangential layer derivatives have bound
$C\e^{-1}e^{-c_*z}$ and $\nabla Y=O(\e^{-1})$. Thus, with
$d_S=\dist(x,S)$,
\begin{align*}
 |R_\e|=|\NN(u^a,p^a)-f_\e|
          &\leq C\e+C\e^{-2}\exp(-c_*d_S/\e^2),\\
 \|d_S^2\nabla L\|_\infty&\leq C\e,\qquad
 \|u^a\|_\infty+\|d_S\nabla u^a\|_\infty\leq C\e^{-1}.
\end{align*}
In particular $\|R_\e\|_2\leq C\e^{-1}$ and
$\|R_\e\|_{H^{-1}}\leq C\e$ uniformly in time, the latter
by Hardy's inequality.

\step{Step~3. Stability}
We adapt the modified energy of \cref{sec:stability} to the new
amplitude and frequency.
Use the spectral cutoff $S_\e$ at eigenvalue $\e^{-2}$,
$M_c=(Da+(Da)^T)/2$ and $M_s=\pa_\theta^{-1}M_c$. The energy
correction is now
$\e^3(M_s S_\e w,S_\e w)$. Differentiating the phase
produces precisely $\e^{-1} M_c$. The high-mode difference
has the bound in \cref{eq:strain} with $\e$ in place of $\delta$.
The new test has $L^2$ norm at most $C\e^3\|w\|_2$ and gradient
norm at most $C\e^2\|w\|_2$. The layer strain is absorbed for
small $\e$. Thus the argument of \cref{eq:Efinal} gives
\begin{align*}
 \sup_I\|w\|_2^2+\int_I Y_w\dd t\leq C\e^2,\qquad
                          Y_w=\|\nabla w\|_2^2 .
\end{align*}
The Stokes test gives
$Y_w'\leq C\e^{-2}Y_w+CY_w^3+C\e^{-2}$.
Averaging over intervals of length $\e^2$ produces a starting
value at most $C$, or one uses zero at the initial time.
As long as $Y_w\leq K$, Gronwall's inequality gives
$Y_w\leq C'\exp(C+CK^2\e^2)$ on such an interval, since the
last term integrates to at most $C$. Choose $K$ large, then
$\e$ small, to exclude a first time at which $Y_w=K$.
This gives strong existence for each sufficiently small fixed
$\e$ by the Galerkin argument of \cref{sec:stability}.
On a fixed final interval the added terms vanish and the
coefficients are bounded, so the endpoint $H^1$ error is
$O(\e)$ as in \cref{eq:exact}. The exact solution for $f_\e$
is smooth by the argument of \cref{prop:slow}.

\begin{proof}[Proof of \cref{th:scalar} in dimension three]
Let $y\in V(G)$. By \cref{lem:insert} choose a smooth control
supported in a box compactly contained in $Q$ which gives an error
less than $\eta/3$ at time $T$ in $H^1(G)$. If $\mathcal K_0\ne
\{0\}$, use \cref{sec:spin} to replace this control by one with
zero torque, changing the final velocity by less than $\eta/3$.
For this fixed control the reduction to a vertical control changes
the final velocity by less than $\eta/3$ if we first choose $N$
large and then $\delta$ small. All the approximations are made on
the same interval $(t_0,T)$ and with the same initial velocity at
$t_0$. Joining the strong solution to the initial free trajectory
as in the planar case gives a Leray--Hopf solution. We obtain a
control $e_3\zeta$ with
$\zeta\in C_c^\infty((0,T)\times\omega)$ and the desired accuracy.
Density gives the conclusion for $y\in H(G)$.
\end{proof}

\section{Exact controllability to trajectories in dimension three}\label{sec:scalarstep}

We now prove the analogue of \cref{prop:step} with a single vertical
control. In the preceding proof we first cancelled the torque and
then eliminated the horizontal components of the force. The second
approximation depended on all the derivatives of the first control.
To obtain a bound on the control in terms of the initial error we
carry out the two operations simultaneously, using two different
time scales.

Let $\bar u$ be a smooth free trajectory on a fixed interval.
We use $\mathcal X_h,D_h,r,f_\sigma$ as in \cref{sec:iterate},
with $B_0=\bar u$. In particular $r$ bounds the initial $H^1$
distance to $\bar u$ and $0<h\leq1$.

\subsection{Choice of the two time scales}

Use fixed distinct positive integer frequencies for the fields
$A_j$ of \cref{eq:vertpot} that may be nonzero outside the box.
We call these exterior modes. Write
$a=\sum\limits_j\re(A_j e^{\ii n_j\theta})$ and use the corresponding
sums of $b,\Theta$ from \cref{sec:scalar}. Use a second angle
$\vartheta$ and distinct positive integers for the compact modes,
with sum $a_c=\sum\limits_j P_j\cos(l_j\vartheta)$.
Denote the vertical parts after gradient subtraction by $e_3 H_e$
and $e_3 H_c$, respectively. The subscript $c$ in $a_c,H_c$
refers to compact support. For small $\delta>0$ set
\begin{align}\label{eq:twoangles}
 \theta=t/\delta^2,\qquad \lambda=\delta^4,\qquad
                  \vartheta=t/\lambda^2,\qquad N=\delta^{-1}.
\end{align}
Thus $N$ is the spatial frequency in \cref{eq:compactpotential}.
In the mean force we keep the terms of order zero and one in
$\delta$ for the exterior modes. The second of these terms is
needed to cancel the torque.

\begin{lemma}\label{lem:twoscale}
For all sufficiently small $\delta>0$ there exist two families as
above with a fixed number of modes, smooth scalar functions $p_c,F$
and a smooth remainder $E$ such that
\begin{align}\label{eq:twoscale}
 f_\sigma+\sum_j(\FF_0(A_j)+\delta \FF_1(A_j))+
                \sum_j \FF_0(P_j)+\nabla p_c=e_3 F+E .
\end{align}
All amplitudes and $p_c,F,E$ are supported in time in
$[h/6,2h/3]$. The spatial supports of $p_c,F,E,H_e,H_c$ and of
the compact modes lie in a fixed compact subset of $Q$. For any
given finite set of derivative orders put
\begin{align}\label{eq:scalarB}
                       B_*=D_h\sqrt{r/\delta}\,\sigma^{-N_0}.
\end{align}
There are constants in $D_h$ and $N_0$ independent of $r,\sigma,
\delta,h$ such that the following bounds hold for the listed
orders before evaluation of the fast angles.
\begin{enumerate}
 \item The exterior amplitudes and their potentials, vertical
 inputs and harmonic companions are bounded by $B_*$ with the
 specified space and slow time derivatives.
 \item The compact amplitudes and their vertical inputs have
 bounds $B_*\delta^{-j}$ with $j$ spatial derivatives and any
 specified number of slow time derivatives.
 \item The functions $F$ and $E$ have bounds $B_*^2$ and
 $B_*^2\delta^2$, respectively, with the specified derivatives.
\end{enumerate}
\end{lemma}

\begin{proof}
If there is a symmetry generator $K_*$, start with the two
modes of \cref{lem:torquewave}, with factors
\begin{align*}
          \sqrt{r/\delta}\biggl(\chi(t)\mp
                     \frac{\mathfrak m(f_\sigma)(K_*)}{4r}\biggr).
\end{align*}
Here $\chi=1$ on the time support of $f_\sigma$. The leading
terms have zero moment on $K_*$. The sum of the two moments
of $\delta\FF_1$ on $K_*$ is
$-\mathfrak m(f_\sigma)(K_*)$. Thus after addition of these
terms the remaining moment is in the annihilator of $\mathcal K_0$.
When there is no such generator omit this step.

Add real exterior modes to make all the moments vanish.
For the finite family of \cref{lem:scalarcone} the moment vectors
of $\FF_0+\delta\FF_1$ are a small perturbation of those of $\FF_0$ and
remain in this annihilator by \cref{lem:torquewave} when a
symmetry is present. They therefore have bounded linear right
inverses and a positive dependence with coefficients bounded away
from zero, uniformly for small $\delta$. Indeed invert a fixed
nonsingular minor on the annihilator and correct a positive
dependence at $\delta=0$ by $O(\delta)$ using that inverse.
Use the cutoff and square root construction following
\cref{lem:compactstress}. Finally apply \cref{lem:compactstress}
to $g=f_\sigma+\sum\limits_j(\FF_0(A_j)+\delta \FF_1(A_j))$.

For the uniform bounds, in the last two operations normalize
forces by dividing by $r/\delta$ and restore the factor
$\sqrt{r/\delta}$ for velocity amplitudes. After the first pair
of modes, every fixed smooth norm of the normalized input is
bounded by $D_h\sigma^{-j_0}$ for some $j_0$, by
\cref{eq:linearstep}. The normalized coefficients use only
$f_\sigma/r$, its integrals and nonnegative powers of $\delta$.
In each square root choose the constant by a bound of the same
form large enough that the radicand is at least one everywhere.
The roots then have bounds of this form with possibly larger
powers for each fixed derivative. The cutoffs use nested time
intervals strictly inside $[h/6,2h/3]$ and fixed nested boxes
inside $Q$. Their time derivatives cost powers of $h^{-1}$.
The factors $\delta^{-1}$ due to spatial differentiation in
the second assertion come only from the exponential in \cref{eq:compactpotential}.
That exponential cancels in $\mathcal R_N$, so its divergence
has the stated bound without a lost spatial power. Increase
$N_0$ and the constant in $D_h$ for the finitely many operations.
\end{proof}

\subsection{The solutions of the linearized equations}

With $D_\lambda=\pa_t+\lambda^{-2}\pa_\vartheta$ we take as control
in \cref{eq:stepPDE}
\begin{align}\label{eq:scalarcontrol}
 v=e_3\bigl(F+(D_\delta-\Delta)H_e+(D_\lambda-\Delta)H_c\bigr),
\end{align}
evaluated at the phases in \cref{eq:twoangles}. Let $w_e$ and $w_c$
be the solutions of the linearized equation about $\bar u$ with
zero initial and boundary values and respective right-hand sides
$e_3(D_\delta-\Delta)H_e$ and $e_3(D_\lambda-\Delta)H_c$. We take
the collar of $S$ disjoint from $\overline Q$. We shall need the
first correction to $a$ in $w_e$, whereas the leading term in
$w_c$ suffices.

\begin{lemma}\label{lem:response}
With $B_*$ chosen for sufficiently many fixed derivatives,
\begin{align}\label{eq:response}
 \sup_t\|w_e-a-\delta b-\LL_\delta\Theta\|_2
        &\leq C B_*\delta^{3/2},\nonumber\\
 \sup_t\|w_c-a_c\|_2&\leq C B_*\lambda\delta^{-1}.
\end{align}
\end{lemma}

\begin{proof}
\step{Step~1. The exterior modes}
Let $V$ solve \cref{eq:smallcell} and set $b_1=B_V$.
Put
\begin{align*}
 c&=-\pa_\theta^{-1}\PP\BB(\bar u,a),&
 c_1&=-\pa_\theta^{-1}\PP\BB(\bar u,b),\\
 W&=-\gamma(z)[b_1+c]_\ta|_S,&
 W_1&=-\gamma(z)[c_1]_\ta|_S .
\end{align*}
Both primitives exist by the zero means. Use
\begin{align*}
 w^a_e={}&a+\delta b+\delta^2(b_1+c)+\delta^3 c_1\\
     &+\LL_\delta\Theta+\delta\LL_\delta V
                +\delta^2\LL_\delta W+\delta^3\LL_\delta W_1 .
\end{align*}
This field is divergence-free and vanishes on $S$ and at the
initial time. We estimate its residual modulo a pressure gradient.
Since $a-e_3H_e$ is a gradient, its heat operator is a gradient.
The same holds for the harmonic gradients $b$ and $b_1$. The mixed terms
$\BB(\bar u,a)+\delta\BB(\bar u,b)$ cancel after projection with the fast
derivatives of $\delta^2c+\delta^3c_1$. The remaining outer terms
are bounded by $CB_*\delta^2$ in $L^2$. In the layer the orders
$\delta^{-2}$ and $\delta^{-1}$ of the heat terms cancel exactly
as in \cref{eq:smallcell,eq:smallerror}. The remaining heat terms
are $O(B_*e^{-c_*z})$. The same is true of transport, since the
fixed $\bar u$ vanishes at the wall and its normal component is
$O(\delta z)$ there. Thus the residual has $V(G)'$ norm at most
$CB_*\delta^{3/2}$ by Hardy's inequality. The energy estimate for
the linearized difference gives this bound for the $L^\infty_t L^2_x$
error. The omitted terms from $w^a_e$ in \cref{eq:response} have
the same bound since $\delta\LL_\delta V$ has layer thickness
$\delta$ and size $O(B_*\delta)$.

\step{Step~2. The compact modes}
The compact field $a_c$ itself satisfies the trace conditions.
Modulo pressure its residual is
$g=\BB(\bar u,a_c)$. This has zero $\vartheta$ mean. Its $L^2$ norm
and that of its slow time derivative are bounded by
$C B_*\delta^{-1}$, by \cref{lem:twoscale}. Let $S_\lambda$ be
the spectral projection in \cref{eq:cut} at scale $\lambda$ and
take
\begin{align*}
                 q=-\lambda^2 S_\lambda\pa_\vartheta^{-1}g .
\end{align*}
The primitive is a finite sum with fixed angle frequencies.
We have $\|q\|_2\leq C\lambda^2 B_*\delta^{-1}$ and
$\|\nabla q\|_2\leq C\lambda B_*\delta^{-1}$.
The fast derivative of $q$ cancels $S_\lambda g$. For any
$\phi\in V(G)$,
\begin{align*}
     |(g-S_\lambda g,\phi)|
       =|(g,\phi-S_\lambda\phi)|
          \leq\lambda\|g\|_2\|\nabla\phi\|_2 .
\end{align*}
The slow time derivative, diffusion and linearized transport of
$q$ are also bounded by $C\lambda B_*\delta^{-1}$ in $V(G)'$.
An energy estimate for $w_c-a_c-q$ proves the second bound.
\end{proof}

\subsection{Estimate of the final velocity}

We can now obtain the superlinear estimate required for the
iteration of \cref{lem:sum}.

\begin{proposition}\label{prop:scalarstep}
Let $d=3$. For every integer $m\geq0$ there exist $p_m\in(0,1]$
and $C_m\geq1$, independent of the subinterval, with the following
property. Let $0<r<1$ and $z_i\in V(G)$ satisfy
$\|z_i\|_{H^1}\leq r$ and $\exp(C_m h^{-4})r^{1/8}\leq1$.
There exist $\zeta\in C_c^\infty((0,h)\times Q)$ and a strong
solution $z$ of \cref{eq:stepPDE} with $v=e_3\zeta$ satisfying
\cref{eq:gain}. The spatial support of $\zeta$ is contained in a
fixed compact subset of $Q$, independent of $m,h,r$ and $z_i$.
\end{proposition}

\begin{proof}
\step{Step~1. Approximation of the difference}
Use \cref{eq:scalarcontrol}. By \cref{lem:twoscale,eq:twoangles},
if $B_*\leq1$ we have
\begin{align}\label{eq:scalarcost}
 \|v\|_{C^m}\leq C B_*\delta^{-8(m+1)-m},\qquad
                          L_*=B_*\delta^{-8}.
\end{align}
Indeed a time derivative contributes at most a factor $\delta^{-8}$
and each spatial derivative of a compact mode at most $\delta^{-1}$.
Assume that $L_*$ is sufficiently small. Since $r\leq B_*^2$, the
estimate used in \cref{eq:strongstep} gives
$\|z\|_{\mathcal X_h}\leq C L_*$. The difference between $z$ and
the linearized solution with the same data satisfies the linear
equation with source $-(z\cdot\nabla)z$ and zero initial value.
Its norm in $\mathcal X_h$ is at most $C L_*^2$ by \cref{eq:xprod}.
The linearized solution with initial value $z_i$ and source $e_3 F$
has norm at most $C B_*^2$. Thus for
$Z=a+a_c+\delta b+\LL_\delta\Theta$, \cref{lem:response} gives
\begin{align}\label{eq:fastsum}
 \sup_{[0,h]}\|z-Z\|_2&\leq C(B_*\delta^{3/2}+L_*^2),\qquad
                       \sup_{[0,h]}\|Z\|_2\leq C B_* .
\end{align}
The field $Z$ vanishes on $[2h/3,h]$, where there is no force.
The energy estimate, gradient averaging on $[2h/3,3h/4]$ and the
Stokes test there and afterwards give
\begin{align}\label{eq:scalartail}
          \sup_{[3h/4,h]}\|z\|_{H^1}
                \leq D_h(B_*\delta^{3/2}+L_*^2).
\end{align}
Here we use $Y'\leq C(Y+Y^3)$ for $Y=\|\nabla z\|_2^2$ and
the bound already obtained on $\|z\|_{\mathcal X_h}$.

\step{Step~2. Estimate by duality}
Let $\Psi$ solve \cref{eq:adjoint} with final datum $\psi$ at
$t_*=7h/8$, where $\|\psi\|_2=1$. We introduce the mean tensor
\begin{align*}
 \mathcal M={}&\av{a\otimes a+\delta(a\otimes b+b\otimes a)}_\theta
                                  +\av{a_c\otimes a_c}_\vartheta .
\end{align*}
The analogue of \cref{eq:endtest}, by \cref{eq:twoscale}, is
\begin{align}\label{eq:scalardual}
 (z(t_*),\psi)
    ={}&\int_0^{t_*}\bigl(f_\sigma-f-E,\Psi\bigr)\dd t
        +\int_0^{t_*}(z\otimes z-\mathcal M,D\Psi)\dd t
           \nonumber\\
       &+\int_0^{t_*}
       \bigl(e_3((D_\delta-\Delta)H_e+(D_\lambda-\Delta)H_c),
                                                            \Psi\bigr)\dd t .
\end{align}
The first integral is bounded by $D_h(r\sigma+B_*^2\delta^2)$.
For the last integral move the total time derivative and Laplacian
to the test, using compact support. Integrate by parts in time a
further $k$ times on each mode. By \cref{eq:adjreg} the resulting
bound is $D_h B_*(\delta^{2k}+\lambda^{2k})$. In particular, no
spatial derivative of a compact mode occurs in this estimate.

Consider the tensor integral. On $[3h/4,t_*]$, \cref{eq:scalartail}
and the energy estimate for $\Psi$ give the bound
$D_h(B_*\delta^{3/2}+L_*^2)^2$. On $[0,3h/4]$, we use
\cref{eq:fastsum} and the $L^\infty$ bound for $D\Psi$ to replace
$z$ by $Z$ with an error at most
$D_h(B_*^2\delta^{3/2}+L_*^3)$. Indeed,
\begin{align*}
 \|z\otimes z-Z\otimes Z\|_1
 \leq \|z-Z\|_2\bigl(2\|Z\|_2+\|z-Z\|_2\bigr)
\end{align*}
and $B_*\leq L_*\leq1$. We distinguish the terms containing a
boundary layer from the products of outer velocities.

\step{Step~3. Terms containing the boundary layer}
Near the wall $a_c$ vanishes. The magnitude of
$\LL_\delta\Theta$ is bounded by $CB_*e^{-c_*z_{\rm n}}$ and
its normal component by $C\delta B_* e^{-c_*z_{\rm n}}$,
where $z_{\rm n}=\dist(x,S)/\delta$. The normal component of
$a+\delta b$ has bound $CB_*\delta(1+z_{\rm n})$ by tangency
of $a$. Every tangential derivative of $\Psi$ vanishes at the
wall. At distance $\delta z_{\rm n}$ the tangential derivatives
are therefore bounded by $D_h\delta z_{\rm n}$ by
\cref{eq:adjreg}. In a product paired with $D\Psi$, the
differentiating vector either contributes its small normal
component or differentiates in one of these tangential directions.
Every such product containing a layer has absolute value at most
\begin{align*}
       D_h B_*^2\delta (1+z_{\rm n})e^{-c_*z_{\rm n}} .
\end{align*}
Integration gives $D_h B_*^2\delta^2$. This extra power of
$\delta$ uses the full Dirichlet condition on the adjoint.

\step{Step~4. Terms involving only the outer velocities}
We bound the contribution of $\delta^2 b\otimes b$ by
$D_h B_*^2\delta^2$. After subtracting $\mathcal M$, all the
remaining terms have nonzero temporal frequencies. Within either
family each nonzero sum or difference has absolute value at least
$\delta^{-2}$. For a mixed product, since $\lambda=\delta^4$,
\begin{align*}
 \bigl|l_k/\lambda^2\pm n_j/\delta^2\bigr|
 =\lambda^{-2}|l_k\pm n_j\delta^6|\geq\tfrac12\lambda^{-2}
\end{align*}
as soon as $\delta^6\max_j n_j\leq1/2$. This choice is uniform
since the two finite sets of frequencies are fixed. The slow coefficients and their first time
derivatives are bounded by $C B_*^2$ even for the compact modes.
All amplitudes vanish near the integration endpoints. One
integration by parts in time gives $D_h B_*^2\delta^2$ for these
terms.

Combining these bounds in \cref{eq:scalardual}, taking the
supremum over $\psi$ and smoothing on the last eighth as after
\cref{eq:dualbound}, we conclude that
\begin{align}\label{eq:scalarend}
 \|z(h)\|_{H^1}\leq
              D_h\bigl(r\sigma+B_*\delta^{2k}
                       + B_*^2\delta^{3/2}+L_*^3\bigr).
\end{align}

\step{Step~5. Choice of the parameters}
For fixed $m$ let $\alpha=1/(64(9m+9))$ and take an integer $k$
with $2k\alpha\geq1$. Having fixed the derivative orders in
\cref{lem:twoscale} and hence $N_0$ in \cref{eq:scalarB}, we set
\begin{align}\label{eq:scalarparams}
 p_m=\frac{\alpha}{16(N_0+1)},\qquad
 \delta=r^\alpha,\qquad \sigma=\tfrac12 c_Q h r^{p_m}.
\end{align}
Then $B_*\leq D_h r^{1/2-\alpha/2-N_0p_m}$.
In \cref{eq:scalarcost} both $\|v\|_{C^m}$ and $L_*$ are bounded
by $D_h r^{3/8}$ since
$(9m+8+1/2)\alpha+N_0p_m<1/8$.
Thus the smallness assumptions are met by increasing $C_m$ in
the hypothesis of \cref{prop:scalarstep}. In \cref{eq:scalarend} the
linear oscillations cost at most $D_h r^{1+3/8}$, the cubic
term at most $D_h r^{9/8}$, and
\begin{align*}
             B_*^2\delta^{3/2}\leq
                    D_h r^{1+\alpha/2-2N_0p_m}
                    \leq D_h r^{1+p_m}.
\end{align*}
These choices in \cref{eq:scalarparams} therefore give
\cref{eq:gain}, proving the proposition.
\end{proof}

\begin{proof}[Proof of \cref{th:interior} in dimension three]
Choose $[a,b]\subset(0,\tau)$ on which $\bar u$ is smooth as
in \cref{sec:tracking}. By \cref{th:scalar} at time $a$ we can
make $\|u(a)-\bar u(a)\|_{H^1}$ smaller than the radius given
by \cref{lem:sum,prop:scalarstep} on $[a,b]$. Applying these
results to $u-\bar u$ gives $u=\bar u$ before $b$. All controls
are vertical and vanish near the junction at $a$. Their
concatenation is of the form $e_3\zeta$, with
$\zeta\in C_c^\infty((0,\tau)\times\omega)$.

As in the planar proof, choose a time of agreement in $(a,b)$
from which the energy inequality holds for $\bar u$ and continue
with $\bar u$ itself. This gives a Leray--Hopf solution on $[0,T]$.
If $\bar u=0$, the solution is strong on $[t_0,T]$ for the
arbitrarily small $t_0$ chosen in \cref{lem:insert}, and on
$[0,T]$ if $u_*\in V(G)$.
\end{proof}

\section{Two auxiliary results for smooth vector boundary controls}\label{sec:smooth}

We now turn to \cref{th:boundary}. We first use all the components
of the boundary control. For the linearized system we need an
estimate of the control in terms of the initial velocity. For the
nonlinear system it suffices to approach a given trajectory with a
smooth control. In both cases we restrict a solution on a larger
domain to $\Om$. Since extension by zero of an element of $V(\Om)$
preserves $H^1$ regularity but need not preserve smoothness, we
cut off the resulting trace near the initial time.

\subsection{A boundary control for the linearized system}

Let $\Gamma_0$ be a nonempty relatively open subset of $\Gamma$.
As in the proof of \cref{lem:vectorapprox}, extend $\Om$ to $G$ across
a relatively open set compactly contained in $\Gamma_0$. Fix a box
$Q\Subset G\setminus\overline\Om$. Let $\bar u$ be a smooth solution
of the unforced equations in $\Om$ on a fixed closed interval. Its
trace need not vanish. Extend it smoothly to $\overline G$ using
boundary charts. This gives a coefficient $B_0$ for
\cref{lem:linearstep}, which imposes no condition on its divergence
or trace. We write $\mathcal L_{\bar u}$ for the operator
\cref{eq:linop} on $\Om$ with coefficient $\bar u$. We denote a
subinterval of length $0<h\leq1$ by $[0,h]$ after translation
and use the notation $D_h,\mathcal X_h$ of \cref{sec:iterate}.

\begin{lemma}\label{lem:smoothlocal}
Let $z_i\in V(\Om)$ with $\|z_i\|_{H^1}\leq r$. For $0<\sigma<c h$,
with $c>0$ fixed sufficiently small, there is a strong solution
$Z$ of
\begin{align*}
 \mathcal L_{\bar u}Z+\nabla p=0,\qquad \dv Z=0,\qquad Z(0)=z_i
\end{align*}
with smooth trace $G_\partial$ supported in $[\sigma,7h/8]$ times a
fixed compact subset of $\Gamma_0$. For each integer $l\geq0$,
\begin{align}\label{eq:normaldesired}
 \|G_\partial\|_{C^l}+\|Z\|_{\mathcal X_h(\Om)}
       &\leq D_h r\sigma^{-N_l},\nonumber\\
 \sup_{7h/8\leq t\leq h}\|Z(t)\|_2&\leq D_h r\sqrt\sigma .
\end{align}
The constants are independent of the subinterval, $r$ and $\sigma$.
\end{lemma}

\begin{proof}
\step{Step~1. Choice of the boundary values}
Use the zero extension of $z_i$ in \cref{lem:linearstep}, choosing a box $Q_0\Subset Q$,
and let $Y=y_\sigma|_\Om$. It solves the unforced linearization in $\Om$
and $Y(0)=z_i$. Choose $\chi$ increasing smoothly from zero to one
in $[\sigma,2\sigma]$ and decreasing smoothly back to zero in
$[3h/4,7h/8]$, constant otherwise. Take rescaled fixed cutoffs.
We take $G_\partial$ to be the trace of $\chi Y$. It vanishes
outside a fixed compact subset of $\Gamma_0$ since $y_\sigma=0$
on $\pa G$. It has zero total flux since $\dv Y=0$ in $\Om$. For every fixed $m$,
\begin{align}\label{eq:tracesmooth}
 \|\chi Y|_{\pa\Om}\|_{C^m}
           +\|\chi Y\|_{\mathcal X_h(\Om)}
                  \leq D_h r\sigma^{-N}
\end{align}
for a suitable $N=N(m)$. For the first term apply the smoothing
argument of \cref{eq:adjreg} forward on $G$ with initial gap
$\sigma$ and smooth source $f_\sigma$. The strong estimates for
successive time derivatives now contain in addition the norms of
the differentiated source, bounded by \cref{eq:linearstep}.
The losses are powers of $\sigma^{-1}$ for each fixed $m$.
The second term follows directly by the product rule.

\step{Step~2. The error due to the cutoff}
Let $S(t,s)$ denote the evolution operator on $H(\Om)$ for
$\mathcal L_{\bar u}$ with homogeneous Dirichlet boundary condition. The
solution of the linearized equation with the prescribed trace is
$Z=\chi Y+q$, where
\begin{align*}
 \begin{cases}
 \mathcal L_{\bar u} q+\nabla p=-\chi'Y,\\
 \dv q=0,\qquad q|_{\pa\Om}=0,\qquad q(0)=z_i .
 \end{cases}
\end{align*}
Since $\|\chi'Y\|_{L^2_tL^2_x}\leq D_h r/\sigma$, the Stokes
estimate gives $\|q\|_{\mathcal X_h(\Om)}\leq D_h r/\sigma$.
To estimate $q(t_*)$ for $t_*=7h/8$, put
$Z_{\rm f}(t)=S(t,0)z_i$. Both $Z_{\rm f}$ and $Y$ start at $z_i$ and their
time derivatives are bounded in $L^2_t L^2_x$ by $D_h r$.
Consequently
\begin{align*}
  \sup_{0\leq s\leq 2\sigma}
       \|Z_{\rm f}(s)-\PP_\Om Y(s)\|_2\leq D_h r\sqrt{\sigma}.
\end{align*}
In the variation-of-constants formula, the integral of $\chi'$
over the first transition is one. Since
$S(t_*,s)Z_{\rm f}(s)=Z_{\rm f}(t_*)$, we obtain
\begin{align*}
 q(t_*)&=\int_\sigma^{2\sigma}\chi'(s) S(t_*,s)
                 (Z_{\rm f}(s)-\PP_\Om Y(s))\dd s\\
   &\quad-\int_{3h/4}^{7h/8}\chi'(s)S(t_*,s)\PP_\Om Y(s)\dd s .
\end{align*}
The first integral is bounded by $D_h r\sqrt{\sigma}$ in $L^2$,
since $\int_\sigma^{2\sigma}|\chi'|=1$ and $S(t,s)$ is uniformly
bounded on $H(\Om)$ by the energy inequality. On the support of
the second integral, \cref{eq:linearstep} gives
$\|Y(s)\|_2\leq D_h r\sigma$. Since $\int_{3h/4}^{7h/8}|\chi'|=1$,
the same bound, up to a constant, holds for the second integral.
On $[t_*,h]$ we have $Z=q$ and the source is zero. The energy
estimate therefore gives the second inequality of
\cref{eq:normaldesired}. The first follows from \cref{eq:tracesmooth}
and the estimate for $q$.
\end{proof}

\subsection{Approximation with a smooth boundary control}

We shall use the stability estimate from the proof of
\cref{lem:insert} on $\Om$ with nonhomogeneous boundary values.
Let $W$ be a divergence-free velocity of class \cref{eq:strong}
on $J=[t_1,t_2]$, with $\NN(W,p_W)=E_W\in L^2(J\times\Om)^d$.
If $w_i\in V(\Om)$ and $E_W$ are sufficiently small in their
respective norms, there is a strong solution $u$ of the unforced
equations with the same boundary values as $W$,
$u(t_1)=W(t_1)+w_i$ and
\begin{align}\label{eq:splicing}
 \sup_{t\in J}\|u(t)-W(t)\|_{H^1(\Om)}
 \leq C\bigl(\|w_i\|_{H^1(\Om)}+\|E_W\|_{L^2(J\times\Om)}\bigr).
\end{align}
The constant and threshold can be chosen uniformly for bounded
interval lengths and bounded $\|W\|_{L^2_t H^2_x}$. Indeed the
Stokes estimate for the difference in \cref{lem:insert} has
coefficient $C(1+\|W(t)\|_{H^2}^2)$ and does not differentiate the
boundary values. The difference has homogeneous trace. For two
exact strong solutions $U_1,U_2$ the interpolation
$W=(1-\lambda)U_1+\lambda U_2$, with pressures interpolated by the
same time function, has residual
\begin{align}\label{eq:splice}
 E_W=\lambda' d+\lambda(\lambda-1)(d\cdot\nabla)d,\qquad
                          d=U_2-U_1 .
\end{align}

We shall approximate $\bar u(a)$ with a control which vanishes
near $a$. Only the values of $\bar u$ just before $a$ will be used.

\begin{lemma}\label{lem:entry}
Let $a>0$, $u_*\in H(\Om)$ and $0<s<a$. Let $\bar u$ be a smooth
solution of the unforced Navier--Stokes equations on
$[s,a]\times\overline\Om$ with zero boundary values. For every
$\rho_0>0$ there exist $t_0\in(0,s)$ and a
weak controlled trajectory $u$ of \cref{eq:boundary} on $[0,a]$,
free up to $t_0$ and smooth on $[t_0,a]\times\overline\Om$, such that
\begin{align*}
 u|_{\pa\Om}\in C_c^\infty((t_0,a)\times\Gamma_0)^d,\qquad
 u(a)-\bar u(a)\in V(\Om),\qquad
 \|u(a)-\bar u(a)\|_{H^1}<\rho_0 .
\end{align*}
For $u_*\in V(\Om)$ one can take $u$ strong on $[0,a]$.
\end{lemma}

\begin{proof}
\step{Step~1. Approximation in the extended domain}
First evolve on $\Om$ with zero trace to a regular time $t_0<s$.
Write $U_0$ for this free trajectory, continued smoothly a little
past $t_0$. Extend $U_0(t_0)$ and $\bar u(s)$ by zero to $V(G)$.
By \cref{lem:insert} there is a strong solution $U$ on $G$ from
the first extension at $t_0$, within an arbitrary $\xi>0$ of
the second extension at $s$ in $H^1(G)$. Its force is smooth and
compactly supported in $(t_0,s)\times Q$. Thus $U$ is smooth for
$t>t_0$ and is unforced on $\Om$.

\step{Step~2. The transition to the reference trajectory}
We choose the length of the transition at time $s$ before fixing
the accuracy $\xi$. Let $U_*$ be the free strong solution on $G$
from the zero extension of $\bar u(s)$ at $s$. It exists for a fixed
positive time. By the same difference estimate as in
\cref{lem:insert}, for small $\xi$ we can continue $U$ freely on
a fixed interval $[s,s+l_0]$ with $s+l_0<a$, and
$\|U-U_*\|_{\mathcal X_{[s,s+l_0]}(G)}\leq C\xi$.
For the time derivative bound use the equation and
\cref{eq:xprod}. Interpolate from $U|_\Om$ to $\bar u$ on $[s,s+l]$,
$0<l<l_0$, by a fixed smooth transition rescaled to length $l$,
constant near its endpoints. Use $\bar u$ thereafter up to time $a$.
The $L^2_t H^2_x$ bound of this interpolation on $[s,a]$ is
uniform. By \cref{eq:splice}, the derivative term of its residual
in $L^2_tL^2_x$ is at most
\begin{align*}
 C l^{-1/2}\xi+C\|\pa_t(\bar u-U_*|_\Om)\|_{L^2(s,s+l;L^2(\Om))}
                       +C\xi .
\end{align*}
This follows by writing $d(t)=d(s)+\int_s^t d'$. The quadratic
term tends to zero by \cref{eq:xprod} and absolute continuity of
the integral for the fixed fields $\bar u$ and $U_*$, with an additional
error $O(\xi)$. Choose $l$ small first, then $\xi$ small. By
\cref{eq:splicing} the required threshold at $a$ will be met if
the initial error relative to $U|_\Om$ at $s$ is sufficiently small.

\step{Step~3. The transition from the initial free trajectory}
Now fix $U$. On $[t_0,t_0+l']$ interpolate from $U_0$ to $U|_\Om$
in the same way and continue with $U|_\Om$ up to $s$. This time
$d(t_0)=0$ exactly. The $L^2_tL^2_x$ norm of the derivative term
is at most $C\|\pa_t d\|_{L^2(t_0,t_0+l';L^2)}$, which tends to
zero as $l'\downarrow0$. The quadratic term tends to zero by
\cref{eq:xprod}. The coefficient bound in \cref{eq:splicing} may
be large for this fixed $U$ but is independent of $l'$. We can
therefore make the error at $s$ as small as required in the
preceding paragraph.

Apply \cref{eq:splicing} first on $[t_0,s]$ and then on $[s,a]$,
using the final velocity of the first solution as the initial
velocity of the second. The two traces coincide with that of
$U|_\Om$ near $s$. The trace vanishes near $t_0$ and $a$. Thus the
resulting boundary control belongs to
$C_c^\infty((t_0,a)\times\Gamma_0)^d$. At $a$ we have
$u(a)-\bar u(a)\in V(\Om)$ with norm less than $\rho_0$. The two
strong solutions have the same value at $s$, so together they
are strong on $[t_0,a]$. Near $t_0$ the solution agrees with $U_0$
by uniqueness. Smoothness on $[t_0,a]\times\overline\Om$ follows
as in the proof of \cref{prop:slow}, after subtracting a smooth
divergence-free lifting of the boundary values. For example, one
may multiply $U|_\Om$ by the two time cutoffs which give the
prescribed trace and extend by zero at the endpoints. Finally,
if $u_*\in V(\Om)$ we can take $U_0$ strong up to $t_0$.
\end{proof}

\section{From a vector boundary control to a scalar one}\label{sec:normal}

One might try to obtain \cref{th:boundary} by applying a local
controllability result for the linearized system with a normal
control. There is an obstruction already for the Stokes system
in the unit disk. In polar coordinates let
$\varphi=J_1(\lambda r)e_\theta$, where $J_1$ is the Bessel
function of order one and $\lambda>0$ is a zero of $J_1$. Then
\begin{align*}
 -\Delta\varphi=\lambda^2\varphi,\qquad \dv\varphi=0,\qquad
 \varphi|_{\pa\Om}=0,\qquad \pa_{\nOut}\varphi\cdot\nOut=0 .
\end{align*}
The associated pressure is zero. We may use $\varphi$ as a test
even for a distributional solution in the energy space. Indeed,
after multiplication by a smooth time test, the identity for
compactly supported solenoidal fields extends to $V(\Om)$ by
the density proved after \cref{eq:piola}. Testing with $\varphi$ gives
$(u(t),\varphi)=e^{-\lambda^2t}(u_*,\varphi)$ for every normal
control, since the only boundary term contains
$u\cdot\pa_{\nOut}\varphi$, which vanishes. Thus at any given time
all attainable velocities for this linear system lie in a proper
affine hyperplane, even if we act on the whole boundary.

We shall use the nonlinear term to produce the missing tangential
velocity. Our first aim is to approximate the final velocity of a
smooth trajectory obtained with a vector control. We then estimate
the cost of a local correction in \cref{sec:normalexact}.

\subsection{The mean tangential velocity}

In this section and the next, $S=\pa\Om$. We use the collar
coordinates of \cref{eq:piola} on $\Om$, with $\nIn=-\nOut$.
On a small coordinate patch $\Gamma_1\Subset\Gamma_0$ about $y_0$
we write the direction of the control as $\nIn+\bt$, where $\bt$
is tangent to $S$ and $|\bt(y_0)|<1$. For a normal control take
$\bt=0$. In \cref{rem:direction} take
\begin{align}\label{eq:normalangle}
 \bt(y)=\frac{e}{e\cdot\nIn(y)}-\nIn(y).
\end{align}
Indeed $|\bt(y_0)|^2=|e\cdot\nOut(y_0)|^{-2}-1<1$. We shrink the
patch if necessary and extend $\bt$ smoothly to $S$ by a cutoff.
Only its values on $\Gamma_1$ will enter the control.

Let $I$ be a bounded open time interval. For a smooth complex-valued
function $f$ of zero integral on $S$, let $p_f$ be the solution of
\begin{align*}
 \Delta p_f=0\quad\text{in }\Om,\qquad
 \pa_{\nIn}p_f=f\quad\text{on }S,\qquad
 \int_\Om p_f=0 .
\end{align*}
Set $\mathcal P f=\nabla p_f$ and $\mathcal T f=\nabla^S(p_f|_S)$.
Choose finitely many distinct positive odd integers $j$. For each
of them take $f_j\in C_c^\infty(I\times\Gamma_1;\mathbb C)$ with
zero spatial integral at each time. Set
\begin{align}\label{eq:normalmodes}
 \beta&=\re\sum_j f_j e^{\ii j\theta},\qquad
 a=\re\sum_j (\mathcal P f_j)e^{\ii j\theta},\nonumber\\
 \Theta(z)&=\re\sum_j (\bt f_j-\mathcal T f_j)
                      e^{\ii j\theta-\mu_j z},\qquad
 \mu_j=(1+\ii)\sqrt{j/2}.
\end{align}
Thus $\HH\Theta=0$ and $a|_S+\Theta(0)=(\nIn+\bt)\beta$.
For the family $f=(f_j)_j$ define
\begin{align}\label{eq:normalmean}
 \SSS_{\bt}(f)=\int_0^\infty\av{\beta\Theta(z)}\dd z
       =\tfrac12\re\sum_j
           \frac{\overline{f_j}(\bt f_j-\mathcal T f_j)}{\mu_j}.
\end{align}
The support of $\SSS_{\bt}(f)$ is contained in the union of the
supports of the $f_j$, although $\mathcal T f_j$ need not vanish
elsewhere. We shall see in \cref{eq:normalcells} why this integral
gives the tangential velocity to be cancelled at the wall.

In \cref{lem:synthesis} it sufficed to approximate surface gradients.
Here we must approximate arbitrary tangent fields on the patch and
estimate the amplitudes in terms of the required accuracy.

\begin{lemma}\label{lem:normalsynthesis}
After shrinking $\Gamma_1$ we can fix $d$ distinct positive odd frequencies
such that, for every smooth tangent field $g_{\ta}$ compactly supported
in $I\times\Gamma_1$ and every $K\geq1$, there are amplitudes as in
\cref{eq:normalmodes} satisfying, for each integer $l\geq0$,
\begin{align}\label{eq:normalK}
 \|\SSS_{\bt}(f)-g_{\ta}\|_{C^l}\leq C_l K^{-1},\qquad
 \max_j\|f_j\|_{C^l}\leq C_l K^l .
\end{align}
The norms include slow time derivatives. The amplitudes can be
supported in any fixed larger compact cylinder in $I\times\Gamma_1$
containing $\supp g_{\ta}$ in its interior. For fixed spatial cutoffs the
constants are bounded by polynomials in $1+\|g_{\ta}\|_{C^{N_l}}$ and
the $C^{N_l}$ norms of the time cutoffs, for some finite $N_l$.
These bounds are uniform as the time interval shrinks, once the
norms of the cutoffs have been taken into account.
\end{lemma}

\begin{proof}
\step{Step~1. A travelling wave along the wall}
Take a smooth real phase $\phi$ with $\rho=|\nabla^S\phi|>0$
on the chart and put $v=\nabla^S\phi/\rho$. For a real amplitude
$A$ compactly supported there use
\begin{align*}
 F=A e^{\ii K\phi}-\zeta\int_S A e^{\ii K\phi}\dd S ,
\end{align*}
where $\zeta$ is a smooth function of integral one supported in
the interior of the prescribed spatial set. The second term and
its slow time derivatives are $O(K^{-M})$
for every $M$, by integration by parts along $\nabla^S\phi/\rho^2$.
We claim
\begin{align}\label{eq:normalsymbol}
       \overline F\,\mathcal T F=-\ii A^2 v+O_{C^l}(K^{-1}).
\end{align}
It is important here to estimate the product. Differentiating
the two factors separately would introduce positive powers of $K$.

Here are details of the Neumann calculation. Use $r$ for inward
distance, $\xi=Kr$ and a fixed collar cutoff equal to one near zero.
Before multiplication by the cutoff, take the approximate potential
\begin{align*}
 e^{\ii K\phi}\sum_{s=0}^{M}K^{-1-s}p_s(y,\xi),\qquad
             p_0=-A\rho^{-1}e^{-\rho\xi}.
\end{align*}
Dependence on time is a parameter. The inward derivative at the wall
is $A e^{\ii K\phi}$ if $\pa_\xi p_s(y,0)=0$ for $s\geq1$.
In \cref{eq:lap} expand the smooth coefficients in $r=\xi/K$.
After removal of the phase, the coefficient of $K^{1-s}$ is
\begin{align*}
       (\pa_\xi^2-\rho^2)p_s+F_s(p_0,\ldots,p_{s-1}),
               \qquad F_0=0 .
\end{align*}
Indeed the two leading terms come from two normal derivatives
and two tangential derivatives on the phase at $r=0$.
Each $F_s$ is a polynomial in $\xi$ times $e^{-\rho\xi}$, with
smooth coefficients supported in the chart. Solve for $p_s$ to
make this coefficient zero. On polynomials the equation after
factoring out $e^{-\rho\xi}$ uses $\pa_\xi^2-2\rho\pa_\xi$,
which is onto by descending powers, and the free constant gives
the Neumann condition. Thus all profiles have the same form.

Taylor's formula gives an $H^q(\Om)$ bound $C_{M,q}K^{q-M}$
for the Laplacian of the cutoff potential. In fact after the
cancellations the pointwise remainder is at most
$C K^{-M}(1+\xi)^N e^{-c\xi}$, each spatial derivative costs
at most $K$, and derivatives of the cutoff give arbitrarily
small powers of $K^{-1}$. The same estimates hold after any fixed
number of time derivatives, with finitely many more derivatives of
$A$. Neumann regularity modulo constants, including the small flux
correction in $F$, and Sobolev embedding now bound the error in
the boundary gradient in $C^l$ by $C_l K^{-l-1}$, by choosing $q$
and then $M$ sufficiently large. The tangential gradient of the
approximate potential on $S$ is
$e^{\ii K\phi}(-\ii A v+O_{C^l}(K^{-1}))$. Multiplication by $\overline F$
gives \cref{eq:normalsymbol}. All these estimates use only linear
operations on $A$ before the product.

\step{Step~2. Choice of directions and amplitudes}
For $f_j=F$ the leading contribution to \cref{eq:normalmean} is,
by \cref{eq:normalsymbol},
\begin{align*}
 \tfrac12 A^2\re\biggl(\frac{\bt+\ii v}{\mu_j}\biggr)
              =\frac{A^2}{2\sqrt{2j}}\,(\bt+v).
\end{align*}
In particular changing the sign of the phase reverses the term in $v$.
Choose $d$ unit vectors in $T_{y_0}S$ whose simplex contains
$-\bt(y_0)$ in its interior. For a curve take the two unit directions.
In a tangent plane take an equilateral triangle centered at zero
with one vertex on the ray through $-\bt(y_0)$ if $\bt(y_0)\ne0$.
Choose phases linear in the local coordinates whose normalized
gradients $v_j$ at $y_0$ are these vectors. By shrinking the chart, the map
$L_y c=\sum\limits_j c_j(\bt(y)+v_j(y))$ has a smooth right inverse
$R_y$ and a smooth kernel vector $c^0(y)$ with uniformly positive
components. Indeed the matrix with columns $(\bt+v_j,1)$ is
invertible. Applying its inverse to $(w,0)$ and $(0,1)$ gives
$R_y w$ and $c^0(y)$, respectively. At $y_0$ the entries of $c^0$
are the barycentric coordinates of $-\bt(y_0)$ in the chosen simplex.

Take a smooth cutoff $\chi$ equal to one on $\supp g_{\ta}$ and supported
in the prescribed cylinder. With
$M_0=C(1+\|g_{\ta}\|_\infty)$ sufficiently large, use the amplitudes
\begin{align*}
       A_j=\chi\sqrt{2\sqrt{2j}\,\bigl(M_0c_j^0+(R_y g_{\ta})_j\bigr)} .
\end{align*}
The expressions inside the square roots are bounded below by one.
The leading contributions sum to $\chi^2 g_{\ta}=g_{\ta}$.
For each $j$ use $A_j$ and the corresponding phase in the formula
for $F$. The corrections of the integrals are of arbitrarily high
order in $K^{-1}$. Since the radicands are bounded below by one,
differentiating the amplitudes gives polynomial bounds in the
indicated norms. The Neumann calculation is pointwise in the slow
time. This proves \cref{eq:normalK} with the stated uniformity.
\end{proof}

\subsection{A solenoidal approximation with the prescribed direction}

Let us see how \cref{eq:normalmean} arises in the Navier--Stokes
equations. We use the liftings $\LL_\delta F,B_F$ defined in
\cref{eq:lift,eq:harm}, now on $\Om$, and the half-line problem
\cref{eq:cell}. In the collar
$z=r/\delta$ and $\theta=t/\delta^2$. All derivatives in slow time
below are taken before evaluation of the phase.

Let $U$ be a solenoidal strong velocity, smooth on a neighborhood
of the times of the oscillations, whose trace is
\begin{align}\label{eq:normalslow}
            U|_S=(\nIn+\bt)q+\SSS_{\bt}(f).
\end{align}
Here $q=U|_S\cdot\nIn$ has zero integral on $S$ at each time.
For control to a free trajectory it will be supported in $\Gamma_1$.
When $\bt=0$ we also allow $q$ supported on the whole control
region $\Gamma$. In the global argument $U$ solves
the Navier--Stokes equations. For the small correction it will include
a solution of a linearized equation. We estimate the change in the
residual in both cases.

In \cref{eq:normalmodes} the amplitude in the physical velocity
will be $\delta^{-1/2}$. At this scale the normal transport
$\delta^{-1/2}\beta$ times the leading normal derivative
$\delta^{-3/2}\pa_z\Theta$ has the same order as the heat operator
on a layer of amplitude one. Define two decaying tangent profiles
$V_0,W$ by
\begin{align}\label{eq:normalcells}
 \HH V_0&=-\beta\pa_z\Theta,& V_0(0)&=-\SSS_{\bt}(f),\nonumber\\
 \HH W&=-(q\operatorname{Id}_{TS}-K_0)\pa_z\Theta
                -\beta\pa_z V_0,& W(0)&=-[B_\Theta]_\ta|_S .
\end{align}
Here $K_0=2\pa_r P(0)+\pa_r(\log J)(0)\operatorname{Id}_{TS}$
as in \cref{eq:cell0}, now with the geometry of $\pa\Om$. The first compatibility condition in
\cref{eq:cellcond} follows by integration by parts,
\begin{align*}
          \int_0^\infty z\av{\beta\pa_z\Theta}\dd z=-\SSS_{\bt}(f).
\end{align*}
The frequencies of $V_0$ are even, including zero. Both the source
and the boundary value for $W$ have only odd frequencies. This
proves the second compatibility condition.

We use the Leray projection $\PP_\Om$ of \cref{sec:switch} and
the notation $\BB$, $\pa_\theta^{-1}$ of \cref{sec:approx}. Define
\begin{align*}
 c_1=-\pa_\theta^{-1}\PP_\Om\BB(a,U),\qquad
 c_2=-\pa_\theta^{-1}\PP_\Om\BB(B_\Theta,U).
\end{align*}
Both fields are tangent at $S$. The second primitive cancels the projected part of
$\delta^{1/2}\BB(B_\Theta,U)$, which is linear in the oscillating
amplitudes. This cancellation is needed in \cref{sec:normalexact}.
Set
\begin{align}\label{eq:normalansatz}
 Z&=\delta^{-1/2}a+\delta^{1/2}B_\Theta+\delta B_{V_0}
                           +\delta^{3/2}B_W,\nonumber\\
 Y&=U+Z+\delta^{3/2}c_1+\delta^{5/2}c_2,\nonumber\\
 L&=\delta^{-1/2}\LL_\delta\Theta+\LL_\delta V_0
                     +\delta^{1/2}\LL_\delta W+\LL_\delta F_*,\qquad
 u^a=Y+L ,
\end{align}
where, for a fixed smooth compactly supported $\gamma$ on $[0,\infty)$
with $\gamma(0)=1$ and integral zero, we take
\begin{align*}
 F_*=-\gamma(z)\bigl[\delta B_{V_0}+
                \delta^{3/2}(B_W+c_1)+\delta^{5/2}c_2\bigr]_\ta|_S .
\end{align*}
Every summand is solenoidal after lifting. By
\cref{eq:lifttrace,eq:harm} the three harmonic corrections cancel
the three normal traces from the layers, and $Q_{F_*}(0)=0$.
In the tangential trace the terms of orders $\delta^{-1/2},1$
give $\bt(\delta^{-1/2}\beta+q)$ by
\cref{eq:normalmodes,eq:normalslow,eq:normalcells}.
The terms of order $\delta^{1/2}$ cancel by the choice of $W(0)$,
and $F_*$ removes the remaining tangential terms. Consequently
\begin{align}\label{eq:normaltrace}
             u^a|_S=(\nIn+\bt)(q+\delta^{-1/2}\beta).
\end{align}
This identity holds on the entire wall before taking any limit.

\subsection{The linear and nonlinear parts of the remainder}

To separate the terms linear in the amplitudes, replace each $f_j$
by $\lambda f_j$ with $\lambda\in\R$, keeping $U$ and its normal
trace $q$ fixed. In \cref{eq:normalcells}, $V_0$ is quadratic in
$\lambda$ and $W$ is the sum of a linear term and a cubic term.
We use this substitution only to collect powers in the equation.
The trace condition \cref{eq:normalslow} is imposed at $\lambda=1$.

\begin{lemma}\label{lem:normalres}
For a given pressure $p_U$ there is a pressure $p^a$ such that
\begin{align}\label{eq:normalres}
 \NN(u^a,p^a)-\NN(U,p_U)=R_1+R_2 ,
\end{align}
where $R_1$ is linear in the real and imaginary parts of the $f_j$
and $R_2$ contains terms of degree at least two. Both vanish outside
the time support of the amplitudes. In these formulas we first use
$D_\delta$ for the time derivative and then set $\theta=t/\delta^2$.
Suppose the frequencies are fixed. For every integer $k\geq0$ there is a finite $N=N(k)$
such that, if $\max_j\|f_j\|_{C^N}\leq B\leq1$ and
$\|U\|_{C^N}\leq M$ on the interval of oscillation, then uniformly
in $\theta$ and $0<\delta\leq\delta_0$,
\begin{align}\label{eq:normalpoint}
 |R_1|&\leq C B\bigl(\delta^{3/2}+\delta^{-1/2}e^{-c r/\delta}\bigr),
       & |R_2|&\leq C B^2\bigl(\delta+\delta^{-1}e^{-c r/\delta}\bigr),\\
 |u^a-U|+r|\nabla(u^a-U)|&\leq C B\delta^{-1/2},
       & r^2|\nabla L|&\leq C B\sqrt\delta .\label{eq:normalbig}
\end{align}
Here $r=\dist(x,S)$. The constants depend only on $k,M$,
the domain, the frequencies and the fixed geometric data and cutoffs.
The bound on $R_1$ also holds for its first $k$ slow time
derivatives. As a function of $\theta$, $R_1$ is a trigonometric
polynomial with only odd frequencies. For arbitrary
fixed smooth amplitudes the same bounds hold with $B=1$ and
constants depending also on the amplitudes.
\end{lemma}

\begin{proof}
\step{Step~1. Outer terms}
Write $Z=\nabla\varphi$ with $\Delta\varphi=0$ on $\Om$.
Add $-D_\delta\varphi-|Z|^2/2$ to $p_U$.
This cancels the entire equation of $Z$ alone.
Subtract also the scalar whose gradient is
\begin{align*}
 (1-\PP_\Om)\bigl(\delta^{-1/2}\BB(a,U)
                     +\delta^{1/2}\BB(B_\Theta,U)\bigr).
\end{align*}
The complementary projected terms cancel with the fast derivatives
of $\delta^{3/2}c_1+\delta^{5/2}c_2$. The remaining terms linear
in $f$ have size $O(B\delta^{3/2})$. They come from the linear
part of $B_W$ interacting with $U$ and the slow operators on the
two primitives. Among higher powers the largest terms are
$\delta\BB(B_{V_0},U)$ and $\delta\BB(a,c_1)$, of size $O(B^2\delta)$.

\step{Step~2. Layers}
Use \cref{eq:extra} with $\Pi=0$. In Cartesian components, with the
slow normal derivatives holding $z$ fixed, \cref{eq:lap} gives
\begin{align*}
 D_\delta-\Delta=\delta^{-2}\HH
  -\delta^{-1}(2\pa_r+\pa_r\log J)\pa_z
         +\pa_t-\pa_r^2-(\pa_r\log J)\pa_r-\Delta_{S_r}.
\end{align*}
The fast normal transport is $((Y+L)\cdot\nIn)\delta^{-1}\pa_z L$.
At $r=\delta z$ its first factor is
\begin{align*}
       \delta^{-1/2}\beta+q+O\bigl((B\sqrt\delta+\delta)(1+z)\bigr).
\end{align*}
Indeed the variation of the large outer field in the collar costs
$O(B\sqrt\delta\,z)$, and the normal component of the leading layer
is $\sqrt\delta J^{-1}Q_\Theta$. For the second factor, write
\begin{align*}
 \delta^{-1}\pa_z L
 =\delta^{-3/2}\pa_z\Theta+\delta^{-1}\pa_z V_0+T_\delta .
\end{align*}
Since $P(\delta z)-P(0)=O(\delta z)$, the linear part of $T_\delta$
is bounded by $CB\delta^{-1/2}e^{-cz}$ and the terms of higher
degree by $CB^2\delta^{-1/2}e^{-cz}$. These bounds include the
normal components in \cref{eq:lift}. Up to terms bounded by
$C\delta^{-1}e^{-c z}$, the layer residual is
\begin{align*}
 &\delta^{-5/2}\HH\Theta+
  \delta^{-2}(\HH V_0+\beta\pa_z\Theta)\\
 &\quad+\delta^{-3/2}\bigl(\HH W-K_0\pa_z\Theta+
              q\pa_z\Theta+\beta\pa_z V_0\bigr).
\end{align*}
At order $\delta^{-3/2}$ we have used
$z\pa_rP(0)\HH\Theta=0$ and $\HH Q_\Theta=0$ for the variation of
the tangential lifting and its normal component, respectively.
All the displayed coefficients vanish by \cref{eq:normalcells}.

For the finer linear bound, the heat terms on $\Theta$ left
after the curvature term use only slow derivatives or a coefficient
difference $O(\delta z)$ in that term. Terms with one fast normal derivative
on $\delta^{1/2}\LL_\delta W$ and the normal heat term
from this lift are $O(B\delta^{-1/2}e^{-c z})$ at linear order.
The linear part of $F_*$ starts at $\delta^{3/2}$.
In transport, the variation of $U\cdot\nIn$ from $q$ is $O(\delta z)$,
and the remaining linear products use slow derivatives or act on
the smaller layers. These terms obey the same bound. For degree
at least two, the products involving only slow spatial derivatives
are bounded by $C B^2\delta^{-1}e^{-c z}$. In the fast transport
the products $\delta^{-1}q\pa_z V_0$ and
$\delta^{-1/2}\beta T_\delta$ satisfy this bound as well.
The amplitude-dependent remainder in the normal velocity is
$O(B\sqrt\delta(1+z))$ and multiplies at worst
$C B\delta^{-3/2}e^{-c z}$. In the heat terms the variation
of $P$ in $\delta^{-2}P\HH V_0$, the normal part of $\LL_\delta V_0$
and the quadratic part of $F_*$ also cost at most
$CB^2\delta^{-1}e^{-cz}$. Polynomial factors are absorbed
by decreasing $c$, and \cref{eq:trunc} preserves the estimates.

For any fixed $k$, the formulas for \cref{eq:cell} use only finitely
many angular modes. The decaying profiles and all the derivatives
used above, including $k$ further slow time derivatives, are therefore
bounded with one common exponential weight. By elliptic regularity,
the Neumann problems and the Helmholtz
projection require only finitely many additional derivatives.
This gives the claimed choice of $N$. Each linear term contains
exactly one mode of the original family or its conjugate. Its
frequency remains odd under slow differentiation.
Finally the largest layer derivative is bounded by
$C B\delta^{-3/2}e^{-c z}$, which gives \cref{eq:normalbig}.
\end{proof}

Since $\|r e^{-c r/\delta}\|_2\leq C\delta^{3/2}$, Hardy's inequality
and \cref{eq:normalpoint} give at each time
\begin{align}\label{eq:normalnorm}
 \|R_1\|_2&\leq C B,& \|R_1\|_{H^{-1}}&\leq C B\delta,\nonumber\\
 \|R_2\|_2&\leq C B^2\delta^{-1/2},&
 \|R_2\|_{H^{-1}}&\leq C B^2\sqrt\delta .
\end{align}
In particular, the linear terms have size $O(B\delta)$ in
$H^{-1}$. We shall use this gain twice, first to bound the
energy of the correction and then to estimate its interaction
with the oscillating velocity.

\subsection{Replacing a smooth vector control on a fixed interval}

We show that the endpoint of a smooth controlled motion can be
approximated in $H^1$ using the single direction $\nIn+\bt$. The normal
component of the slow trace will be unchanged.

\begin{proposition}\label{prop:normaltransfer}
Let $U_*$ be a smooth unforced solution on $[s_0,s_1]\times\overline\Om$
with trace $G_\partial$ supported spatially in $\Gamma_1$. Assume
$G_\partial-(\nIn+\bt)(G_\partial\cdot\nIn)$ is compactly supported in $(s_0,s_1)\times\Gamma_1$.
For every $\eta>0$ there is a strong unforced solution $u$ from
$U_*(s_0)$ with smooth trace parallel to $\nIn+\bt$, supported spatially
in $\Gamma_1$, agreeing with $G_\partial$ near the two time endpoints, and
\begin{align*}
     u(s_1)-U_*(s_1)\in V(\Om),\qquad
     \|u(s_1)-U_*(s_1)\|_{H^1}<\eta .
\end{align*}
\end{proposition}

\begin{proof}
\step{Step~1. Choice of the slow motion}
Write $q=G_\partial\cdot\nIn$ and $g_{\ta}=G_\partial-(\nIn+\bt)q$. Choose $f$ by
\cref{lem:normalsynthesis} with $K$ so large that
$\SSS_{\bt}(f)-g_{\ta}$ is sufficiently small in $C^3$.
Add the lifting $E(\SSS_{\bt}(f)-g_{\ta})$ of \cref{eq:piola} to $U_*$.
This changes the trace to \cref{eq:normalslow} and leaves a residual
small in $L^2_t L^2_x$. By \cref{eq:splicing} a homogeneous
Dirichlet correction gives an exact solution $U$ from the same
initial data with $\|U(s_1)-U_*(s_1)\|_{H^1}<\eta/2$.
It is smooth by the regularity argument in \cref{prop:slow},
since it agrees with $U_*$ near $s_0$. We now fix $K$, the amplitudes
and $U$. The constants below may depend on these choices.

\step{Step~2. Energy estimate}
Take \cref{eq:normalansatz} with this $U$. Since $\NN(U,p_U)=0$,
\cref{eq:normalres} gives the remainder $R_1+R_2$. For $w=u-u^a$
solve \cref{eq:error} with this remainder, zero initial data and
homogeneous Dirichlet conditions. Use Stokes Galerkin approximations
on $\Om$. Although $u^a\cdot\nIn$ can be large, the integral of
$(u^a\cdot\nabla)w\cdot w$ is zero since $w$ vanishes on $S$.
By \cref{eq:normalbig}, stretching by $L$ costs at most
$C\sqrt\delta\|\nabla w\|_2^2$ by Hardy's inequality. The remaining
large strain comes from $\delta^{-1/2}a$.

We give the changes of scale in the argument of \cref{sec:stability}.
Use the projection $S_{\sqrt\delta}$ of \cref{eq:cut} on $\Om$,
with eigenvalue cutoff $\delta^{-1}$. Take the Galerkin dimension
large enough to contain these modes. Write $v=S_{\sqrt\delta}w$
and $M=\pa_\theta^{-1}(Da+(Da)^T)/2$. Our energy is now
\begin{align*}
        \mathcal E=\tfrac12\|w\|_2^2+\delta^{3/2}(M v,v).
\end{align*}
It is uniformly equivalent to $\|w\|_2^2$ for small $\delta$.
The fast derivative cancels the strain on $v$. The difference
costs at most $C\|\nabla w\|_2\|w\|_2$, since
$\|w-v\|_2\leq\sqrt\delta\|\nabla w\|_2$.
The part with $w_t$ tests the equation against
$h=2\delta^{3/2} S_{\sqrt\delta}(Mv)$, with
\begin{align*}
 \|h\|_2\leq C\delta^{3/2}\|w\|_2,\qquad
                  \|\nabla h\|_2\leq C\delta\|w\|_2 .
\end{align*}
Both mixed products in the equation are bounded in $L^2$ by
$C\delta^{-1/2}\|\nabla w\|_2$ by \cref{eq:normalbig} and Hardy's
inequality. The diffusion and residual against $h$ use its gradient.
For the quadratic term we obtain
\begin{align*}
 \|w\|_4^2\|\nabla h\|_2
   \leq C\delta\|w\|_2^{3/2}\|\nabla w\|_2^{3/2}
   \leq \tfrac18\|\nabla w\|_2^2+C\delta^4\|w\|_2^6.
\end{align*}
The slow derivative of $M$ contributes at most
$C\delta^{3/2}\|w\|_2^2$. With \cref{eq:normalnorm} this gives
\begin{align*}
 \mathcal E'+\tfrac12\|\nabla w\|_2^2
            \leq C(\mathcal E+\mathcal E^3+\delta).
\end{align*}
Gronwall up to the first time $\mathcal E=1$ excludes such a time
for small $\delta$ and yields
\begin{align}\label{eq:normalenergy}
       \sup_t\|w(t)\|_2^2+\int_{s_0}^{s_1}\|\nabla w\|_2^2\dd t
                               \leq C\delta .
\end{align}

\step{Step~3. The strong estimate}
The Stokes test with $Y_1=\|\nabla w\|_2^2$ gives
\begin{align*}
 Y_1'+c\|\AAst w\|_2^2
 \leq C_1\bigl(\delta^{-1}Y_1+Y_1^3+\delta^{-1}\bigr)
\end{align*}
by \cref{eq:self,eq:normalnorm}. If $t$ is the first time at which $Y_1=M_1$,
\cref{eq:normalenergy} gives $s\in[t-\delta,t]$ with $Y_1(s)\leq C_2$
when $t-s_0\geq\delta$. Otherwise take $s=s_0$. Integrating from
$s$ to $t$ gives $M_1\leq (C_2+C_1)\exp(C_1+C_1 M_1^2\delta)$. Choose $M_1$ larger
than twice $(C_2+C_1+1)\exp(C_1+1)$, then decrease $\delta$ to obtain a contradiction.
This gives a uniform $H^1$ bound. For each fixed $\delta$ the
dissipation and time derivative bounds give a strong solution as in
\cref{sec:stability}. On a fixed final interval $u^a=U$ and the
residual vanishes. Averaging there using \cref{eq:normalenergy}
and integrating $Y_1'\leq C(Y_1+Y_1^3)$ gives
$\|w(s_1)\|_{H^1}\leq C\sqrt\delta$. Together with
\cref{eq:normaltrace} this proves the assertion.
\end{proof}

\section{Exact controllability by a normal boundary control}\label{sec:normalexact}

The approximation in \cref{prop:normaltransfer} gives no bound on the control
as the tolerance tends to zero. To obtain exact agreement we must
estimate the control and the final error simultaneously. We shall
use \cref{lem:smoothlocal} and the cancellation of the mean of $R_1$
in \cref{lem:normalres}.

\subsection{A local estimate along the reference trajectory}

Let $\bar u$ be a solution of the unforced Navier--Stokes equations
in $\Om$, smooth up to the boundary on a fixed closed time interval.
We assume that $\bar u|_S=0$. When $\bt=0$ we also allow a normal
trace vanishing off $\Gamma$. On a subinterval
of length $0<h\leq1$ we move the time origin to its left endpoint.
We use $\mathcal X_h$ on $\Om$ and $D_h$ as in \cref{sec:iterate}.
Here $r$ bounds the initial error.

\begin{proposition}\label{prop:normalstep}
For each integer $m\geq0$ there exist $p_m\in(0,1]$ and $C_m\geq1$,
independent of the subinterval, with the following property.
Let $0<r<1$ and $z_i\in V(\Om)$ satisfy $\|z_i\|_{H^1}\leq r$
and $\exp(C_m h^{-4})r^{1/8}\leq1$. There is a strong solution $u$
of the unforced equations on $\Om$ with $u(0)=\bar u(0)+z_i$ and
$(u-\bar u)|_S=(\nIn+\bt)v$ such that
\begin{align}\label{eq:normalgain}
 \|v\|_{C^m}+\|u-\bar u\|_{\mathcal X_h}
       &\leq \exp(C_m h^{-4}) r^{1/8},\nonumber\\
 \|u(h)-\bar u(h)\|_{H^1}&\leq \exp(C_m h^{-4})r^{1+p_m}.
\end{align}
Here $v\in C_c^\infty((0,h)\times\Gamma_1)$ has zero spatial
integral at each time. Its spatial support is contained in a fixed
compact subset of $\Gamma_1$, independent of $m,h,r$ and $z_i$.
\end{proposition}

\begin{proof}
\step{Step~1. Choice of the slow velocity}
Apply \cref{lem:smoothlocal} on a smaller patch compactly contained
in $\Gamma_1$, with $0<\sigma<c h$. Denote the solution and trace
in \cref{eq:normaldesired} by $Z_0$ and $G_\partial$, respectively.
Put $q_\partial=G_\partial\cdot\nIn$. Apply
\cref{lem:normalsynthesis} to $(G_\partial-(\nIn+\bt)q_\partial)/r$
with time cutoffs supported in $[\sigma/2,29h/32]$, then multiply
all amplitudes by $\sqrt r$. Choose $K=D_h\sigma^{-N_0}$ with
the constant in $D_h$ and $N_0$ large enough for the $C^3$ estimate
in \cref{eq:normalK}. Since $\SSS_{\bt}$ is quadratic, we obtain
\begin{align}\label{eq:normaltraceerr}
 \|(\nIn+\bt)q_\partial+\SSS_{\bt}(f)-G_\partial\|_{C^3}&\leq r\sigma,
   &\max_j\|f_j\|_{C^l}&\leq D_h \sqrt r\,\sigma^{-N_l'} .
\end{align}
Indeed the norms of the normalized input and the rescaled cutoffs
in that lemma are bounded by $D_h$ times powers of $\sigma^{-1}$.
The choice for $C^3$ is made once, before estimating higher norms.

Let $Z_1$ solve the linearization about $\bar u$ from $z_i$ with
trace $(\nIn+\bt)q_\partial+\SSS_{\bt}(f)$. Lifting the tangential trace
difference by $E$ and using the linear Stokes estimate gives
$\|Z_1-Z_0\|_{\mathcal X_h}\leq Cr\sigma$. On
$[\sigma/2,h]$ every fixed $C^l$ norm of $Z_1$ is bounded by
$D_h r\sigma^{-N_l''}$. To see this, subtract a smooth lifting of
the trace, obtained from $\mathcal P q_\partial$ and the lifting $E$ of the remaining
tangential field. Apply the forward smoothing argument of
\cref{eq:adjreg,eq:tracesmooth} across the initial gap $\sigma/2$
with the differentiated source from this lifting. The required
bounds follow from \cref{eq:normaldesired,eq:normaltraceerr},
the definition of $\SSS_{\bt}$ and elliptic regularity.
No compatibility of higher initial derivatives of $z_i$ is used.

\step{Step~2. Size of the exact correction}
Take $U=\bar u+Z_1$ and add the two pressures. We have
\cref{eq:normalslow} with $q=\bar u|_S\cdot\nIn+q_\partial$,
since the trace of $\bar u$ vanishes if $\bt\ne0$. In particular
the coefficient $q$ in \cref{eq:normalcells} includes the normal
velocity of the reference trajectory. The residual of $U$ is
$F=(Z_1\cdot\nabla)Z_1$. Fix a positive integer $k$, to be used for
time integrations by parts. With
\begin{align}\label{eq:normalB}
                  B=D_h\sqrt r\,\sigma^{-N}
\end{align}
and sufficiently large $C,N$ depending on $m,k$, we can bound
all required norms of $f_j$ by $B$, and those of $q_\partial,Z_1$
by $B^2$.
For $Z_1$ the latter bound refers to $\mathcal X_h$ on the whole
interval and to smooth norms only on $[\sigma/2,h]$.
Thus $\|F\|_{L^2_t L^2_x}\leq C B^4$ by \cref{eq:xprod}.
Assume for the moment that $\delta\leq\delta_0$ and
$B\delta^{-5/2}$ is sufficiently small. With $z^a=u^a-\bar u$ and
$v=q_\partial+\delta^{-1/2}\beta$ evaluated at $\theta=t/\delta^2$,
\cref{eq:normalansatz,eq:normaltrace} give
$z^a|_S=(\nIn+\bt)v$. The integral of $q_\partial$ vanishes by
$\dv Z_0=0$, and that of $\beta$ vanishes by \cref{eq:normalmodes}.
Thus $v$ has zero integral. Each time derivative introduces at most
a factor $\delta^{-2}$, as do two normal derivatives in the layers.
Using also \cref{eq:normalbig} and the strong bound on $Z_1$, we obtain
\begin{align}\label{eq:normalsize}
 \delta^{2m+1/2}\|v\|_{C^m}
 +\delta^{5/2}\|z^a\|_{\mathcal X_h}
 +\sqrt\delta\,\|z^a\|_{L^2_t L^\infty_x}\leq C B .
\end{align}
By \cref{eq:normalnorm} the $L^2_tL^2_x$ norm of $F+R_1+R_2$
is at most $C(B^4+B+B^2\delta^{-1/2})\leq C B$.

We seek $u=u^a+w$ with $w$ solenoidal, $w(0)=0$ and $w|_S=0$.
The equation for $w$ is
\begin{align}\label{eq:normalw}
 \mathcal L_{\bar u} w+\nabla\pi
  =-F-R_1-R_2-\dv(z^a\otimes w+w\otimes z^a+w\otimes w).
\end{align}
Let $\mathcal C_h(w)$ solve the linear equation with the right-hand
side of \cref{eq:normalw} evaluated at $w$ and with zero initial
and boundary values. By the Stokes estimate used in
\cref{lem:linearstep}, $\|\mathcal C_h(0)\|_{\mathcal X_h}\leq C B$.
On the ball of radius $2CB$ in the solenoidal subspace of
$\mathcal X_h$ with zero initial and boundary values,
\cref{eq:xprod} gives
\begin{align*}
 \|\mathcal C_h(w)-\mathcal C_h(\widetilde w)\|_{\mathcal X_h}
 \leq C_1\bigl(\|z^a\|_{\mathcal X_h}+2CB\bigr)
                      \|w-\widetilde w\|_{\mathcal X_h}.
\end{align*}
These constants are uniform on the fixed smooth interval.
By \cref{eq:normalsize}, decreasing the upper bound on
$B\delta^{-5/2}$ makes the Lipschitz constant at most $1/2$.
Thus $\mathcal C_h$ maps this ball into itself and has a unique
fixed point there.

We also need a smaller bound in the energy norm. We claim that
\begin{align}\label{eq:normalwenergy}
 \|w\|_{L^\infty_t L^2_x}+\|\nabla w\|_{L^2_t L^2_x}
          \leq C(B\delta+B^2\sqrt\delta+B^4)\leq C B\delta .
\end{align}
Indeed, transport by $\bar u+z^a$ and by $w$ gives zero in the energy
identity since $w|_S=0$. Integration by parts gives
\begin{align*}
 |((w\cdot\nabla)z^a,w)|\leq\|z^a\|_\infty\|w\|_2\|\nabla w\|_2 .
\end{align*}
The time integral of $\|z^a\|_\infty^2$ is bounded by
$CB^2/\delta$ by \cref{eq:normalsize}. Thus the exponential in
Gronwall's inequality is uniformly bounded since $B\delta^{-5/2}$
is small. With \cref{eq:normalnorm} this gives \cref{eq:normalwenergy}.

\step{Step~3. Testing at a later time}
Set $t_*=15h/16$. Take the homogeneous adjoint to $\mathcal L_{\bar u}$ on
$\Om$ with Dirichlet data zero and terminal value
$\psi\in H(\Om)$ at $t_*$, $\|\psi\|_2=1$. Denote the solution
by $\Psi$. Estimate \cref{eq:adjreg} holds on $\Om$ and gives
bounds by $D_h$ for every fixed derivative on $[0,29h/32]$.
In the pairing of \cref{eq:normalw} with $\Psi$, the linear
oscillating term satisfies
\begin{align*}
       \Bigl|\int_0^{t_*}(R_1,\Psi)\dd t\Bigr|
                          \leq D_h B\delta^{2k}.
\end{align*}
To verify this, write $R_1$ as its finite sum of nonzero modes.
The coefficients have $L^2_x$ norms at most $CB$ through $k$
slow time derivatives by \cref{lem:normalres}. Integrate each
exponential by parts $k$ times. There are no endpoint terms
because the amplitudes vanish near zero and before $t_*$.
This step is essential since the linear error in
\cref{eq:normalwenergy} can exceed the original discrepancy.

By \cref{eq:normalnorm} and the adjoint energy estimate,
the contribution of $F$ and $R_2$ is at most $C(B^4+B^2\sqrt\delta)$.
The three tensors in \cref{eq:normalw} have total $L^2_t L^2_x$
norm at most
\begin{align*}
 (2\|z^a\|_{L^2_t L^\infty_x}+\|w\|_{L^2_t L^\infty_x})
       \|w\|_{L^\infty_t L^2_x}\leq C B^2\sqrt\delta
\end{align*}
by \cref{eq:normalsize,eq:normalwenergy} and the strong bound for $w$.
They are paired with $D\Psi$ in $L^2$. Taking the supremum over
$\psi$ bounds $\|w(t_*)\|_2$. Since $z^a=Z_1$ after $29h/32$,
\cref{eq:normaldesired} and the estimate for $Z_1-Z_0$ give
\begin{align*}
 \|u(t_*)-\bar u(t_*)\|_2
       \leq D_h\bigl(r\sqrt\sigma+B\delta^{2k}+B^2\sqrt\delta\bigr).
\end{align*}
On $[t_*,h]$ the difference solves the unforced difference
equation with zero trace. Its energy inequality bounds the integral
of its squared gradient by $C\|u(t_*)-\bar u(t_*)\|_2^2$. Average in
the first half of this interval and use the Stokes test
$Y'\leq C(Y+Y^3)$ for $Y=\|\nabla(u-\bar u)\|_2^2$, bounded already
by \cref{eq:normalsize} and the strong estimate for $w$. This gives
\begin{align}\label{eq:normalend}
 \|u(h)-\bar u(h)\|_{H^1}
       \leq D_h\bigl(r\sqrt\sigma+B\delta^{2k}+B^2\sqrt\delta\bigr).
\end{align}

\step{Step~4. Order of the choices}
Choose $\alpha=1/(16(m+2))$, then $k$ with $2k\alpha\geq1$.
After fixing $N$ in \cref{eq:normalB} put
\begin{align*}
     p_m=\frac{\alpha}{32(N+1)},\qquad
     \delta=r^\alpha,\qquad \sigma=(c/2)h r^{2p_m}.
\end{align*}
Thus $B\leq D_h r^{1/2-2Np_m}$ with $2Np_m<\alpha/16$.
The left-hand side of the first inequality in
\cref{eq:normalgain} is at most $D_h r^{1/2-2Np_m-(2m+5/2)\alpha}$, whose exponent
exceeds $1/4$. The three terms in \cref{eq:normalend} have powers
at least $1+p_m$, $3/2-2Np_m$ and $1+\alpha/2-4Np_m$,
respectively. The last two exceed $1+p_m$. Increasing $C_m$
in the hypothesis enforces every smallness condition, including
the bound on $B\delta^{-5/2}$, and gives \cref{eq:normalgain}.
\end{proof}

\subsection{Proof of exact controllability to trajectories}

\begin{proof}[Proof of \cref{th:boundary,rem:direction}]
\step{Step~1. Local exact controllability}
Choose $[a,b]\subset(0,\tau)$ in the interior of an interval on
which the given free trajectory $\bar u$ is smooth. This is possible
by \cref{sec:tracking}. Let $\Gamma_0$ be as in \cref{th:boundary}
and fix $\Gamma_1$ and $\bt$ as in \cref{sec:normal}.
We apply \cref{lem:sum} on $[a,b]$ to the difference $u-\bar u$.
Indeed, \cref{eq:normalgain} gives the two estimates of
\cref{eq:gain}. At the end of each step the difference belongs to
$V(\Om)$ since the scalar $v$ vanishes near both endpoints.
The spatial supports lie in a common compact subset of $\Gamma_1$.
Thus there exists $\rho>0$ such that, if
\begin{align}\label{eq:normalball}
       u(a)-\bar u(a)\in V(\Om),\qquad
       \|u(a)-\bar u(a)\|_{H^1(\Om)}<\rho ,
\end{align}
one can reach $\bar u$ before $b$ with a control
$(\nIn+\bt)v$, $v\in C_c^\infty((a,b)\times\Gamma_1)$.
The integral of $v$ on $S$ vanishes at every time, including the
accumulation time of the successive intervals.

\step{Step~2. Initial data in $H(\Om)$}
Choose $s\in(0,a)$ so close to $a$ that $\bar u$ is smooth on
$[s,b]$. Apply \cref{lem:entry} with this $s$, a boundary patch
compactly contained in $\Gamma_1$ and $\rho_0=\rho/2$. Keep the initial free trajectory
up to $t_0$. On $[t_0,a]$ the resulting trajectory $U_*$ is smooth
and its boundary values vanish near both endpoints. Hence we can
apply \cref{prop:normaltransfer} on this interval with $\eta=\rho/2$.
We obtain a solution with the same initial value at $t_0$, whose
trace is parallel to $\nIn+\bt$ and vanishes near $t_0$ and $a$.
Its final value satisfies \cref{eq:normalball}. Step~1 now gives
$u(b)=\bar u(b)$. We set $u(t)=\bar u(t)$ for $b\leq t\leq T$,
using the prescribed continuation of $\bar u$ even in dimension
three. At each junction the time traces agree, so the endpoint
terms cancel in the distributional equation.

On $[0,T]$ the trace has the form $(\nIn+\bt)v$ for a single
$v\in C_c^\infty((0,\tau)\times\Gamma_1)$ of zero spatial integral
at each time. For $\bt=0$ take $g=-v$. For the choice
\cref{eq:normalangle} the trace is $e\,v/(e\cdot\nIn)$.
Extending $v/(e\cdot\nIn)$ by zero off $\Gamma_1$ gives the smooth
scalar in \cref{rem:direction}, with the required flux condition.
For $u_*\in V(\Om)$ all pieces up to $b$ are strong with matching
values in $H^1$. If $\bar u=0$ the solution is then strong on $[0,T]$.

\step{Step~3. General initial data}
Let $u_*\in L^2_\gamma(\Om)$. By \cref{lem:prep} a normal control
brings the velocity into $V(\Om)$ at a time $t_2<a$. Choose
$s\in(t_2,a)$ so close to $a$ that $\bar u$ is smooth on $[s,b]$.
We apply Step~2 on $[t_2,b]$ with $\bt=0$, translating the initial
time in \cref{lem:entry} to $t_2$. As before, we continue with $\bar u$ beyond $b$. We use $\bar u$
only from $s$ onwards, so we need no energy inequality for $\bar u$
starting at $t_2$. The two normal controls give a scalar in
$L^2(0,T;H^{1/2}(S))$ of zero integral at almost every time.
This proves \cref{eq:track}.
\end{proof}

\subsection{Approximate controllability at a prescribed time}

\begin{proof}[Proof of \cref{th:density}]
First let $y_0\in V(\Om)$ and let the initial velocity be zero.
We claim that, at any given time $t_1>0$, we can reach velocities
in $V(\Om)$ arbitrarily close to $y_0$ in $H^1$. Let $U$ be the
free strong solution starting from $y_0$, defined at least for a
short time. Then $U(s)\to y_0$ in $H^1$ as $s\downarrow0$.
Choose $0<s<t_1$ in this interval of existence. Keep the fluid at
rest up to $t_1-s$ and apply \cref{th:boundary} on the remaining
interval of length $s$ with reference trajectory $U$ and time
of agreement $s/2$. The final velocity is exactly $U(s)$.
This proves the claim.

Now let $u_*\in L^2_\gamma(\Om)$ and $y\in V_{\Gamma,\nOut}(\Om)$.
Use \cref{th:boundary} with zero reference trajectory to reach rest
by time $T/2$. Take $\rho$ from \cref{lem:switch} for $y$ with
$l=T/4$. By the claim and the density of $V(\Om)$ in $H(\Om)$,
we can go from rest in time $T/4$ to a velocity $v\in V(\Om)$
such that $\|v-\PP_\Om y\|_2<\rho$. Apply \cref{lem:switch} to
$v,y$ and denote by $t_f<T/4$ the resulting duration. Both traces
are normal. We wait at rest until $3T/4-t_f$, reach $v$ at
$T-t_f$ and change the trace during the last $t_f$ units of time.
This gives \cref{eq:prescribed} and strong $L^2$ continuity at $T$.
Finally, the density of $V_{\Gamma,\nOut}(\Om)$ in $L^2_\gamma(\Om)$
proved in \cref{sec:admissible} gives the result for general $y$.
\end{proof}

\begin{proof}[Proof of \cref{rem:controlled} for a normal control]
Let $[a,b]$ be the smooth interval in the statement. Since $\bar u$
is smooth there and has normal trace, $\bar u(a)\in V_{\Gamma,\nOut}(\Om)$.
Use \cref{th:density} at time $a$ with target $\bar u(a)$.
By \cref{eq:prescribed} the difference at $a$ belongs to $V(\Om)$
and can be made as small as desired in $H^1$. Apply
\cref{prop:normalstep,lem:sum} on $[a,b]$ with $\bt=0$.
The control of the difference adds only a normal velocity to the
trace of $\bar u$. From $b$ onwards take $\bar u$ itself.
The resulting trace is normal on the whole time interval.
\end{proof}

\section*{Disclosure of AI use}
We used generative AI tools to help develop the proof,
revise the exposition and check references. The authors take
responsibility for the mathematical arguments and the manuscript.

\bibliographystyle{plain-math}
\bibliography{references}

\begin{thebibliography}{10}

\bibitem{Agrachev2005}
A.~A. Agrachev and A.~V. Sarychev, {Navier--Stokes} equations:
  {C}ontrollability by means of low modes forcing, {\em J. Math. Fluid Mech.},
  7 (2005), pp.~108--152.

\bibitem{Agrachev2006}
A.~A. Agrachev and A.~V. Sarychev, Controllability of {2D} {Euler} and
  {Navier--Stokes} equations by degenerate forcing, {\em Comm. Math. Phys.},
  265 (2006), pp.~673--697.

\bibitem{Carreno2013Control}
N.~Carre{\~n}o and S.~Guerrero, Local null controllability of the
  {$N$}-dimensional {Navier--Stokes} system with {$N-1$} scalar controls in an
  arbitrary control domain, {\em J. Math. Fluid Mech.}, 15 (2013),
  pp.~139--153.

\bibitem{Chapouly2009}
M.~Chapouly, On the global null controllability of a {Navier--Stokes} system
  with {Navier} slip boundary conditions, {\em J. Differential Equations}, 247
  (2009), pp.~2094--2123.

\bibitem{Coron1996Euler}
J.-M. Coron, On the controllability of {2-D} incompressible perfect fluids,
  {\em J. Math. Pures Appl. (9)}, 75 (1996), pp.~155--188.

\bibitem{Coron1996Slip}
J.-M. Coron, On the controllability of the {2-D} incompressible
  {Navier--Stokes} equations with the {Navier} slip boundary conditions, {\em
  ESAIM Control Optim. Calc. Var.}, 1 (1996), pp.~35--75.

\bibitem{Coron2007}
J.-M. Coron, {\em Control and nonlinearity}, American Mathematical Society,
  Providence, RI, 2007.

\bibitem{CoronFursikov1996}
J.-M. Coron and A.~V. Fursikov, Global exact controllability of the {2D}
  {Navier--Stokes} equations on a manifold without boundary, {\em Russian J.
  Math. Phys.}, 4 (1996), pp.~429--448.

\bibitem{Coron2014}
J.-M. Coron and P.~Lissy, Local null controllability of the three-dimensional
  {Navier--Stokes} system with a distributed control having two vanishing
  components, {\em Invent. Math.}, 198 (2014), pp.~833--880.

\bibitem{Coron2017Layers}
J.-M. Coron, F.~Marbach, and F.~Sueur, On the controllability of the
  {Navier--Stokes} equation in spite of boundary layers, {\em RIMS
  K{\^o}ky{\^u}roku}, 2058 (2017), pp.~162--180.

\bibitem{Coron2020Slip}
J.-M. Coron, F.~Marbach, and F.~Sueur, Small-time global exact controllability
  of the {Navier--Stokes} equation with {Navier} slip-with-friction boundary
  conditions, {\em J. Eur. Math. Soc. (JEMS)}, 22 (2020), pp.~1625--1673.

\bibitem{Coron2019Channel}
J.-M. Coron, F.~Marbach, F.~Sueur, and P.~Zhang, Controllability of the
  {Navier--Stokes} equation in a rectangle with a little help of a distributed
  phantom force, {\em Ann. PDE}, 5 (2019), Paper No. 17.

\bibitem{FernandezCara2004Local}
E.~Fern{\'a}ndez-Cara, S.~Guerrero, O.~Y. Imanuvilov, and J.-P. Puel, Local
  exact controllability of the {Navier--Stokes} system, {\em J. Math. Pures
  Appl. (9)}, 83 (2004), pp.~1501--1542.

\bibitem{FernandezCara2006Scalar}
E.~Fern{\'a}ndez-Cara, S.~Guerrero, O.~Y. Imanuvilov, and J.-P. Puel, Some
  controllability results for the {$N$}-dimensional {Navier--Stokes} and
  {Boussinesq} systems with {$N-1$} scalar controls, {\em SIAM J. Control
  Optim.}, 45 (2006), pp.~146--173.

\bibitem{FernandezCara2004Remarks}
E.~Fern{\'a}ndez-Cara, S.~Guerrero, O.~Y. Imanuvilov, and J.-P. Puel, Remarks
  on exact controllability for {Stokes} and {Navier--Stokes} systems, {\em C.
  R. Math. Acad. Sci. Paris}, 338 (2004), pp.~375--380.

\bibitem{Fursikov1995Zero}
A.~V. Fursikov, Exact boundary zero controllability of three-dimensional
  {Navier--Stokes} equations, {\em J. Dyn. Control Syst.}, 1 (1995),
  pp.~325--350.

\bibitem{Fursikov1996Local}
A.~V. Fursikov and O.~Y. Emanuilov, Local exact controllability of the
  two-dimensional {Navier--Stokes} equations, {\em Sb. Math.}, 187 (1996),
  pp.~1355--1390.

\bibitem{Fursikov1994Zero}
A.~V. Fursikov and O.~Y. Imanuvilov, On exact boundary zero-controlability of
  two-dimensional {Navier--Stokes} equations, {\em Acta Appl. Math.}, 37
  (1994), pp.~67--76.

\bibitem{Glass2000Euler}
O.~Glass, Exact boundary controllability of {3-D} {Euler} equation, {\em ESAIM
  Control Optim. Calc. Var.}, 5 (2000), pp.~1--44.

\bibitem{Guerrero2006Slip}
S.~Guerrero, Local exact controllability to the trajectories of the
  {Navier--Stokes} system with nonlinear {Navier}-slip boundary conditions,
  {\em ESAIM Control Optim. Calc. Var.}, 12 (2006), pp.~484--544.

\bibitem{Guerrero2012Cube}
S.~Guerrero, O.~Y. Imanuvilov, and J.-P. Puel, A result concerning the global
  approximate controllability of the {Navier--Stokes} system in dimension 3,
  {\em J. Math. Pures Appl. (9)}, 98 (2012), pp.~689--709.

\bibitem{Guerrero2006Approx}
S.~Guerrero, O.~Y. Imanuvilov, and J.-P. Puel, Remarks on global approximate
  controllability for the {2-D} {Navier--Stokes} system with {Dirichlet}
  boundary conditions, {\em C. R. Math. Acad. Sci. Paris}, 343 (2006),
  pp.~573--577.

\bibitem{Iftimie2011}
D.~Iftimie and F.~Sueur, Viscous boundary layers for the {Navier--Stokes}
  equations with the {Navier} slip conditions, {\em Arch. Ration. Mech. Anal.},
  199 (2011), pp.~145--175.

\bibitem{Ilin2012}
K.~Ilin and A.~Morgulis, On the steady streaming induced by vibrating walls,
  {\em SIAM J. Appl. Math.}, 72 (2012), pp.~1406--1427.

\bibitem{Imanuvilov1998Exact}
O.~Y. Imanuvilov, On exact controllability for the {Navier--Stokes} equations,
  {\em ESAIM Control Optim. Calc. Var.}, 3 (1998), pp.~97--131.

\bibitem{Imanuvilov2001Remarks}
O.~Y. Imanuvilov, Remarks on exact controllability for the {Navier--Stokes}
  equations, {\em ESAIM Control Optim. Calc. Var.}, 6 (2001), pp.~39--72.

\bibitem{Liao2022Smooth}
J.~Liao, F.~Sueur, and P.~Zhang, Smooth controllability of the {Navier--Stokes}
  equation with {Navier} conditions: {A}pplication to {Lagrangian}
  controllability, {\em Arch. Ration. Mech. Anal.}, 243 (2022), pp.~869--941.

\bibitem{Lions1991Exact}
J.-L. Lions, Exact controllability for distributed systems. {S}ome trends and
  some problems, in {\em Applied and Industrial Mathematics}, R.~Spigler,
  editor, Springer, Dordrecht, 1991, pp.~59--84.

\bibitem{Lions1997Control}
J.-L. Lions, On the controllability of distributed systems, {\em Proc. Natl.
  Acad. Sci. USA}, 94 (1997), pp.~4828--4835.

\bibitem{Lions2003Conjectures}
J.-L. Lions, Results and conjectures for the control of {Navier--Stokes}
  equations, in {\em Research Directions in Distributed Parameter Systems},
  Society for Industrial and Applied Mathematics, 2003, pp.~257--268.

\bibitem{Lions2003Sur}
J.-L. Lions, Sur le contr{\^o}le des {\'e}quations de {Navier--Stokes}, in {\em
  {Jean Leray} '99 Conference Proceedings}, M.~de~Gosson, editor, Springer,
  Dordrecht, 2003, pp.~543--558.

\bibitem{LionsZuazua1996}
J.-L. Lions and E.~Zuazua, A generic uniqueness result for the {Stokes} system
  and its control theoretical consequences, in {\em Partial Differential
  Equations and Applications}, Marcel Dekker, New York, 1996, pp.~221--235.

\bibitem{LionsZuazua1997}
J.-L. Lions and E.~Zuazua, Contr{\^o}labilit{\'e} exacte des approximations de
  {Galerkin} des {\'e}quations de {Navier--Stokes}, {\em C. R. Acad. Sci. Paris
  S{\'e}r. I Math.}, 324 (1997), pp.~1015--1021.

\bibitem{Marbach2014Burgers}
F.~Marbach, Small time global null controllability for a viscous {Burgers}'
  equation despite the presence of a boundary layer, {\em J. Math. Pures Appl.
  (9)}, 102 (2014), pp.~364--384.

\bibitem{Nersesyan2015}
V.~Nersesyan, Approximate controllability of {Lagrangian} trajectories of the
  {3D} {Navier--Stokes} system by a finite-dimensional force, {\em
  Nonlinearity}, 28 (2015), pp.~825--848.

\bibitem{Nersesyan2021}
V.~Nersesyan, A proof of approximate controllability of the {3D}
  {Navier--Stokes} system via a linear test, {\em SIAM J. Control Optim.}, 59
  (2021), pp.~2411--2427.

\bibitem{NersesyanRissel2025}
V.~Nersesyan and M.~Rissel, Localized and degenerate controls for the
  incompressible {Navier--Stokes} system, {\em Comm. Pure Appl. Math.}, 78
  (2025), pp.~1285--1319.

\bibitem{Riley2001}
N.~Riley, Steady streaming, {\em Annu. Rev. Fluid Mech.}, 33 (2001),
  pp.~43--65.

\bibitem{Shirikyan2006}
A.~Shirikyan, Approximate controllability of three-dimensional {Navier--Stokes}
  equations, {\em Comm. Math. Phys.}, 266 (2006), pp.~123--151.

\bibitem{Shirikyan2007}
A.~Shirikyan, Exact controllability in projections for three-dimensional
  {Navier--Stokes} equations, {\em Ann. Inst. H. Poincar\'e C Anal. Non
  Lin\'eaire}, 24 (2007), pp.~521--537.

\bibitem{Temam2001NS}
R.~Temam, {\em {Navier--Stokes} Equations: Theory and Numerical Analysis}, AMS
  Chelsea Publishing, Providence, RI, 2001.

\bibitem{Xie2014Streaming}
J.-H. Xie and J.~Vanneste, Boundary streaming with {Navier} boundary condition,
  {\em Phys. Rev. E}, 89 (2014), p.~063010.

\end{thebibliography}
\end{document}